\documentclass[11pt, twoside, letterpaper]{article}
\usepackage{tikz}
\usepackage{verbatim}
\usepackage{color}
\usepackage{amsmath}
\usepackage{amssymb}
\usepackage{amsthm}
\usepackage{bbm}
\usepackage{algpseudocode}
\usepackage{dsfont}
\usepackage{cite}
\usepackage{algorithm}
\usepackage{xcolor}
\newtheorem{theorem}{Theorem}[section]
\newtheorem{lemma}{Lemma}[section]
\newtheorem{definition}{Definition}[section]

\newtheorem{example}{Example}[section]

\numberwithin{equation}{section}
\newcommand{\GCM}{\mathcal{G}^M}
\newcommand{\GCMF}{\mathbb{G}^M}
\newcommand{\Ginfty}{\mathcal{G}^{\infty}}
\newcommand{\SRN}{[S^{\mathcal{G}^{\infty}}]}
\newcommand{\fRN}{f^{\mathcal{G}^{\infty}}}
\newcommand{\fGinftyLambda}{f^{\mathcal{G}^\infty(\lambda)}}
\usepackage[margin=1in]{geometry}

\usepackage{subcaption}
\usepackage{float}
\usepackage{enumitem}
\usepackage{booktabs}
\newcommand{\E}{\mathbb{E}}
\newcommand{\la}{\lambda}        % mean degree

\newcommand{\SBd}{[S^{\mathcal{G}^{\infty}}_{B_d}]}

\newcommand{\Izero}{i^{0}}
\newcommand{\Pinfty}{P^\infty}

\newcommand{\Siso}{[S^{\rm isolated}]}
\DeclareMathOperator{\Var}{Var}

\title{Unidirectional spreading on random networks}
\author{Gadi Fibich, Guy Rothmann, Yonatan Warman}

\date{\today}

\begin{document}

	\date{}
	\maketitle

	\vspace{-3em} 
	\begin{center}
		\footnotesize
		Department of Applied Mathematics, Tel Aviv University \\ fibich@tau.ac.il, warmany98@gmail.com, guy86222@gmail.com
	\end{center}

\begin{abstract}
We study stochastic spreading on sparse random networks within a unified framework encompassing the Bass model of product diffusion and the epidemiological Susceptible--Infected (SI) model. We show that the infinite-network dynamics admit an exact reduction to a single equation. Unlike previous edge-based derivations, our approach is node-based starting from finite networks. This reduction yields several results. For random-network families parameterized by mean degree, we derive asymptotic formulas in the small- and large-degree limits and give a sufficient condition for monotonicity. For the SI model, we identify the network properties that determine which of three distinct scenarios describes how the final infection level depends on the initial infection level, and when a phase transition occurs. For the Bass model with time-dependent external influence, we obtain analogous results concerning the dependence of the final adoption level on the cumulative external influence parameter and the onset of a phase transition. We analyze regular, Erd\H{o}s--R\'enyi, and negative binomial networks; formulate the optimal advertising problem on random networks as a system of four boundary-value equations; and provide numerical evidence that the convergence rate of finite random networks is inversely proportional to network size.
\end{abstract}

\section{Introduction}
	
Mathematical models of stochastic spreading on networks have found widespread application across a range of research areas. In epidemiology, they are used to describe the transmission of infectious diseases through contact networks~\cite{Epidemics-on-Network-17}. In the social sciences, they serve to model the diffusion of innovations, ideas, and information~\cite{Barabasi-16,Jackson-08}. Despite their broad applicability, {\em the dependence of the spreading dynamics on the network structure remains poorly understood}. Because a direct analysis of stochastic spreading models is often intractable, researchers have sought explicit analytical expressions of the spreading dynamics on different classes of networks, as such expressions can yield valuable insight into the structural features that promote or inhibit spreading.
	
In this study, we consider two canonical unidirectional spreading models: the Bass model and the Susceptible--Infected (SI) model. The Bass model captures the diffusion of a new product or innovation through a population. All individuals start as non‑adopters and transition via two forces: external influence (for example, mass media) and internal influence (word‑of‑mouth from prior adopters). The SI model is a standard framework for studying the spread of infectious diseases in a population. In this model, a subset of individuals is initially infected, and all subsequent infections arise through internal transmission, whereby infected individuals infect their susceptible neighbors. Infected individuals remain contagious for all subsequent times.

{\em Exact explicit expressions for the expected adoption/infection level as a function of time} have been obtained for several classes of dense networks, including infinite homogeneous complete networks, infinite heterogeneous complete networks composed of~$K$ homogeneous groups, and percolated infinite complete networks, as well as for infinite sparse networks without cycles, such as homogeneous infinite lines and percolated infinite lines~\cite{OR-10,Bass-monotone-convergence-23,FibichGolanSchochet2023,MOR-22,Bass-percolation-20,Niu-02}. The absence of cycles greatly simplifies the analysis. Indeed, Sharkey et al.~\cite{Sharkey-15} showed for the SIR model that on tree-structured networks, the master (Kolmogorov) equations admit an exact closure at the level of triplets. Kiss et al.~\cite{Kiss-15} extended this framework to certain special networks with cycles, including star-triangle networks and networks in which all cycles have length at most three.

In this paper, we study spreading dynamics on sparse, locally tree-like random networks, including regular graphs, Erd\H{o}s--R'enyi networks, and configuration model networks. On such sparse networks, standard mean-field approximations are generally inaccurate. The first low-dimensional deterministic description of SIR dynamics on configuration model networks was derived by Volz~\cite{Volz2008} using an edge-based approach. Miller~\cite{Miller2011} provided an equivalent edge-based derivation that yields a simpler formulation in terms of a single ODE. The Volz model was given rigorous justification by Decreusefond et al.~\cite{Decreusefond2012} and Janson et al.~\cite{JansonLuczakWindridge2014}, and more recently by Board and Meyer-ter-Vehn~\cite{SSRN}, and by Cocomello and Ramanan~\cite{CocomelloRamanan} for networks with time-varying infection and recovery rates. Kiss et al.~\cite{Kiss-23} showed that the classical pairwise closure is exact for configuration model networks if and only if the degree distribution is Poisson, binomial, or negative binomial, and that in each of these cases the resulting closed pairwise model is equivalent to the Volz formulation.

In this study, we provide an alternative derivation of the exact reduction of the spreading dynamics to a single ODE, while extending the result to the Bass model with a time-varying external adoption rate (Theorem~\ref{thm:f^CM}). Unlike previous studies that used an edge-based approach, our analysis starts from the master equations on \emph{finite networks} and proceeds within a \emph{node-based} framework.\,\footnote{Node-based approaches focus on the state of each node, tracking its probability of being infected or having adopted a product. In contrast, edge-based approaches focus on the transmission of infection or influence along edges, tracking the probability that transmission has not occurred along a given edge.} We rigorously justify the infinite-population limit by proving that the effect of cycles is asymptotically negligible: while the number of cycles of length~$L$ grows at most exponentially with~$L$, their contribution decays super-exponentially.

The reduction of the stochastic dynamics on infinite random networks to a single equation substantially simplifies the analysis and provides the foundation for all subsequent results. The main results of that analysis are: 
\begin{enumerate}
	
	\item For one-parameter families of infinite random networks indexed by their mean degree~$\lambda$, explicit formulas for the limits $\lambda \to 0$ and $\lambda \to \infty$, together with a sufficient condition for monotonicity in~$\lambda$ (Section~\ref{sec:dependence-on-lambda}).
	
\item For the SI model on infinite random networks, we identify three distinct scenarios for how the expected final infection level~$f_{\rm SI}^{\rm final}$ depends on the initial infection level~$\Izero$, and derive a condition for the emergence of a phase transition in the limit~$\Izero \to 0$ (Section~\ref{sec:SI}). Both the scenario that arises and the phase-transition condition are determined by the network structure, specifically through the probabilities of nodes having degrees 0, 1, and 2, and the mean excess degree.

\item For the Bass model on infinite random networks, we  identify three distinct scenarios for how the expected final adoption level~$f_{\rm Bass}^{\rm final}$ depends on the total cumulative external influence parameter~$P^\infty$, and derive a condition for the emergence of a phase transition in the limit~$P^\infty \to 0$ (Section~\ref{sec:Bass}). Both the scenario that arises and the phase-transition condition are determined by the network structure, specifically through the probabilities of nodes having degrees 0, 1, and 2, and the mean excess degree. To the best of our knowledge, this is the first identification of a phase transition in the Bass model.
	
	\item An analysis of aggregate adoption or infection dynamics in the Bass and SI models on regular networks, Erd\H{o}s--R\'enyi networks, and negative binomial networks (Section~\ref{sec:Examples}).
	
	\item The first example of a sparse random network for which the limit as the mean degree~$\lambda \to \infty$ is not described by the corresponding compartmental model (Theorem~\ref{lem:limit_NB}).
	
	\item A novel closed-form expression for the size of the giant component in negative binomial networks (Lemma~\ref{lem:phase-tansition-NB}).
	
	\item Analysis of optimal advertising strategies on random networks (Section~\ref{sec:Optimal}).
	
	\item Numerical evidence that the convergence rate of finite random networks to their infinite counterparts is inversely proportional to the network size (Section~\ref{sec:convergence-rate}).
\end{enumerate}

The key methodological contribution of this study is {\em the derivation of the reduced ODE through a node-based approach that starts from finite networks}. This approach differs from previous studies, which apply an edge-based approach directly at the level of the infinite network. As a result, our method may be adaptable to a rigorous analysis of the convergence rate from finite networks to the infinite-network limit. Additional methodological contributions are as follows.
\begin{enumerate}		

	\item A novel approach to determining the size of the giant component, distinct from the methods traditionally used in graph theory (Lemma~\ref{lem_final_SI}).
	
	\item The introduction of a new quantity, the total cumulative external influence parameter~$P^\infty$, which plays a central role in the analysis of the phase transition in the Bass model (Section~\ref{sec:Bass}).
	
	\item An exact formulation of the optimal advertising strategy problem on random networks as a system of four boundary-value equations (Theorem~\ref{thm:CM_optimization}).
\end{enumerate}

The rest of the paper is organized as follows. Section~\ref{sec:CM-networks} presents the class of sparse random networks studied in the paper, while  Section~\ref{sec:finite-networks} introduces the Bass/SI model on these networks. Section~\ref{sec:reduction} derives the exact reduction of the infinite-network dynamics to a single ODE, and Section~\ref{sec:convergence-rate} studies the convergence rate from finite random networks to their infinite-network limits.  Section~\ref{sec:dependence-on-lambda} studies one-parameter families of infinite random networks indexed by their mean degree, and analyzes how the resulting dynamics vary with this parameter. Section~\ref{sec:SI} specializes the general theory to the SI model, including a complete characterization of the expected final infection level as a function of the initial infection level, as well as a condition for the emergence of a phase transition as the initial infection level tends to zero. Section~\ref{sec:Bass} develops the analogous theory for the Bass model through the introduction of the cumulative external influence. Section~\ref{sec:Examples} applies the general results to several canonical random-network families: regular networks, Erd\H{o}s--R\'enyi networks, and negative binomial networks. Section~\ref{sec:Optimal} formulates and solves the problem of the optimal advertising strategy on random networks. Section~\ref{sec:f^d-regular-proof} concludes with the exact, rigorous reduction of the stochastic dynamics on infinite random networks to a single ODE.

\section{Random networks}
\label{sec:CM-networks}

In this section, we introduce the class of random networks considered in this study.  
Let $\GCMF$ denote the set of all undirected simple graphs with node set
$\mathcal{M} := \{1,\dots,M\}$. Let $\GCM$ be a \emph{random graph} taking values in $\GCMF$, and denote by
$\mathbb{P}(\GCM = G)$ the probability of sampling a graph $G \in \GCMF$.
For $j \in \mathcal{M}$, define the degree distribution of a node in a graph of size $M$ by $\rho_d^M := \mathbb{P}\big(\deg(j)=d\big)$.  
We assume that the random graph $\GCM$ satisfies the following conditions:
{\renewcommand{\theenumi}{AS\arabic{enumi}}     
	\renewcommand{\labelenumi}{\textbf{\theenumi.}}  
	\begin{enumerate}[label=C\arabic*., ref=C\arabic*]
		
		\item \label{Assumption1}
		\textbf{Permutation invariance.} The sampling probability $\mathbb{P}(\GCM=G)$ is invariant under permutations of the node labels.
		
		\item \label{Assumption2}
		\textbf{Convergence of the degree distribution.}	
		The limiting degree distribution $\rho_d := \lim\limits_{M\to\infty} \rho_d^M$ has finite  \emph{mean degree} $\lambda$  and  \emph{second factorial moment}  $\mu_2$, i.e.,  
		\begin{equation}
			\label{def:lambda}
			\lambda := \sum_{d=1}^{\infty} d\,\rho_d < \infty,
			\qquad
			\mu_2 := \sum_{d=2}^{\infty} d(d-1)\rho_d < \infty.
		\end{equation}
		
		\item \label{Assumption3}
		\textbf{Sparsity of short cycles.}		Let $C_L^d$ denote the expected number of distinct cycles of length~$L$ that pass through a degree-$d$ node. Then there exists $M_0 \in \mathbb{N}$ (independent of $L$) such that
		\begin{equation}
			\label{eq:E_G[c_L]-d-regular-bound}
			C_L^d \le \alpha_d \frac{(\beta_\lambda)^L}{M},
			\qquad L=3,4,\dots, \qquad M \ge M_0,
		\end{equation}
		where $\alpha_d,\beta_\lambda>0$ are independent of $M$ and $L$.
		
		\item \label{Assumption4}
		\textbf{Neighbor degree distribution.}
		Let $\rho^M_{{\rm nbr},d}$ denote the probability that a randomly chosen neighbor of a non-isolated node has degree $d$, and define $\rho_{{\rm nbr},d} := \lim_{M\to\infty} \rho^M_{{\rm nbr},d}$. Then
		\[
		\rho_{{\rm nbr},d} = \frac{d\,\rho_d}{\sum_{k=1}^{\infty} k\rho_k} = \frac{d\,\rho_d}{\lambda}.
		\]
	\end{enumerate}
}

\begin{lemma}
	\label{lem:random_graphs_conditions}
	Conditions~\ref{Assumption1}--\ref{Assumption4} are satisfied by random regular graphs, Erd\H{o}s--R\'enyi (ER) graphs, and configuration model (CM) graphs.
\end{lemma}
\begin{proof}
	See Appendix~\ref{appendix_random_graphs_conditions}.
\end{proof}

We say that the infinite random graph, defined by
\[
\Ginfty := \lim_{M\to\infty} \GCM,
\]
satisfies Conditions~\ref{Assumption1}--\ref{Assumption4} if it arises as the limit of finite graphs~$\GCM$ that satisfy these conditions. We denote the \emph{probability generating function} of the limiting degree distribution of~$\Ginfty$~by
\begin{subequations}
	\begin{equation}
		\label{eq:Psi_definition}
		\Psi(\theta) := \sum_{d=0}^{\infty} \rho_d \theta^d.
	\end{equation}
	From~\eqref{def:lambda}, we immediately obtain
	\begin{equation}
		\label{eq:Psi_properties}
		\Psi(1)=1, \qquad \Psi'(1)=\lambda, \qquad	\Psi''(1)=\mu_2.
	\end{equation}
\end{subequations}

\subsection{Giant components and phase transition (theory review)}
\label{sec:GC_review}

In this section, we recall several standard results from graph theory; see, for example,~\cite{vdHofstad2017} for proofs and further background. A \emph{connected component} of a graph is a maximal subset of nodes such that every pair of nodes in the subset is connected by a finite path. In sparse random graphs, connected components typically have size at most $O(\log M)$, so that their relative size vanishes as $M\to\infty$. In contrast, in the infinite-size limit a random graph may exhibit a \emph{giant component} (GC), that is, a connected component whose size is proportional to~$M$. In this case, the component contains a positive fraction of all nodes as $M\to\infty$.

Let $\Ginfty$ be an infinite random graph with degree distribution generating function $\Psi$. The relative size of its giant component is given by
\begin{align}
	\label{eq:GC-ER}
	X =	1-\Psi(x_\star),
	\qquad
	x_\star := \min\Bigl\{x\in[0,1] \,\Big|\, x=\frac{\Psi'(x)}{\lambda}\Bigr\},
\end{align}
where $\lambda=\Psi'(1)$ denotes the mean degree.\footnote{If multiple giant components exist, $X$ denotes the sum of their relative sizes.} Define the \emph{mean excess degree}\footnote{That is, the expected number of \emph{additional} edges incident to a node reached by traversing a uniformly chosen edge.} by
\begin{equation}
	\label{def_nu}
	\nu :=  \frac{\mu_2}{\lambda} = \frac{\Psi''(1)}{\Psi'(1)}.
\end{equation}
\begin{lemma}
	\label{lem:CG-X}
	Let $X$ be defined by~\eqref{eq:GC-ER}. 
	\begin{enumerate}[label=\Roman*.]
		\item 
		If either $\nu<1$, or $\nu=1$ and $\rho_0+\rho_2<1$, then $X=0$. In this case, $\Ginfty$ does not contain a giant component.
		
		\item If either $\nu>1$ and $\rho_0+\rho_1>0$, or $\nu=1$ and $\rho_0+\rho_2=1$ with $\rho_0,\rho_2>0$, then $0<X<1$. In this case, $\Ginfty$ contains a giant component whose size is a positive fraction of the vertices, but strictly less than the entire graph.
		
		\item If either $\nu>1$ and $\rho_0=\rho_1=0$, or $\nu=1$ and $\rho_2=1$, then $X=1$. In this case, the giant component of $\Ginfty$ contains all but a vanishing fraction of the nodes.
	\end{enumerate}
\end{lemma}

\begin{definition}[$\Ginfty(\lambda)$]
	\label{def_G_infty}
	We denote by $\Ginfty(\lambda)$ a one-parameter family of infinite random graphs satisfying Conditions~\ref{Assumption1}--\ref{Assumption4}, whose degree distribution $\{\rho_d(\lambda)\}_{d\ge0}$ is parameterized by the mean degree $\lambda$ (that is,$\lambda \equiv \sum_{d=1}^{\infty} d\,\rho_d(\lambda)$). Let $\Psi(\theta,\lambda) := \sum_{d=0}^{\infty} \rho_d(\lambda)\theta^d$ denote the corresponding probability generating function. We assume that $\Psi(\theta,\lambda)$ is smooth in both variables for all $0\le \theta\le 1$ and $0<\lambda<\infty$.
\end{definition}

Consider a one-parameter family of random graphs $\Ginfty(\lambda)$ such that the mean excess degree $\nu=\nu(\lambda)$ is increasing in $\lambda$. Suppose there exists a critical value $\lambda_c>0$ satisfying $\nu(\lambda_c)=1$. For $0<\lambda<\lambda_c$, we have $\nu(\lambda)<1$, and no giant component exists, i.e., $X(\lambda)\equiv 0$. For $\lambda>\lambda_c$, we have $\nu(\lambda)>1$, and a giant component emerges, so that $X(\lambda)>0$. The emergence of a giant component at $\lambda=\lambda_c$ is called a \emph{phase transition}. The function $X(\lambda)$ is continuous at $\lambda_c$ but is non-analytic there. In typical examples, $X(\lambda)$ is not differentiable at~$\lambda_c$; see, for instance, \eqref{GC_ER} and~\eqref{eq:GC-NB}, as well as Figures~\ref{fig:f-ER-infty(t)}C and~\ref{fig:NB_phase_transition_SI}C.

\section{Bass/SI model on networks}
\label{sec:finite-networks}

In this section, we introduce the Bass/SI model on networks, which combines the Bass model for the diffusion of new products with the SI model for the spread of epidemics. Consider a network~$\mathcal{N}$ consisting of $M$ individuals, indexed by $\mathcal{M} := \{1, \dots, M\}$. Let $X_j(t)$ denote the state of individual~$j$ at time~$t$, defined by
\begin{equation*}
	X_j(t)=
	\begin{cases}
		1, & \text{if } j \text{ is an adopter/infected at time } t, \\
		0, & \text{if } j \text{ is susceptible at time } t,
	\end{cases}
	\qquad j \in \mathcal{M}.
\end{equation*}
The initial conditions at $t=0$ are random:
\begin{subequations}
	\label{def:model}
	\begin{equation}
		\label{eq:general_initial}
		X_j(0)=X_j^0 \in \{0,1\}, 
		\qquad j\in \mathcal{M},
	\end{equation}
	where
	\begin{equation}
		\label{eq:Bass-CM-IC}
		\mathbb{P}(X_j^0=1)=i_j^0, 
		\qquad 
		\mathbb{P}(X_j^0=0)=1-i_j^0,
		\qquad 
		j \in \mathcal{M},
	\end{equation}
and
\begin{equation}
		\label{eq:p:initial_cond_uncor-two_sided_line}
		\{X_j^0\}_{j\in\mathcal{M}} \text{ are independent random variables.}
\end{equation}
Thus, $i_j^0$ is the infection probability of node $j$ at time~$t=0$. As long as individual~$j$ is susceptible, its adoption/infection rate at time~$t$ is
	\begin{equation}
		\label{eq:eta_j(t)-Bass-model-heterogeneous-tools}
		\eta_j(t)
		:=
		p_j(t)
		+
		\sum_{k\in \mathcal{M}} q_{k \to j} X_k(t),
		\qquad 
		j \in \mathcal{M}.
	\end{equation}
	Here, $p_j(t)$ denotes the rate of external influence (e.g., mass media) on individual~$j$,\footnote{We allow $p_j(t)$ to vary in time in order to be able to model time-dependent advertising strategies (see Section~\ref{sec:Optimal}).} 
	and $q_{k \to j}$ represents the rate of internal influence (peer effects) exerted by individual~$k$ on~$j$, provided that $k$ is already an adopter/infected. Once individual~$j$ becomes an adopter/infected, it remains so permanently; that is, the only possible transition is
	\[
	X_j=0 \;\longrightarrow\; X_j=1.
	\]
	Hence, as $\Delta t \to 0$,
	\begin{equation}
		\label{eq:general_model}
		\mathbb{P}\big(X_j(t+\Delta t)=1 \mid \mathbf{X}(t)\big)
		=
		\begin{cases}
			\eta_j(t)\,\Delta t, & \text{if } X_j(t)=0, \\
			1, & \text{if } X_j(t)=1,
		\end{cases}
		\qquad j \in \mathcal{M},
	\end{equation}
	where $\mathbf{X}(t):=\{X_j(t)\}_{j\in\mathcal{M}}$ denotes the network state at time~$t$, and
	\begin{equation}
		\label{eq:Bass-SI-models-ME-independent}
		\{X_j(t+\Delta t)\mid \mathbf{X}(t)\}_{j\in\mathcal{M}}
		\text{ are conditionally independent.}
	\end{equation}
\end{subequations}
The main quantity of interest is the expected adoption/infection level in network~$\mathcal{N}$ at time~$t$,
	\begin{equation}
		\label{eq:number_to_fraction-general}
		f(t;\mathcal{N}) := \frac{1}{M} \sum_{j=1}^{M} f_j(t;\mathcal{N}),
	\end{equation}
where~$f_j(t;\mathcal{N}) := \mathbb{P}(X_j(t)=1) = \mathbb{E}[X_j(t)]$ is the adoption/infection probability of node~$j$. 

In the Bass model, there are no adopters when the product is first introduced into the market, and so~$i_j^0 = 0$ for all~$j\in\mathcal{M}$. In the SI model, there are only internal contagions for~$t>0$, and so~$p_j(t) \equiv 0$ for all~$t>0$ and~$j\in\mathcal{M}$.

\subsection{Theory review}

The diffusion of a new product was originally modeled by Bass~\cite{Bass-69} using the compartmental Bass model
\begin{equation*}
	\frac{df}{dt} = (1-f)\big(p(t)+qf\big),
	\qquad 
	f(0)=0,
\end{equation*}
where $f(t)$ denotes the fraction of adopters in the population at time~$t$, 
$p(t)$ is the rate of external influence (e.g., mass media), and 
$q$ is the rate of internal influence (peer effects). Similarly, the classical compartmental SI model for the spread of epidemics is given by
\[
\frac{df}{dt} = (1-f)\,qf,
\qquad 
f(0)=\Izero,
\]
where $f(t)$ is the fraction of infected individuals at time~$t$, $q$ is the infection (transmission) rate, and $\Izero$ is the initial infection level. These two models can be combined into the \textbf{compartmental Bass/SI model}
\begin{equation}
	\label{def:f_compart}
	\frac{df}{dt} = (1-f)\big(p(t)+qf\big),
	\qquad 
	f(0)=\Izero.
\end{equation}
We denote the solution of~\eqref{def:f_compart} by $f^{\rm compart}(t)$. When $p(t)\equiv p$ is constant, the solution can be obtained explicitly:
\begin{equation}
	\label{f_compart_explicit}
	f^{\rm compart}(t)
	=
	\begin{cases}
		\displaystyle
		\frac{\frac{1+\frac{q}{p}\Izero}{1-\Izero}-e^{-(p+q)t}}
		{\frac{1+\frac{q}{p}\Izero}{1-\Izero}+\frac{q}{p}e^{-(p+q)t}},
		& \quad p>0, \\[16pt]
		\displaystyle
		\frac{\Izero}{\Izero+(1-\Izero)e^{-qt}},
		& \quad p=0.
	\end{cases}
\end{equation}

%\subsection{Theory review} 
%
%	Originally, the diffusion of new product~\cite{Bass-69} was modeled using the compartmental Bass model
%	\begin{equation*}
%\frac{df}{dt}=(1-f)(p(t)+qf),\qquad f(0)=0,
%	\end{equation*}
%	where~$f(t)$ is the adoption level in the population at time~$t$,~$p$ is the external influence rate, and~$q$ is the internal influence rate.
%	Similarly, the compartmental SI model for the spreading of epidemics is given by
%	\[\frac{df}{dt}=(1-f)\,qf,\qquad f(0)=\Izero,\]
%	where~$f(t)$ is the infection level in the population at time~$t$,~$q$ is the infection rate, and~$\Izero$ is the initial infection level in the population.
%	These models can be combined into a unified model, the \textbf{compartmental Bass/SI model}
%	\begin{equation}
%		\label{def:f_compart}
%		\frac{df}{dt} = (1-f)(p(t)+qf),\qquad f(0)=\Izero.
%	\end{equation}
%	The solution of~\eqref{def:f_compart} is denoted by~$f^{\rm compart}$. When~$p$ is constant in time, it can be computed explicitly:
%	\begin{equation}
%		\label{f_compart_explicit}
%		f^{{\rm compart}}(t)=\begin{cases}
%			\frac{\frac{1+\frac{q}{p}\Izero}{1-\Izero}-e^{-(p+q)t}}{\frac{1+\frac{q}{p}\Izero}{1-\Izero}+\frac{q}{p}e^{-(p+q)t}}, & p>0,\\
%			\frac{\Izero}{\Izero+(1-\Izero)e^{-qt}}, & p=0.
%		\end{cases}
%	\end{equation}

Let us recall several known results for the Bass/SI model on specific network structures.

\begin{itemize}
	
	\item \textbf{Isolated-node networks:}
	Consider a homogeneous network consisting of $M$ isolated nodes, i.e.,
	\begin{equation*}
		\Izero_j := \Izero, 
		\qquad 
		p_j(t)  := p(t), 
		\qquad 
		q_{k\to j} := 0,
		\qquad 
		k,j \in \mathcal{M}.
	\end{equation*}
Since there are no internal (peer) effects, adoption/infection occurs only through external influence. The expected adoption/infection level is
	\begin{equation}
		\label{def:Siso}
		f^{\rm isolated}(t)
		=
		1-\Siso(t),
		\qquad
		\Siso(t)
		:=
		(1-\Izero) e^{-\int_{0}^{t} p(\tau)\,d\tau},
	\end{equation}
	where $\Siso(t)$ denotes the expected fraction of susceptible individuals at time~$t$.
	
	\item \textbf{Infinite line:} 	
	Consider an infinite homogeneous one-dimensional line $\mathbb{Z}$, where each node is connected to its two nearest neighbors by undirected edges of weight $\frac{q}{2}$, i.e.,
	\begin{equation}
	\label{def:line}
		\Izero_j := \Izero, 
		\qquad 
		p_j(t)  := p(t), 
		\qquad 
		q_{k\to j} := \frac{q}{2}\,\mathds{1}_{\{k=j\pm1\}},
		\qquad 
		k,j \in \mathbb{Z}.
	\end{equation}
\begin{theorem}[\cite{FibichGolanSchochet2023}]
The expected adoption/infection level in the Bass/SI model~\textup{(\ref{def:model},\ref{def:line})} on the infinite line, denoted by~$f^{\rm 1D}(t)$, is the solution of
\begin{equation}
	\label{def:f1D}
	\frac{df}{dt}
	=
	(1-f)\Bigl(p(t) + q\bigl(1-\Siso(t)\bigr)\Bigr).
	\qquad 
	f(0)=\Izero,
\end{equation}
%where $\Siso(t)$ is defined in~\eqref{def:Siso}.
\end{theorem}
	
	\item \textbf{Complete networks:}
		Consider a homogeneous complete network with $M$ nodes, where every pair of nodes is connected by an undirected edge of weight $\frac{q}{M-1}$, i.e.,
	\begin{equation}
		\label{def:complete}
		\Izero_j := \Izero, 
		\qquad 
		p_j(t)  := p(t), 
		\qquad 
		q_{k\to j} := \frac{q}{M-1}\,\mathds{1}_{\{k\neq j\}},
		\qquad 
		k,j \in \mathcal{M}.
	\end{equation}
	Let $f^{\rm complete}(t)$ denote the expected adoption/infection level on this network.
	
	\begin{theorem}[\cite{FibichGolanSchochet2023,Niu-02,MOR-22}]
		\label{Thm:Niu}
		As $M \to \infty$, the expected adoption/infection level in the Bass/SI model~\textup{(\ref{def:model},\ref{def:complete})} on complete networks converges to that of the compartmental Bass/SI model \eqref{def:f_compart}, i.e.,
		\(
		\lim_{M\to\infty} f^{\rm complete}(t;p(t),q,\Izero,M)
		=
		f^{\rm compart}(t;p(t),q,\Izero).
		\)
	\end{theorem}
	
\end{itemize}

\subsection{Bass/SI model on random networks}
  \label{sec:random-network-dynamics} 

Consider a graph~$G \in \GCMF$ with adjacency matrix~${\bf E} = (e_{k,j})$. Assume that all nodes share the same initial infection probability~$\Izero$ and the same weight~$p(t)$, and that all edges have identical weight~$\frac{q}{\lambda}$.\,\footnote{The normalization by~$\lambda$ ensures that the expected sum of the edge weights is independent of~$\lambda$. Indeed,
\begin{equation*}
	\label{eq:E_G{q_j}=q*lambda}
	\lim_{M\to\infty}\frac{1}{M}\mathbb{E}_{\GCM}\bigl[\,\sum_{k=1}^{M}\sum_{j=1}^{M}q_{k\to j}\,\bigr]=\frac{q}{\lambda}\lim_{M\to\infty}\sum_{d=1}^{M-1}d\,{\rho_d^M}\,=\, q.
\end{equation*}
} The associated Bass/SI network, denoted by~${\cal N}(G)$, is defined by
\begin{subequations}
	\label{eqs:CM-network}
\begin{equation}
	\label{eq:CM-network}
	\Izero_j:= \Izero,\qquad p_j(t) := p(t), \qquad 
	q_{k \to j}:=\frac{q}{\lambda}\,e_{k,j},\qquad k,j\in{\cal M}.
\end{equation} 
Therefore, by~\eqref{eq:eta_j(t)-Bass-model-heterogeneous-tools}, the adoption/infection rate of node~$j$ is
\begin{equation}
	\label{eta_j_random_graph}
	\eta_j(t)=p(t)+\frac{q}{\lambda}\sum_{k\in\mathcal{M}}e_{k,j}X_k(t).
\end{equation}
Thus, we assume that high-degree nodes are generally more likely to convert early.\,\footnote{This assumption is plausible for infectious diseases. In the context of diffusion, it is consistent with Rogers’s diffusion theory, according to which individuals with stronger social connectedness tend to adopt earlier~\cite{Rogers-03}.} We assume that the parameters satisfy 
\begin{equation}
	\label{eq:parameters_conditions}
	0 \le \Izero<1, \qquad\quad	q>0, \qquad\quad p(t) \ge 0,\qquad\quad \Izero+\mathds{1}_{\{p(t)>0\}}>0,\qquad\quad t\geq 0.
\end{equation}
\end{subequations}
Specifically, in the Bass model, $p(t)>0$~for all~$t>0$ and~$\Izero=0$, and in the SI model, $p(t)\equiv 0$ and~$0<\Izero<1$. The expected adoption/infection level in the network~${\cal N}$ is~$f(t;{\cal N})$, see~\eqref{eq:number_to_fraction-general}. The average of~$f$ over the random graph~$\GCM$ is
\begin{equation*}
	\label{eq:E_G-CM}
   f^{\GCM}(t) := \mathbb{E}_{\GCM}\bigl[f(t)\bigr] = \sum_{G\in\GCMF}\mathbb{P}(\GCM=G)\,f(t;\mathcal{N}(G)).
	\end{equation*}
Finally, the expected adoption/infection level in the {\rm Bass/SI} model~{\rm (\ref{def:model},\ref{eqs:CM-network})} on a random graph~$\Ginfty$ satisfying Conditions~\ref{Assumption1}--\ref{Assumption4} is denoted by
\begin{equation}
	\label{eq:fRN}
	\fRN(t):=\lim_{M \to \infty} f^{\GCM}(t).
\end{equation}

\section{Exact reduction to a single ODE}
\label{sec:reduction}

In this section, we derive a single ODE governing the dynamics of the expected adoption/infection level in the Bass/SI model on infinite random networks. This ODE is exact, in the sense that its derivation does not rely on any approximation. As noted above, this equation was first obtained by Miller~\cite{Miller2011}, and rigorous edge-based justifications were subsequently provided by Decreusefond et al.~\cite{Decreusefond2012}, Janson et al.~\cite{JansonLuczakWindridge2014}, Board and Meyer-ter-Vehn~\cite{SSRN}, and Cocomello and Ramanan~\cite{CocomelloRamanan}.

\begin{theorem}
	\label{thm:f^CM}
Let~$\Ginfty$ be a random graph  satisfying Conditions~\ref{Assumption1}--\ref{Assumption4}. Then the expected adoption/infection level satisfies
\begin{subequations}
	\label{eqs:f^CM}
\begin{equation}
	\label{eq9}
	\fRN(t)=1-\Siso(t)\,\Psi(\theta(t)),
\end{equation}
where~$\Siso$ denotes the susceptibility probability of an isolated node, see~\eqref{def:Siso}, and~$\Psi(\theta)$ is the probability generating function defined in~\eqref{eq:Psi_definition}. The function~$\theta(t)$ satisfies the equation\footnote{$\theta(t)$ represents the susceptibility probability of a degree-one node in~$\Ginfty$ that can only be influenced through peer effects.}
\begin{equation}
	\frac{d\theta}{dt}=\frac{q}{\lambda}\Big(-\theta+\Siso\frac{\Psi'(\theta)}{\lambda}\Big),\qquad \theta(0)=1.
	\label{eq:theta_ODE}
\end{equation}
\end{subequations}
\end{theorem}
\begin{proof}
A complete proof of Theorem~\ref{thm:f^CM} appears in Section~\ref{sec:f^d-regular-proof}. We provide only a brief overview here and defer the technical details to that section. Denote the expected susceptibility level by
\begin{equation*}
	\label{def:SRN}
	\SRN:=1-\fRN,
\end{equation*}
and let~$\SBd$ denote the expected susceptibility level of degree-$d$ nodes. By the law of total expectation,
\begin{equation}
	\SRN = \sum_{d=0}^{\infty} {\rho_d} \, \SBd.
	\label{eq:Sbar-mix-by-degree}
\end{equation}
A degree-$d$ node remains susceptible if and only if it avoids infection both from external influences and from each of its~$d$ neighbors. On finite networks, cycles may introduce dependencies among the influences from different neighbors. However, these dependencies vanish in the infinite-population limit. Indeed, by Condition~\ref{Assumption3}, the expected number of cycles of length~$L$ through a degree-$d$ node is bounded by~$\alpha_d(\beta_\lambda)^L/M$, while the contribution of each cycle to the susceptibility probability decays super-exponentially with~$L$, as established by the funnel inequality (Theorem~\ref{thm:Funnel}). Consequently, the cumulative contribution of cycles is~$O(1/M)$ for fixed~$d$ and~$t$ (Lemma~\ref{lem:S_B_d-funnel}). Moreover, the influences from the modified neighbor branches become asymptotically independent (Lemma~\ref{lem:end-pf-d-reg}). Therefore, in the infinite-population limit, the susceptibility probability of a degree-$d$ node factorizes as
\begin{equation}
	\label{eq38}
	\SBd=\Siso\,\theta^{d},
\end{equation}
where~$\Siso$ denotes the probability that a node remains susceptible when only external influences are present and~$\theta(t)$ is the susceptibility probability of a degree-one node that can only be influenced by peer effects,\,\footnote{That is, a node with $\deg(j)=1$, $\Izero_j=0$, and~$p_j(t)\equiv 0$.} embedded in an otherwise infinite random network. Substituting~\eqref{eq38} in~\eqref{eq:Sbar-mix-by-degree} gives~\eqref{eq9} and~\eqref{def:Siso}.
		
To obtain the ODE~\eqref{eq:theta_ODE} for~$\theta(t)$, let~$\theta_d$ denote the susceptibility probability of a degree-one node that can only be influenced by peer effects, conditional on its unique neighbor having degree~$d$. By Condition~\ref{Assumption4}, the degree of the neighbor of a degree-one node follows the size-biased distribution~$\rho_{{\rm nbr},d}=\frac{d{\rho_d}}{\lambda}$. Hence, by the law of total expectation,
\begin{equation}
	\theta =\sum_{d=0}^{\infty}\rho_{{\rm nbr},d}\,\theta_d=\sum_{d=1}^{\infty} \frac{d {\rho_d}}{\la}\theta_d.
	\label{eq:SB1-mix-by-neighbordeg}
\end{equation}
By the indifference principle, the reduced master equation for~$\theta_d(t)$ is~\cite{Bass-boundary-18}
\begin{equation}
	\label{eq:theta_d}
	\frac{d\theta_d}{dt}+\frac{q}{\lambda}\,\theta_d=\frac{q}{\lambda}\, z_d(t),\qquad \theta_d(0)=1,
\end{equation}
where~$z_d$ denotes the susceptibility probability of the degree-$d$ neighbor of the degree-one node. Since the degree-one node under consideration can only adopt due to internal influences, it cannot cause its  neighbor to adopt. Therefore, this neighbor effectively behaves as a node of degree~$d-1$ in an otherwise infinite network, and so~$z_d=[S_{B_{d-1}}^{\mathcal{G}^\infty}]$. Substituting this expression together with~\eqref{eq38} into~\eqref{eq:theta_d} yields
\begin{equation*}
	\frac{d\theta_{d}}{dt}+\frac{q}{\lambda}\theta_{d}=\frac{q}{\lambda}\Siso\,\theta^{d-1}.
\end{equation*}
Multiplying both sides by~$\frac{d \rho_d}{\lambda}$ and summing over~$d$, we obtain
\begin{equation}
	\label{eq43}
	\frac{d}{dt}\sum_{d=1}^{\infty}\frac{d\rho_{d}}{\lambda}\theta_{d}=-\frac{q}{\lambda}\,\sum_{d=1}^{\infty}\frac{d\rho_{d}}{\lambda}\theta_{d}+\frac{q}{\lambda}\Siso\,\sum_{d=1}^{\infty}\frac{d\rho_{d}}{\lambda}\theta^{d-1}.
\end{equation}
Substituting~\eqref{eq:SB1-mix-by-neighbordeg} and recalling that~$\Psi'=\sum_{d=1}^{\infty}d\rho_d \theta^{d-1}$, equation~\eqref{eq43} reduces to~\eqref{eq:theta_ODE}.
\end{proof}
	
\begin{figure}
\begin{center}
	\scalebox{0.5}{\includegraphics{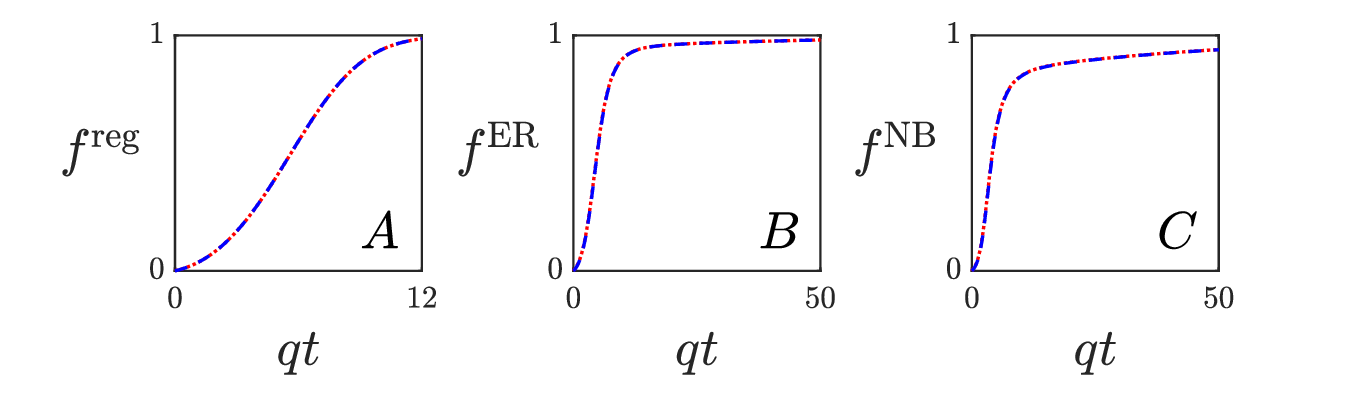}}
\end{center}
\caption{Expected adoption level in the Bass/SI model on infinite random networks. Dashed curves show the numerical solution of~{\rm (\ref{def:model},\ref{eqs:CM-network})} with~$M=10,000$ nodes, averaged over 10~simulations. Solid curves are the explicit expression~\eqref{eqs:f^CM}. Parameters: $p=0.001$,~$q=0.05$,~$\Izero=0$, and~$\lambda=3$. (A)~$\lambda$-regular networks. (B)~Erd\H{o}s--R\'enyi  networks. (C)~Negative-Binomial networks with~$r=2$.}	
	\label{fig:f-regular}
\end{figure}

Figure~\ref{fig:f-regular} demonstrates the excellent agreement between the explicit solution~\eqref{eqs:f^CM} and stochastic simulations on various infinite random networks.
	
\section{Convergence rate}
\label{sec:convergence-rate}

Social networks are inherently finite. It is therefore important to quantify how accurately results derived for infinite networks approximate their finite counterparts. For example, Theorem~\ref{Thm:Niu} shows that on complete networks with \( M \) nodes, the expected adoption/infection level converges to the corresponding infinite-population (compartmental) limit. The convergence rate in this case is \( O(1/M) \), see~\cite{FibichGolanSchochet2023}. In contrast, on circular networks with \( M \) nodes, the convergence to the infinite-circle limit is exponentially fast in \( M \) \cite{FibichGolanSchochet2023}. For \( n \)-dimensional Cartesian networks with \( M \) nodes, the convergence rate to the infinite \( n \)-dimensional Cartesian network is \( O\!\left(M^{-1/n}\right) \) \cite{OR-24}.

\begin{figure}[ht!]
	\begin{center}
		\scalebox{0.45}{\includegraphics{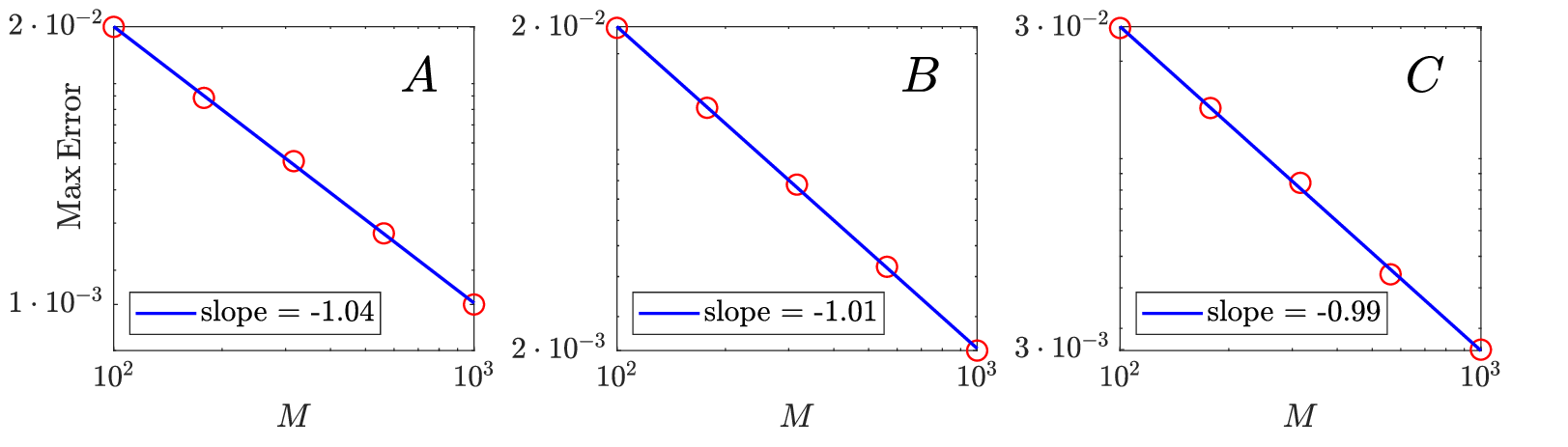}}
	\end{center}
	\caption{Maximum error \( \max_{0\leq t \leq T} | f^{\mathcal{G}^M}(t) - \fRN (t) | \) as a function of $M$, on a log--log scale (circles). Parameters: $p=0.1$, $q=1$, $\Izero=0$, $\lambda=3$, and~$T=5$. The dashed line is the fitted curve $\text{Max Error} \sim \alpha M^\beta$.  (A)~$\lambda$-regular networks. $\beta \approx -1.04$. (B)~ER networks. $\beta \approx -1.01$. (C) NB networks with~$r=2$.  $\beta \approx -0.999$.
	}
	\label{slopes}
\end{figure}

The methodology developed in this paper to prove Theorem~\ref{thm:f^CM} could, in principle, be extended to derive the convergence rate of the expected adoption/infection level on finite random networks toward its infinite-network counterpart. A rigorous treatment is currently an open problem which is left for future research. However, the derivation of Theorem~\ref{thm:f^CM}, and in particular the proof of Lemma~\ref{lem:S_B_d-funnel}, suggests that the difference between the expected adoption levels on finite and infinite random networks is of order \( O\!\left(1/M\right) \). Consequently, for the Bass/SI model~\eqref{def:model} on a \emph{finite} random network with \( M \) nodes, the adoption/infection level \( f^{\mathcal{G}^M}(t) \) is expected to converge to its infinite-size limit \( \fRN(t) \) at rate~\( 1/M \). This prediction is supported numerically in Figure~\ref{slopes} for regular, ER, and NB networks.

\section{Dependence on~$\lambda$}
   \label{sec:dependence-on-lambda}

In this section, we employ Theorem~\ref{thm:f^CM} to study families of infinite random networks~$\Ginfty(\lambda)$  that can be parameterized by their mean degree~$\lambda$ (see Definition~\ref{def_G_infty}).

\subsection{The limits~$\lambda\to\infty$ and~$\lambda\to0$}

We can compute explicitly the limits of~$\fGinftyLambda$ as~$\lambda\to0$ and as~$\lambda\to\infty$:
\begin{theorem}
	\label{thm:limit}
Consider the \textup{Bass/SI} model~{\rm (\ref{def:model},\ref{eqs:CM-network})} on~$\Ginfty(\lambda)$.
\begin{enumerate}
\item As~$\lambda\to0$, the expected adoption/infection level converges to that on isolated-node networks, i.e.,
\begin{equation*}
	\lim_{\lambda\to0}\fGinftyLambda(t)=f^{\rm isolated}(t),
\end{equation*}
where~$f^{\rm isolated}$ is defined in~\eqref{def:Siso}.

\item \label{cond2}
Suppose that
\begin{equation}
	\label{e10}
	\lim_{\lambda\to\infty}\frac{\nu(\lambda)}{\lambda}=1.
\end{equation}
Then, as~$\lambda\to\infty$, the expected adoption/infection level converges to that of the compartmental Bass/SI model~\eqref{def:f_compart}, i.e.,
\begin{equation}
	\label{eq5110}
	\lim_{\lambda\to\infty}\fGinftyLambda(t)=f^{\rm compart}(t).
\end{equation} 
\end{enumerate}
\end{theorem}
\begin{proof}
See Appendix~\ref{proof:lem_limit}.
\end{proof}

The result of Theorem~\ref{thm:limit} is intuitive. As~$\lambda\to0$, nodes become isolated, and the adoption/infection level converges to that on an isolated-node network. In the opposite regime, let~$D_\lambda$ denote the degree of a randomly chosen node in~$\Ginfty(\lambda)$, and define the normalized degree~$Y_\lambda:=\frac{D_\lambda}{\lambda}$. If Condition~\eqref{e10} holds, then using~\eqref{def:lambda} we obtain
\begin{equation*}
   \label{var_Y}
	\lim_{\lambda\to\infty}\Var\left(Y_{\lambda}\right)=\lim_{\lambda\to\infty}\frac{\Var\left(D_{\lambda}\right)}{\lambda^2 }=\lim_{\lambda\to\infty}\frac{\mu_2 (\lambda)+\lambda-\lambda^2 }{\lambda^2 }=\lim_{\lambda\to\infty}\frac{\nu(\lambda)}{\lambda}-1+\frac{1}{\lambda}=0.
\end{equation*}
Thus, \emph{Condition~\eqref{e10} implies that the degree distribution concentrates around its mean~$\lambda$ as~$\lambda\to\infty$.	%, that is, $\rho_d\to\mathds{1}_{\{d=\lambda\}}$. 
	In other words, the network approaches a $\lambda$-regular network} (see Section~\ref{sec:lambda_regular}). Consequently,
\begin{equation*}
	f^{\mathcal{G}^{\infty}(\lambda)}(t)\sim f^{\rm reg}(t;\lambda),\qquad \lambda\to\infty.
\end{equation*}
In Theorem~\ref{lem:limit_reg} below we will see that as~$\lambda\to\infty$, the expected adoption/infection level in~$\lambda$-regular networks converges to that in the compartmental Bass/SI model, i.e.,
\begin{equation*}
	\label{e201}
	\lim_{\lambda\to\infty}f^{\rm reg}(t;\lambda)=f^{\rm compart}(t),\qquad t\geq 0.
\end{equation*}
Combining these two relations yields the limit~\eqref{eq5110}.
	
The limit~\eqref{eq5110} holds for regular and ER networks (Sections~\ref{sec:lambda_regular} and~\ref{sec:ER}). However, it does not hold for Negative-Binomial (NB) networks, for which Condition~\eqref{e10} is not satisfied (Section~\ref{example_NB}).

\subsection{Monotonicity of~$\fGinftyLambda$ in~$\lambda$}
	\label{sec:monotonicity_lambda}

The exact reduction to a single ODE allows us to investigate how network structure affects the spreading dynamics. In particular, a natural question is whether~$\fGinftyLambda(t)$ increases monotonically with the mean degree~$\lambda$. The answer is not immediate: as~$\lambda$ increases, each node can be influenced by more neighbors, but the influence exerted by each neighbor becomes weaker; see~\eqref{eq:CM-network}. Previous studies have shown that, for certain network structures, distributing a fixed total incoming edge weight among many weak edges yields a higher expected adoption/infection level in the Bass/{\rm SI} model than concentrating it on a few strong edges.\footnote{For example, on complete networks, the expected adoption level increases with the network size~\cite[Lemma 3.1]{Bass-monotone-convergence-23}; the expected adoption/infection level on the infinite line is lower than on an infinite complete network~\cite[Lemma 10]{OR-10}.} Intuitively, if edge weights are interpreted as rates of random contact events, increasing~$\lambda$ distributes these contacts among more neighbors, reducing repeated contacts with the same individuals and potentially facilitating spreading. 

The following lemma establishes sufficient conditions for this monotonicity to hold on configuration model networks.
\begin{lemma}
		\label{lem:f_RN_increasing_in_lambda}
Consider the \textup{Bass/SI} model~{\rm (\ref{def:model},\ref{eqs:CM-network})} on~$\Ginfty(\lambda)$. Assume that:
\begin{enumerate}
\item The probability generating function admits the representation~\[\Psi(\theta;\lambda)\equiv\Phi(z),\qquad z:=\lambda(1-\theta).\]

\item For all~$z>0$, the function~$\Phi(z)$ is monotonically decreasing in~$z$.
\end{enumerate}  
Then, for any~$t>0$, the function~$\fGinftyLambda(t)$~is monotonically increasing in~$\lambda$.
\end{lemma}
\begin{proof}
See Appendix~\ref{sec:Proof_decreasing_lambda}.
\end{proof}

The sufficient conditions for monotonicity in Lemma~\ref{lem:f_RN_increasing_in_lambda} are satisfied by ER networks where $\Phi(z) = e^{-z}$, see~\eqref{eq:Psi-EN}, and by Negative-Binomial networks where $\Phi(z) = (\tfrac{r}{r+z})^r$, see~\eqref{eq:Psi-NB}. Although they do not hold for regular networks, a similar argument shows that~$f^{\rm reg}(t;\lambda)$ is also monotonically increasing in~$\lambda$ (Theorem~\ref{lem:limit_reg}). The monotonicity property, however, does not hold for every one-parameter family~$\Ginfty(\lambda)$. To illustrate this, we introduce the following example.

\begin{example}
For~$\lambda=2,3,\ldots$, the random {\bf isolated/regular graph} is defined as the configuration model with degree distribution\,\footnote{ The coefficients in~\eqref{eq:rho_d_decreasing} are chosen so that the mean degree equals~$\lambda$.}
 \begin{equation}
	\label{eq:rho_d_decreasing}
	\rho_d=\left(1-\frac{1}{\lambda}\right)\mathds{1}_{\{d=0\}}
	+\frac{1}{\lambda}\mathds{1}_{\{d=\lambda^2 \}},\qquad d=0,1,2, \ldots
\end{equation}
Thus, the isolated/regular graph is the disjoint union of two components: a graph of isolated nodes containing a fraction $1-\frac{1}{\lambda}$ of the nodes, and a $d$-regular graph with $d=\lambda^2$ containing the remaining fraction $\frac{1}{\lambda}$ of the nodes. Since this graph is a special case of the configuration model, it satisfies Conditions~\ref{Assumption1}--\ref{Assumption4}; see Lemma~{\rm \ref{lem:random_graphs_conditions}}.
\end{example}

\begin{figure}[ht!]
	\begin{center}
		\scalebox{0.45}{\includegraphics{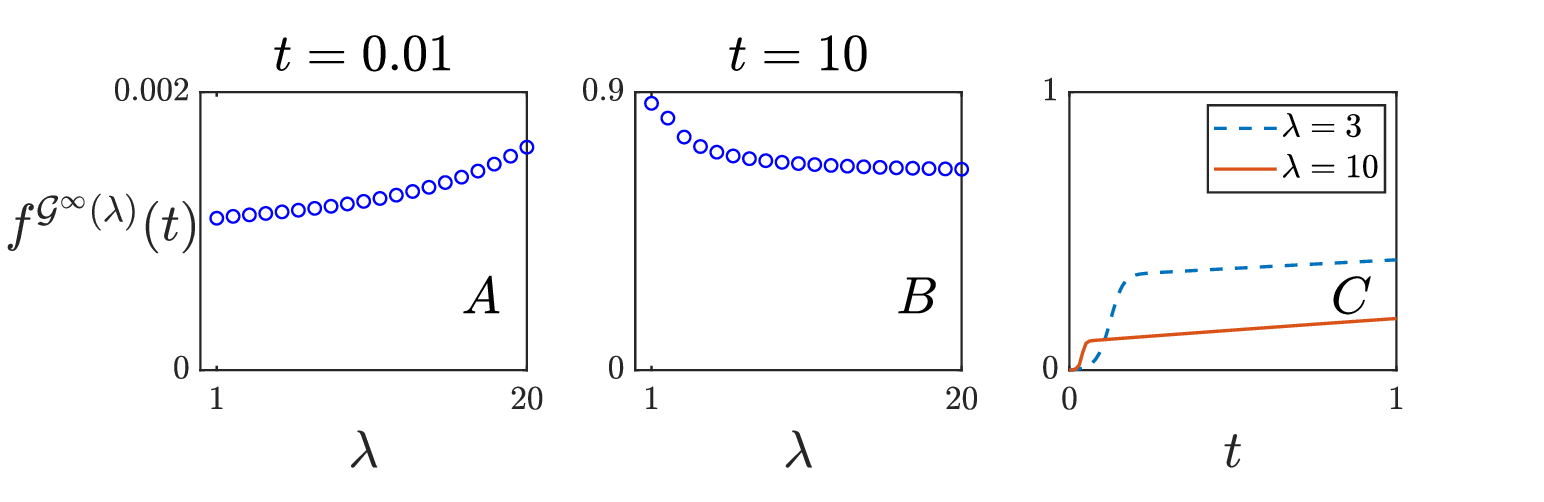}}
	\end{center}
		\centering
\caption{(A) Expected adoption level in the Bass/SI model~(\ref{def:model},\ref{eqs:CM-network}) on the isolated/regular network~\eqref{eq:rho_d_decreasing}  at~$t=0.01$ as a function of~$\lambda$. (B) Same as in panel~(A), but at~$t=10$. (C) The expected adoption level as a function of time for~$\lambda=3$ (dashed curve) and~$\lambda=10$ (solid curve). Parameters: $p=0.1$,~$q=20$, and~$\Izero=0$.}
		\label{fig_f_decreasing}
	\end{figure}

\begin{lemma}
	\label{lem:non_monotone}
Let $\Ginfty(\lambda)$ be the isolated/regular network defined in~\eqref{eq:rho_d_decreasing}, with $p(t)\equiv p>0$ and $\Izero=0$. Then $\fGinftyLambda(t)$~is monotonically increasing in~$\lambda$ for small~$t$, but monotonically decreasing in~$\lambda$ for large~$t$.
\end{lemma}
\begin{proof}
See Appendix~\ref{non_monotone_family}.
\end{proof}
The reversal of monotonicity in $\lambda$ over time, established in Lemma~\ref{lem:non_monotone}, is illustrated in Figure~\ref{fig_f_decreasing}, and is further analyzed in Footnote~\ref{foot:8}.

\subsection{Lower and upper bounds}
	\label{sec:lower_upper_bounds}

By combining the monotonicity property of~$\fGinftyLambda(t)$ with its limits as~$\lambda\to0$ and~$\lambda\to\infty$, we obtain lower and upper bounds on the adoption/infection level for  networks of the one-parameter family~$\{\Ginfty(\lambda)\}_{0<\lambda<\infty}$:
\begin{theorem}
	\label{thm1}
Consider the \textup{Bass/SI} model~{\rm (\ref{def:model},\ref{eqs:CM-network})} on~$\Ginfty(\lambda)$, see Definition~{\rm \ref{def_G_infty}}. Then, for any~$0<\lambda<\infty$:
\begin{itemize}
\item The function~$\fGinftyLambda(t)$ satisfies the lower bound
\begin{equation}
	\label{lowerbound}
	\fGinftyLambda(t) > f^{\rm isolated}(t),\qquad t>0.
\end{equation}
	
\item Assume that Condition~\eqref{e10} holds and that the assumptions of Lemma~{\rm \ref{lem:f_RN_increasing_in_lambda}} are satisfied. Then~$\fGinftyLambda(t)$ satisfies the upper bound
\begin{equation}
	\label{b4}
	\fGinftyLambda(t) < f^{\rm compart}(t), \qquad t>0.
\end{equation}
\end{itemize}
\end{theorem}
\begin{proof}
The bounds follow directly from Theorem~\ref{thm:limit} and Lemma~\ref{lem:f_RN_increasing_in_lambda}.
\end{proof}
	
The lower bound~\eqref{lowerbound} follows directly from the {\em dominance principle}~\cite{Bass-boundary-18}. The upper bound~\eqref{b4}, however, is new. Indeed, in~\cite{FibichLevin-Chaos2024}, it was shown that~$f^{\rm compart}(t)$ serves as an upper bound for the expected adoption/infection level~$f(t)$ in any network satisfying the homogeneity property~$\Izero_j\equiv \Izero$,~$p_j\equiv p$, and~$q_j\equiv q$ for all~$j\in\mathcal{M}$, where
\begin{equation}
	\label{def:q_j}
	q_j:=\sum_{k\in\mathcal{M}} q_{k\to j}.
\end{equation} 
In the present setting, however, \(q_j=\frac{q}{\lambda} \deg(j)\), see~\eqref{eq:CM-network}, and so the infinite random networks~\eqref{eq:CM-network} are \emph{heterogeneous} with respect to~$\{q_j\}$. Consequently, the upper bound~\eqref{b4} does not follow from~\cite{FibichLevin-Chaos2024}. Theorem~\ref{thm1} therefore extends the universality of the upper bound~$f^{\rm compart}$ to infinite random networks that are heterogeneous in~${q_j}$. Note, however, that~$f^{\rm compart}$ is not a universal upper bound for all infinite random networks~$\Ginfty$. For example, the bound fails for NB networks (see Lemma~\ref{lem:NB_infty}).

\section{The SI model on infinite random networks}
	\label{sec:SI}

Consider an infinite random graph~$\Ginfty$ satisfying Conditions~\ref{Assumption1}--\ref{Assumption4}. The SI model on~$\Ginfty$ is obtained by setting 
\begin{equation}
		\label{p_zero}
		p(t):=0
\end{equation}
in~\eqref{eqs:CM-network}. By~\eqref{eqs:f^CM}, the expected infection level, defined by~$\fRN_{\rm SI}(t):=\fRN(t;p=0)$, is given by
\begin{subequations}
	\label{eqs:f^RN_SI}
\begin{equation}
	\label{eq9_SI}
	\fRN_{\rm SI}(t)=1-(1-\Izero)\Psi(\theta_{\rm SI}(t)),
\end{equation}
where~$\theta_{\rm SI}(t):=\theta(t;p=0)$ is the solution of the autonomous differential equation
\begin{equation}
	\frac{d\theta}{dt}=\frac{q}{\lambda}\Big(-\theta+(1-\Izero)\frac{\Psi'(\theta)}{\lambda}\Big),\qquad \theta(0)=1.
	\label{eq:y-CM_SI}
\end{equation}
\end{subequations}

%\begin{enumerate}[label=\Roman*.]
%	\item When~$X=0$, the expected final infection level~$f_{\rm SI}^{\rm final}$ is continuous at~$\Izero=0$, it increases monotonically with~$\Izero$  for~$0<\Izero<1$, and it approaches~$1$ as~$\Izero\to1$, see Figure~\ref{fig:f_infty_i0_discontinuity_ER}A.
%	
%	\item When~$0<X<1$,~$f_{\rm SI}^{\rm final}$~has a jump discontinuity at~$\Izero=0$, from~$0$ to~$X$, it increases monotonically with~$\Izero$ for~$0<\Izero<1$, and it approaches~$1$ as~$\Izero\to1$, see Figure~\ref{fig:f_infty_i0_discontinuity_ER}B.
%	
%	\item  When~$X=1$, see Figure~\ref{fig:f_infty_i0_discontinuity_ER}C,
%\end{enumerate}

The quantity of most interest in epidemiological models is the \textbf{expected final infection level}
\begin{equation}
   \label{eq:f_SI_infty-def}
	f^{\rm final}_{\rm SI}(\Izero) := \lim_{t\to\infty}f_{\rm SI}^{\Ginfty}(t;\Izero).
\end{equation}

When~$\Izero=0$, the expected final infection level is~$0$, since no nodes are initially infected. When $\Izero=1$, the expected final infection level is $1$, as all nodes are already infected at $t=0$. For the nontrivial regime $0<\Izero<1$, one can use~\eqref{eqs:f^RN_SI} to obtain a closed-form  expression for the expected final infection level in terms of the initial infection level~$\Izero$ and the network structure (via~$\Psi$ and~$\lambda$).  Note that this form has already been obtained by Miller~\cite{Miller2011}.
\begin{lemma}
	\label{lem:theta_SI_infty}
Let~$0<\Izero<1$. Then the expected final infection level in the SI model~\textup{(\ref{def:model},\ref{eqs:CM-network},\ref{p_zero})} on a random graph~$\Ginfty$ satisfying Conditions~\ref{Assumption1}--\ref{Assumption4} is given by
\begin{subequations}
		\label{eqs:f_SI_infty}
\begin{equation}
	\label{eq:f_SI_infty}
	f_{\rm SI}^{\rm final}(\Izero)=1-(1-\Izero)\Psi(\theta_{\rm SI}^{\rm final}),
\end{equation}	
where~$\theta_{\rm SI}^{\rm final}$ is the unique solution in~$[0,1)$ of the equation 
\begin{equation}
	\label{eq208}
	\theta_{\rm SI}^{\rm final}=(1-\Izero)\frac{\Psi'(\theta_{\rm SI}^{\rm final})}{\lambda}.
\end{equation}
\end{subequations}
\end{lemma}
\begin{proof}
See Appendix~\ref{app:proof-SI}.
\end{proof}

\begin{figure}[H]
\begin{center}
	\scalebox{0.5}{\includegraphics{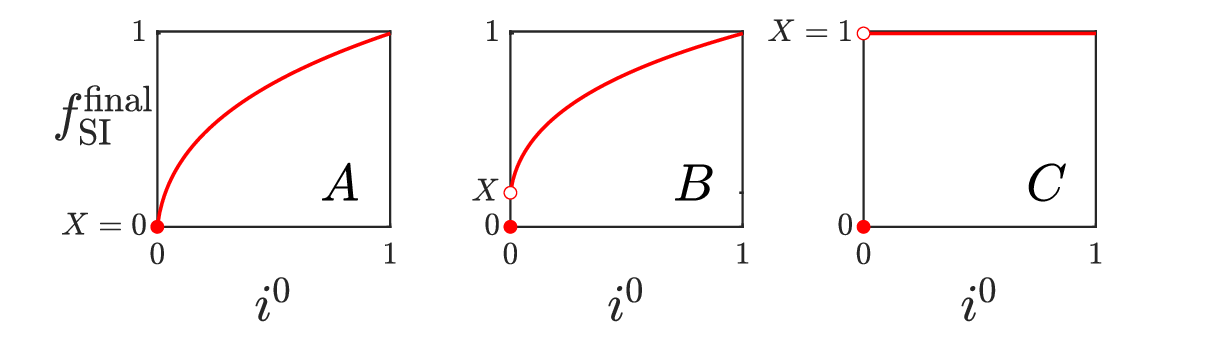}}
\end{center}
\caption{Demonstration of the three scenarios for the expected final infection level in the SI model as a function of the initial infection level on infinite random networks. (A)~$X=0$: ER network with~$\lambda=0.9$ (${\nu^{\rm ER}}=0.9$). 
(B)~$0<X<1$: ER network with~$\lambda=1.1$ (${\nu^{\rm ER}}=1.1$). 
(C)~$X=1$: $3$-regular network ($\rho_0=\rho_1=0$).
 }
	\label{fig:f_infty_i0_discontinuity_ER}
\end{figure}

Expression~\eqref{eqs:f_SI_infty} reveals that {\bf the qualitative dependence of~$f_{\rm SI}^{\rm final}$ on~$\Izero$ falls into three distinct scenarios}, illustrated in Figure~\ref{fig:f_infty_i0_discontinuity_ER}.
The scenario that arises is determined by the network structure, specifically by the probabilities of nodes having degrees 0, 1, and 2, and by the mean excess degree:
\begin{theorem}
	\label{thm:three_scenarios}
Consider the \textup{SI} model~{\rm (\ref{def:model},\ref{eqs:CM-network},\ref{p_zero})} on a random graph~$\Ginfty$ satisfying Conditions~\ref{Assumption1}--\ref{Assumption4}. Then
\begin{equation}
	\label{f_SI_infty_edge_cases}
	f_{\rm SI}^{\rm final}(\Izero=0)=0, \qquad f_{\rm SI}^{\rm final}(\Izero=1)=1.
\end{equation}
Furthermore:
\begin{enumerate}[label=\Roman*.]
		
\item If either $\nu<1$, or $\nu=1$ and $\rho_0+\rho_2<1$, then $f_{\rm SI}^{\rm final}(\Izero)$ is continuous at $\Izero=0$. In addition, $f_{\rm SI}^{\rm final}$~increases monotonically with $\Izero$ for $0<\Izero<1$, and $f_{\rm SI}^{\rm final}(\Izero)\to1$ as $\Izero\to1$, see Figure~{\rm \ref{fig:f_infty_i0_discontinuity_ER}A}.
		
\item  If either $\nu>1$ and $\rho_0+\rho_1>0$, or $\nu=1$, $\rho_0+\rho_2=1$, and $\rho_0,\rho_2>0$, then $f_{\rm SI}^{\rm final}(\Izero)$ has a jump discontinuity at $\Izero=0$, from $0$ to $X:=\lim_{\Izero\to0} f_{\rm SI}^{\rm final}(\Izero)$, where $0<X<1$ equals the size of the giant component, see~\eqref{eq:GC-ER}. In addition, $f_{\rm SI}^{\rm final}$ increases monotonically with $\Izero$ for $0<\Izero<1$, and 	$f_{\rm SI}^{\rm final}(\Izero)\to1$ as $\Izero\to1$, see Figure~{\rm \ref{fig:f_infty_i0_discontinuity_ER}B}.

\item If either $\nu>1$ and $\rho_0=\rho_1=0$, or $\nu=1$ and $\rho_2=1$, then
\begin{equation}
			\label{reg_phase_transition}
			f_{\rm SI}^{\rm final}(\Izero)
			=\begin{cases}
				0, & \Izero=0,\\
				1, & 0<\Izero\le1,
			\end{cases}
\end{equation}
see Figure~{\rm \ref{fig:f_infty_i0_discontinuity_ER}C}.
		
	\end{enumerate}
\end{theorem}
\begin{proof}
	See Section~\ref{sec:lemma_three_conds}.
\end{proof}

Let us interpret the result of Theorem~\ref{thm:three_scenarios}.  By Lemma~\ref{lem_final_SI} below, $\lim_{\Izero\to0}f_{\rm SI}^{\rm final}(\Izero)=X$, where~$X$ denotes the size of the giant component (see Section~\ref{sec:GC_review}). Cases (I), (II), and~(III) in Theorem~\ref{thm:three_scenarios} correspond to the regimes $X=0$, $0<X<1$, and~$X=1$, respectively. Accordingly, $f_{\rm SI}^{\rm final}(\Izero)$~is continuous at $\Izero = 0$ in case~(I), but exhibits a jump discontinuity at $\Izero=0$ in cases~(II) and~(III). In cases~(I) and~(II), a positive fraction of nodes does not belong to the giant component. Consequently,  $f_{\rm SI}^{\rm final}(\Izero) < 1$ for any $\Izero <1$, and thus $f_{\rm SI}^{\rm final}(\Izero)$ increases monotonically with~$\Izero$. In case~(III), all nodes belong to the giant component, and therefore $f_{\rm SI}^{\rm final}(\Izero) = 1$ for all $\Izero \in (0, 1]$. 

%We can relate the qualitative dependence of~$f_{\rm SI}^{\rm final}$ on~$\Izero$ to the giant component:
%\begin{enumerate}[label=\Roman*.]
%	\item When either~${\nu}<1$ or when~${\nu}=1$ and~$\rho_0+\rho_2<1$, there is no giant component, and so the expected final infection level approaches zero as~$\Izero\to 0$.
%	Hence,~$f_{\rm SI}^{\rm final}$ is continuous at~$\Izero=0$.
%	
%	\item When either~${\nu}>1$ and~${\rho_0+\rho_1>0}$,
%	or when~${\nu}=1$ and~$\rho_0+\rho_2=1$ and~$\rho_0,\rho_2>0$, the giant component contains a positive fraction of the nodes.
%	Consequently,~$f_{\rm SI}^{\rm final}$ has a jump discontinuity at~$\Izero=0$: it jumps from~$0$ to~$X(\lambda)<1$ (the size of the GC).
%	
%	\item  When either~${\nu}>1$ and~$\rho_0=\rho_1=0$, or when~${\nu}=1$ and~$\rho_2=1$, then the giant component contains all the nodes.
%	Hence,~$f_{\rm SI}^{\infty}(\Izero)$ is given by~\eqref{reg_phase_transition},
%	see Figure~\ref{fig:f_infty_i0_discontinuity_ER}C.
%\end{enumerate}

\subsection{Proof of Theorem~\ref{thm:three_scenarios}}	
\label{sec:lemma_three_conds}

In this section, we present a series of lemmas that together lead to Theorem~\ref{thm:three_scenarios}.
 
\begin{lemma}
		\label{lem:theta_SI_positive}
		Let~$0<\Izero<1$. Then $0<\Izero\leq f_{\rm SI}^{\rm final}(\Izero)\leq 1$, and~$f_{\rm SI}^{\rm final}(\Izero)=\Izero$  if and only if~$\rho_0=1$ (isolated-node network).
	\end{lemma}
\begin{proof}
See Appendix~\ref{app:proof-SI}.
\end{proof}

Thus, in isolated-node networks ($\rho_0=1$), the expected final infection level equals the initial infection level, since the epidemic cannot spread. In all other networks ($\rho_0<1$), a positive fraction of nodes becomes infected through peer transmission, and therefore the expected final infection level is strictly greater than the initial infection level. 

Whether the epidemic eventually spreads throughout the entire network depends on the presence of isolated or degree-one nodes:
\begin{lemma}
		\label{lem:theta_SI2}
		Let~$0<\Izero<1$.
		Then~$f_{\rm SI}^{\rm final}(\Izero)=1$ if and only if~$\rho_0=\rho_1=0$. 
\end{lemma}
\begin{proof}
	See Appendix~\ref{app:proof-SI}.
\end{proof}
	
We can interpret Lemma~\ref{lem:theta_SI2} in graph-theoretic terms by examining the fraction of degree-two nodes:
	\begin{itemize}
		\item If~$\rho_0=\rho_1=0$ and~$\rho_2<1$, then the graph is connected (up to a vanishing fraction of nodes) with probability one~\cite{FedericoHofstad2017,vdHofstad2017}. Hence, any~$0<\Izero\ll1$ suffices for the epidemic to spread throughout the entire network.
		
		\item If~$\rho_0=\rho_1=0$ and~$\rho_2=1$, the network consists of disjoint cycles whose lengths tend to infinity as~${M\to\infty}$~\cite{TishbyPRE2023}. For any $0<\Izero\ll1$, the probability  that such a large cycle contains at least one initially infected node tends to one as $M\to\infty$. Consequently, the epidemic spreads along every cycle, and therefore throughout the entire network.
	\end{itemize}
	
		When~$\rho_0+\rho_1>0$, the function~$f_{\rm SI}^{\rm final}(\Izero)$ is strictly increasing in~$\Izero$:
\begin{lemma}
	\label{lem:three}
	If~$\rho_0+\rho_1>0$, then~$f_{\rm SI}^{\rm final}(\Izero)$ is strictly increasing in~$\Izero$ for~$0\leq\Izero \le 1$.
\end{lemma}
\begin{proof}
	See Appendix~\ref{app:proof-SI}.
\end{proof}	
	
In epidemics, the number of initially infected individuals is typically several orders of magnitude smaller than the total population size. Hence, $\Izero$ is extremely small, which motivates studying the limit of $f_{\rm SI}^{\rm final}$ as $\Izero \to 0$. We now show that this limit equals the size of the giant component.
\begin{lemma}
		\label{lem_final_SI}
Consider the \textup{SI} model~{\rm (\ref{def:model},\ref{eqs:CM-network},\ref{p_zero})} on a random graph~$\Ginfty$ satisfying Conditions~\ref{Assumption1}--\ref{Assumption4}. Then
$\lim_{\Izero\to0}f_{\rm SI}^{\rm final}(\Izero)=X$, where~$X$ is the size of the giant component in~$\Ginfty$, given by~\eqref{eq:GC-ER}.
\end{lemma}
\begin{proof}
	See Appendix~\ref{app:proof-SI}.
\end{proof}
Thus, as~$\Izero\to0$, only nodes belonging to the giant component eventually become infected. Intuitively, every node in the giant component becomes infected because, for any $0<\Izero\ll1$, an infinite giant component contains at least one initially infected node with probability one. In contrast, nodes outside the giant component belong to small fragments whose probability of containing an initially infected node vanishes as~$\Izero\to0$. 

\begin{lemma}
	\label{lem_final_SI-i^0->1}
	Consider the \textup{SI} model~{\rm (\ref{def:model},\ref{eqs:CM-network},\ref{p_zero})} on a random graph~$\Ginfty$ satisfying Conditions~\ref{Assumption1}--\ref{Assumption4}.  Then
	$\lim_{\Izero\to 1}f_{\rm SI}^{\rm final}(\Izero)=1$.
\end{lemma}
\begin{proof}
By Lemma~\ref{lem:theta_SI_positive}, we have $\Izero\leq f_{\rm SI}^{\rm final}(\Izero)\leq 1$. Hence, the desired result follows. 
\end{proof}

We now combine Lemmas~\ref{lem:theta_SI_infty}--\ref{lem_final_SI-i^0->1} to prove Theorem~\ref{thm:three_scenarios}.
\begin{proof}[\bf Proof of Theorem~{\rm \bf }\ref{thm:three_scenarios}]
	
	Equation~\eqref{f_SI_infty_edge_cases} follows from the model definition.
\begin{enumerate}
\item Assume~${\nu}< 1$ or~${\nu}= 1$ and~$\rho_0+\rho_2<1$. By Lemma~\ref{lem_final_SI},~$\lim_{\Izero\to0}f_{\rm SI}^{\rm final}=X$, where~$X$ is the size of the giant component. By Lemma~\ref{lem:CG-X}, $X=0$. Hence, $\lim_{\Izero\to 0} f_{\rm SI}^{\rm final}(\Izero)=0=f_{\rm SI}^{\rm final}(0)$, and so $f_{\rm SI}^{\rm final}(\Izero)$ is continuous at~$\Izero=0$. Since $\rho_0+\rho_1>0$ (see Lemma~\ref{lem:rho_0+rho_1>0}), $f_{\rm SI}^{\rm final}(\Izero)$ is strictly increasing in~$\Izero$ for $0<\Izero<1$ by Lemma~\ref{lem:three}. Finally, $\lim_{\Izero\to 1}f_{\rm SI}^{\rm final}(\Izero)=1$ by Lemma~\ref{lem_final_SI-i^0->1}. 
		
\item Assume either~${\nu} > 1$ and~$\rho_0+\rho_1>0$, or~${\nu}=1$ and~$\rho_0+\rho_2=1$ and~$\rho_0,\rho_2>0$. By Lemma~\ref{lem:CG-X}, $0<X<1$. By Lemma~\ref{lem_final_SI} and \eqref{f_SI_infty_edge_cases}, $\lim_{\Izero\to 0} f_{\mathrm{SI}}^{\rm final}(\Izero)=X>0=f_{\mathrm{SI}}^{\rm final}(0)$, and so~$f_{\rm SI}^{\rm final}(\Izero)$ has a jump discontinuity at~$\Izero=0$. Since $\rho_0+\rho_1>0$,  Lemma~\ref{lem:three} implies that~$f_{\rm SI}^{\rm final}(\Izero)$ is strictly increasing in~$\Izero$ for~$0<\Izero<1$. Finally, $\lim_{\Izero\to 1}f_{\rm SI}^{\rm final}(\Izero)=1$ by Lemma~\ref{lem_final_SI-i^0->1}.
		
\item Assume either~${\nu} > 1$ and~$\rho_0=\rho_1=0$, or~$\rho_2=1$. In either case, we have~$\rho_0=\rho_1=0$, and the result follows by Lemma~\ref{lem:theta_SI2} and equation \eqref{f_SI_infty_edge_cases}.
\end{enumerate}
	
\end{proof}	

\subsection{Phase transition}
\label{Phase_transition_SI}

Recall that infinite random graphs~$\Ginfty(\lambda)$ may undergo a phase transition as~$\lambda$ varies (Section~\ref{sec:GC_review}). It is therefore natural to ask whether a similar phenomenon occurs for the expected final infection level.
\begin{definition}
	\label{definition_phase_transition}
We say that the expected final infection level~$f_{\rm SI}^{\rm final}(\lambda)$ undergoes a phase transition at~$\lambda_c>0$ if $f_{\rm SI}^{\rm final}(\lambda)\equiv 0$ for~$0<\lambda\leq\lambda_c$ and $f_{\rm SI}^{\rm final}(\lambda)>0$ for~$\lambda>\lambda_c$.
\end{definition}
	
We then have the following result. 
\begin{lemma}
		\label{lem65}
For any~$0<\Izero\leq 1$, the expected final infection level~$f_{\rm SI}^{\rm final}(\lambda;\Izero)$ is smooth in~$\lambda$ and does not undergo a phase transition. In contrast, the limit~$\displaystyle\lim_{\Izero\to0}f_{\rm SI}^{\rm final}(\lambda;\Izero)$ undergoes a phase transition at some~${\lambda_c>0}$ if and only if~$\nu(\lambda)<1$ for~$0<\lambda<\lambda_c$ and~$\nu(\lambda)>1$ for~$\lambda>\lambda_c$.
\end{lemma} 
\begin{proof}
	See Appendix~\ref{app:proof-SI}.
\end{proof}

\section{The Bass model on infinite random networks} 
  \label{sec:Bass}
	
Consider an infinite random graph~$\Ginfty$ satisfying Conditions~\ref{Assumption1}-\ref{Assumption4}. The Bass model on~$\Ginfty$ is obtained by setting 
\begin{equation}
		\label{p_positive}
		\Izero:=0
\end{equation}
in~\eqref{eqs:CM-network}. By~\eqref{eqs:f^CM}, the expected adoption level, defined by~$\fRN_{\rm Bass}(t):=\fRN(t;\Izero=0)$, is given by 
\begin{subequations}
	\label{eqs:f^RN_Bass}
\begin{equation}
	\label{eq9_Bass}
	\fRN_{\rm Bass}(t)=1-e^{-P(t)}\Psi(\theta_{\rm Bass}(t)),\qquad P(t):=\int_{0}^{t}p(\tau)\,d\tau,
\end{equation}
where~$P(t)$ denotes the cumulative external influence up to time~$t$, and~$\theta_{\rm Bass}(t):=\theta(t;\Izero=0)$ is the solution of the non-autonomous differential equation
\begin{equation}
	\frac{d\theta}{dt}=\frac{q}{\lambda}\Big(-\theta+e^{-P(t)}\frac{\Psi'(\theta)}{\lambda}\Big),\qquad \theta(0)=1.
		\label{eq:y-CM_Bass}
\end{equation}
\end{subequations}
	
Denote by~$\Pinfty:=\lim_{t\to\infty}P(t)$ the {\em total cumulative external influence} experienced by a node. Most existing studies assume a constant external influence rate~$p$, in which case $\Pinfty = \infty$. To the best of our knowledge, the case of a time-decaying influence rate~$p(t)$, for which $0 < \Pinfty < \infty$, has not been previously studied. Such a scenario may arise, for example, when external influence is driven by an advertising campaign that operates only for a limited period.

The value of $\Pinfty$ determines the \textbf{expected final adoption level}
\begin{equation}
	\label{eq:f_Bass_infty-def} 
	f^{\rm final}_{\rm Bass}(\Pinfty):=\lim_{t\to\infty}f_{\rm Bass}^{\Ginfty}(t;p(t)).
\end{equation}

\begin{lemma}
	\label{lem:theta_Bass}
Consider the Bass model~\textup{(\ref{def:model},\ref{eqs:CM-network},\ref{p_positive})} on a random graph~$\Ginfty$ satisfying Conditions~\ref{Assumption1}--\ref{Assumption4}. Then:
\begin{enumerate}
\item If~$\Pinfty=\infty$, then
\begin{equation}
	\label{eq:f_Bass_infty}
	f^{\rm final}_{\rm Bass}(\Pinfty)=1.
\end{equation}

\item If~$0<\Pinfty<\infty$, then
\begin{subequations}
	\label{eqs:f_Bass_infty_finite}
	\begin{equation}
		\label{eq:f_Bass_infty_finite}
					f^{\rm final}_{\rm Bass}(\Pinfty)=1-e^{-\Pinfty}\Psi\!\bigl(\theta^{\rm final}_{\rm Bass}\bigr),
				\end{equation}
where~$\theta^{\rm final}_{\rm Bass}$ is the unique solution in~$[0,1)$ of
\begin{equation}
			\label{eq:theta_Bass_infty}
	\theta^{\rm final}_{\rm Bass}=e^{-\Pinfty}\frac{\Psi'(\theta^{\rm final}_{\rm Bass})}{\lambda}.
\end{equation}
\end{subequations}
\end{enumerate}
\end{lemma}
\begin{proof}
	See Appendix~\ref{appendix:lem:theta_Bass}.
\end{proof}

Thus, when~$\Pinfty=\infty$, the total cumulative external influence is sufficiently large to ensure that all nodes eventually adopt, regardless of the network structure. In contrast, when~$0 < \Pinfty < \infty$, whether the entire population ultimately adopts depends on the underlying network structure.
	
The expected final adoption level in the Bass model and the expected final infection level in the SI model are directly related:
\begin{lemma}
	\label{lem:Bass_SI_equivalence}
Consider the \textup{Bass} model~{\rm (\ref{def:model},\ref{eqs:CM-network},\ref{p_positive})} and the \textup{SI} model~{\rm (\ref{def:model},\ref{eqs:CM-network},\ref{p_zero})} on a random graph~$\Ginfty$ satisfying Conditions~\ref{Assumption1}--\ref{Assumption4}. Then
	\begin{equation}
			\label{eq:Bass_SI_equivalence}
			f^{\rm final}_{\rm Bass}(\Pinfty)=f_{\rm SI}^{\rm final}(\Izero_{\rm eff}),\qquad 		\Izero_{\rm eff}:=1-e^{-\Pinfty}.
		\end{equation}
\end{lemma}
\begin{proof}
The result follows directly from the expressions~\eqref{eqs:f_SI_infty} and~\eqref{eqs:f_Bass_infty_finite}.
\end{proof}
	
In light of Lemma~\ref{lem:Bass_SI_equivalence}, {\em all results in Section~\ref{sec:SI} regarding the expected final infection level in the {\rm SI} model carry over directly to the expected final adoption level in the Bass model}. For example, the expected final adoption level as~$\Pinfty \to 0$ coincides with the expected final infection level as~${\Izero\to0}$:
\begin{lemma}
	\label{lem_final_Bass}
Consider the \textup{Bass} model~{\rm (\ref{def:model},\ref{eqs:CM-network},\ref{p_positive})} on a random graph~$\Ginfty$ satisfying Conditions~\ref{Assumption1}--\ref{Assumption4}. Then $\lim_{\Pinfty\to0} f^{\rm final}_{\rm Bass}(\Pinfty)=X$, where~$X$ is the size of the giant component in~$\Ginfty$, given by~\eqref{eq:GC-ER}.
\end{lemma}
\begin{proof}
The result  follows directly from Lemmas~\ref{lem_final_SI} and~\ref{lem:Bass_SI_equivalence}.
\end{proof}

%	Lemma~\ref{lem_final_Bass} implies that as~$\Pinfty\to0$, the expected final adoption level approaches the size of the giant component. Intuitively, for any fixed~$\Pinfty>0$, there is a positive probability that a node adopts due to the external influence, and since the giant component contains a positive fraction of the nodes, it contains such adopters with probability tending to one as~$M\to\infty$, after which peer effects spread the adoption throughout it. In contrast, nodes outside the giant component belong to small fragments that have a vanishing probability to include a node that adopts due to external influence as~$\Pinfty\to0$.

\begin{figure}[H]
	\begin{center}
		\scalebox{0.5}{\includegraphics{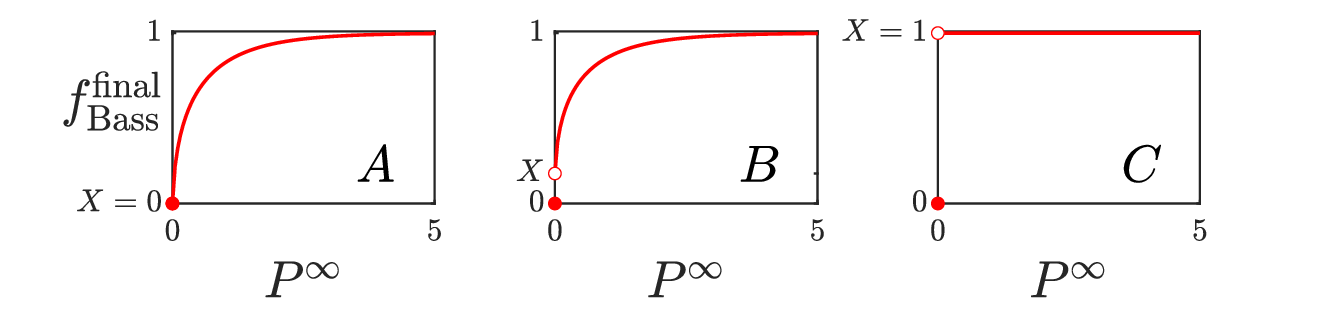}}
	\end{center}
	\caption{Same as Figure~\ref{fig:f_infty_i0_discontinuity_ER}, but for the Bass model. }
	\label{fig:f_infty_P_infty_discontinuity_ER}
\end{figure}

Likewise, the qualitative dependence of~$f_{\rm Bass}^{\rm final}$ on~$\Pinfty$ exhibits three distinct scenarios, illustrated in Figure~\ref{fig:f_infty_P_infty_discontinuity_ER}. The scenario that arises is determined by the network structure, specifically by the probabilities of nodes having degrees 0, 1, and 2, and by the mean excess degree:
\begin{theorem}
	\label{Lem_three_scenarios_Bass}
Consider the \textup{Bass} model~{\rm (\ref{def:model},\ref{eqs:CM-network},\ref{p_positive})} on a random graph~$\Ginfty$ satisfying Conditions~\ref{Assumption1}--\ref{Assumption4}. Then
	\begin{equation}
		\label{f_Bass_infty_edge_cases}
		f^{\rm final}_{\rm Bass}(\Pinfty=0)=0,
		\qquad
		f^{\rm final}_{\rm Bass}(\Pinfty= \infty)=1.
	\end{equation}
Furthermore:
\begin{enumerate}[label=\Roman*.]
		
\item If either $\nu<1$, or $\nu=1$ and $\rho_0+\rho_2<1$, then $f^{\rm final}_{\rm Bass}(\Pinfty)$ is continuous at $\Pinfty=0$. In addition, $f^{\rm final}_{\rm Bass}(\Pinfty)$ increases monotonically with~$\Pinfty$ for $0<\Pinfty<\infty$, and $f^{\rm final}_{\rm Bass}(\Pinfty)\to1$ as $\Pinfty \to \infty$, see Figure~{\rm \ref{fig:f_infty_P_infty_discontinuity_ER}A}.
		
\item If either $\nu>1$ and $\rho_0+\rho_1>0$, or $\nu=1$, $\rho_0+\rho_2=1$, and $\rho_0,\rho_2>0$, then $f^{\rm final}_{\rm Bass}$ has a jump discontinuity at $\Pinfty=0$, from~$0$ to $X:=\lim_{\Pinfty \to0} f^{\rm final}_{\rm Bass}(\Pinfty)$, where $0<X<1$ equals the size of the giant component, see~\eqref{eq:GC-ER}. In addition, $f^{\rm final}_{\rm Bass}(\Pinfty)$ increases monotonically with $\Pinfty$ for $0<\Pinfty<\infty$, and 	$f^{\rm final}_{\rm Bass}(\Pinfty)\to1$ as $\Pinfty\to \infty$, see Figure~{\rm \ref{fig:f_infty_P_infty_discontinuity_ER}B}.
		
\item If either $\nu>1$ and $\rho_0=\rho_1=0$, or $\nu=1$ and $\rho_2=1$, then
\begin{equation}
			\label{reg_phase_transition-Bass}
			f_{\rm Bass}^{\rm final}(\Pinfty)
			=\begin{cases}
				0, & \Pinfty=0,\\
				1, & 0<\Pinfty <\infty,
			\end{cases}
\end{equation}
see Figure~{\rm \ref{fig:f_infty_P_infty_discontinuity_ER}C}.
		
	\end{enumerate}
\end{theorem}
\begin{proof}
The result follows directly from Theorem~\ref{thm:three_scenarios}  and Lemma~\ref{lem:Bass_SI_equivalence}.
\end{proof}

Finally, we define the phase transition in the expected final adoption level.
\begin{definition}
	\label{definition_phase_transition_Bass}
We say that the expected final adoption level~$f_{\rm Bass}^{\rm final}(\lambda)$ undergoes a phase transition at~$\lambda_c>0$ if $f_{\rm Bass}^{\rm final}(\lambda)\equiv 0$ for~$0<\lambda\leq\lambda_c$ and $f_{\rm Bass}^{\rm final}(\lambda)>0$ for~$\lambda>\lambda_c$.
\end{definition}

For any~$\Pinfty>0$, there is no phase transition in the expected final adoption level. 	As~$\Pinfty\to0$, however, the expected final adoption level may exhibit a phase transition. 
%This phase transition is typically %accompanied by a non-smoothness %at~$\lambda=\lambda_c$:
\begin{comment}
\begin{lemma}
	\label{lem65_Bass}
	The final adoption level~$f^{\rm final}_{\rm Bass}(\Pinfty,\lambda)$ satisfies:
	\begin{enumerate}
		\item 	~$f^{\rm final}_{\rm Bass}(\Pinfty,\lambda)$ is strictly positive and smooth in~$\Pinfty$ and~$\lambda$ for~$0<\Pinfty <\infty$ and~$0<\lambda<\infty$.
		\item For any~$0<\Pinfty<\infty$,~$f^{\rm final}_{\rm Bass}(\Pinfty,\lambda)$ exhibits no phase transition.
		\item 		$\displaystyle\lim_{\Pinfty\to0}f_{\rm Bass}^{\rm final}(\Pinfty,\lambda)$ can exhibit a phase transition at some~${\lambda_c>0}$.
	\end{enumerate}
\end{lemma} 
\end{comment}
	\begin{lemma}
	\label{lem65_Bass}
For any~$0<\Pinfty<\infty$, the expected final adoption level~$f^{\rm final}_{\rm Bass}(\lambda;\Pinfty)$  is smooth in~$\lambda$ and does not undergo a phase transition. In contrast, the limit~$\displaystyle\lim_{\Pinfty\to0}f_{\rm Bass}^{\rm final}(\lambda;\Pinfty)$ undergoes a phase transition at some~${\lambda_c>0}$ if and only if~$\nu(\lambda)<1$ for~$0<\lambda<\lambda_c$ and~$\nu(\lambda)>1$ for~$\lambda>\lambda_c$.
\end{lemma} 
\begin{proof}
This follows directly from Lemmas~\ref{lem65}  and~\ref{lem:Bass_SI_equivalence}.
\end{proof}
To the best of our knowledge, this is the first observation of a phase transition in the Bass model.

\section{Canonical random networks}
	\label{sec:Examples}

In this section, we illustrate the general results of Sections~\ref{sec:reduction}–\ref{sec:Bass} by applying them to several canonical families of infinite random networks.

\subsection{$\boldsymbol{\lambda}$-regular networks}
\label{sec:lambda_regular}

Consider infinite random $\lambda$-regular graphs, in which every node has degree~$\lambda$, where  $\lambda=2,3,\ldots$. The corresponding degree distribution is therefore
\begin{equation}
	\label{q20}
	\rho_d^{\rm reg}(\lambda)=\mathds{1}_{\{d=\lambda\}}, \qquad d=0,1,2,\ldots.
\end{equation}
Accordingly,
\begin{equation}
	\label{eq:Psi^reg}
	\Psi^{\rm reg}(\theta;\lambda)=\theta^{\lambda}, \qquad \mu_2^{\rm reg}=\lambda(\lambda-1), \qquad \nu^{\rm reg}=\lambda-1.
\end{equation}

Since Conditions~\ref{Assumption1}–\ref{Assumption4} are satisfied (see Lemma~\ref{lem:random_graphs_conditions}), it follows from Theorem~\ref{thm:f^CM} that the expected adoption/infection level in the Bass/SI model~\eqref{def:model} on $\lambda$-regular networks is given by 
\begin{subequations}
	\label{f_d_reg}
	\begin{equation}
		\label{f_reg_explicit}
		f^{\rm reg}(t)
		=
		1-\Siso(t)\,\theta^{\lambda}(t),
	\end{equation}
	where $\theta(t)$ satisfies
	\begin{equation}
		\label{theta_reg_explicit}
		\frac{d\theta}{dt}
		=
		\frac{q}{\lambda}
		\left(
		-\theta
		+\Siso(t)\,\theta^{\lambda-1}
		\right),
		\qquad
		\theta(0)=1.
	\end{equation}
\end{subequations}
\noindent 
Figure~\ref{fig:f-regular}A illustrates the numerical agreement between the explicit expression~\eqref{f_d_reg} and the expected adoption level in stochastic simulations of the Bass/SI model on $\lambda$-regular networks.
	
\begin{theorem}
		\label{lem:limit_reg}
Consider the \textup{Bass/SI} model~{\rm (\ref{def:model},\ref{eqs:CM-network})} on the infinite~$\lambda$-regular network~\eqref{q20}. Then:
\begin{enumerate}
\item If~$\lambda=2$, the expected adoption/infection level coincides with that in the Bass/SI model on infinite lines, i.e.,
			\begin{equation}
				\label{f1D_lemma}
				f^{\rm reg}(t;\lambda=2)=f^{\rm 1D}(t),
			\end{equation}
where~$f^{\rm 1D}(t)$ is given by~\eqref{def:f1D}.

\item As~$\lambda\to\infty$, the expected adoption/infection level converges to that of the compartmental Bass/SI model~\eqref{def:f_compart}, namely,
			\begin{equation*}
				\label{e20}
				\lim_{\lambda\to\infty}f^{\rm reg}(t;\lambda)=f^{\rm compart}(t),\qquad t\geq 0,
			\end{equation*}
where~$f^{\rm compart}(t)$ is given  by~\eqref{def:f_compart}.

\item For any~$t>0$, the function~$f^{\rm reg}(t;\lambda)$~is monotonically increasing in~$\lambda$.

\item For any~$2<\lambda<\infty$, the function~$	f^{\rm reg}$ has the lower and upper bounds
			\begin{equation}
				\label{e17}
				f^{\rm 1D}(t)< f^{\rm reg}(t;\lambda)<f^{\rm compart}(t),\qquad t>0.
			\end{equation}
		\end{enumerate}
\end{theorem}
\begin{proof}
		See Appendix~\ref{appendix:regular_networks}.
\end{proof}
	
When~$\lambda=2$, the graph consists of disjoint circles whose lengths tend to infinity as~$M\to\infty$. Hence, the expected adoption/infection level coincides with that on infinite circles (equivalently, infinite lines), see~\eqref{f1D_lemma}. {\em The limit~$\lambda\to\infty$ is more subtle}. On the one hand, as $M\to\infty$, $\lambda$-regular networks become increasingly similar to complete networks, see~\eqref{def:complete}, in the sense that the degree of each node tends to infinity, while the weight of each edge tends to zero, so that~$q_j \equiv q$ remains fixed, see~\eqref{def:q_j}. On the other hand, $\lambda$-regular networks are sparse and locally tree-like, whereas complete networks are dense. Despite this structural difference, the expected adoption/infection level on infinite~$\lambda$-regular networks as~$\lambda\to\infty$ converges to the same limit as that on complete networks as~$M\to\infty$, namely, to the compartmental Bass/SI model (Theorem~\ref{Thm:Niu}).  Since the minimal value of~$\lambda$ is~$2$ (rather than zero), the lower bound in~\eqref{e17} is sharper than the one in~\eqref{lowerbound}, as~$f^{\rm isolated}(t)<f^{\rm 1D}(t)$.

Next, we characterize the expected final infection level in the SI model and the expected final adoption level in the Bass model on infinite $\lambda$-regular networks.
\begin{lemma}
On $\lambda$-regular networks~\eqref{q20}, the expected final infection level in the SI model \textup{(\ref{def:model},\ref{eqs:CM-network},\ref{p_zero})} and the expected final adoption level in the Bass model~\textup{(\ref{def:model},\ref{eqs:CM-network},\ref{p_positive})} are given by
\begin{equation}
	f_{\rm SI}^{\rm final}(\Izero)
	=\begin{cases}
		0, & \Izero=0,\\
		1, & 0<\Izero\le1,
	\end{cases}
	 \qquad\qquad 
	 			f_{\rm Bass}^{\rm final}(\Pinfty)
	 =\begin{cases}
	 	0, & \Pinfty=0,\\
	 	1, & 0<\Pinfty <\infty,
	 \end{cases}
\end{equation}
 respectively.
\end{lemma}
\begin{proof}
Since~$\rho_0(\lambda)=\rho_1(\lambda)=0$, the results follow from part~(III) of Theorems~\ref{thm:three_scenarios} and~\ref{Lem_three_scenarios_Bass}.
\end{proof}
The results of this lemma are illustrated in Figures~\ref{fig:f_infty_i0_discontinuity_ER}C and~\ref{fig:f_infty_P_infty_discontinuity_ER}C. Intuitively, when~$\lambda\geq3$, $\lambda$-regular networks are connected with probability one~\cite{vdHofstad2017}. Therefore, for any $0<\Izero\ll1$ (in the SI model) or $0<\Pinfty\ll1$ (in the Bass model), the infection or adoption eventually spreads throughout the entire network as $t\to\infty$.

\subsection{Sparse Erd\H{o}s--R\'enyi (ER) networks}
\label{sec:ER}

Let~$0<\lambda<\infty$. Consider a random graph with~$M$ nodes, such that for any two nodes~$ k,j\in{\cal M}$, an edge between~$k$ and~$j$ exists with probability~$\frac{\lambda}{M}$, independently of all other edges. Then the degree distribution is binomial,  $\rho_d^M=\binom{M-1}{d}(\frac{\lambda}{M})^d(1-\frac{\lambda}{M})^{M-1-d}$ for~$d=0,\dots,M-1$. In the limit $M\to\infty$, this distribution converges to the Poisson distribution. Thus, in infinite ER networks,
\begin{equation}
	\label{q21}
	\rho_d^{\rm ER}=\frac{\lambda^de^{-\lambda}}{d!},\qquad d=0,1,2,\dots. 
\end{equation}
Accordingly,
\begin{equation}
	\label{eq:Psi-EN}
\Psi^{\rm ER}(\theta;\lambda)=e^{-\lambda(1-\theta)},\qquad \mu_2^{\rm ER}=\lambda^2,\qquad \nu^{\rm ER}=\lambda.
\end{equation}
	
Since Conditions~\ref{Assumption1}-\ref{Assumption4} are satisfied (see Lemma~\ref{lem:random_graphs_conditions}), it follows from Theorem~\ref{thm:f^CM} that the expected adoption/infection level in the Bass/SI model~\eqref{def:model} on infinite ER networks is given by 
\begin{subequations}
		\label{f_ER}
		\begin{equation}
			f^{{\rm ER}}(t)=1-\Siso(t)\,e^{-\lambda(1-\theta(t))},
		\end{equation}
		where~$\theta(t)$ is the solution of
		\begin{equation}
			\frac{d\theta}{dt}=\frac{q}{\lambda}\biggl(-\theta+\Siso e^{-\lambda(1-\theta)}\biggr),\quad\theta(0)=1.
		\end{equation}
	\end{subequations}
Figure~\ref{fig:f-regular}B illustrates the numerical agreement between the explicit expression~\eqref{f_ER} and the expected adoption level in stochastic simulations of the Bass/SI model on ER~networks.

\begin{theorem}
	\label{lem:limit_ER}
Consider the \textup{Bass/SI} model~{\rm (\ref{def:model},\ref{eqs:CM-network})} on infinite~ER networks~\eqref{q21}. Then: 
\begin{enumerate}
\item As~$\lambda\to0$, the expected adoption/infection level approaches  that on isolated-node networks, namely,
			\begin{equation*}
				\label{fER_lemma1}
				\lim_{\lambda\to0}f^{\rm ER}(t;\lambda)=f^{\rm isolated}(t),
			\end{equation*}
where~$f^{\rm isolated}$ is given by~\eqref{def:Siso}.

\item As~$\lambda\to\infty$, the expected adoption/infection level converges to that of the compartmental model~\eqref{def:f_compart},  namely,
\begin{equation*}
	\label{e20ER}
	\lim_{\lambda\to\infty}f^{\rm ER}(t;\lambda)=f^{\rm compart}(t),\qquad t\geq 0,
\end{equation*}
where~$f^{\rm compart}$ is given by~\eqref{def:f_compart}.
		
\item For any~$t>0$, the function~$f^{\rm ER}(t;\lambda)$ is monotonically increasing in~$\lambda$.

\item For any~$0<\lambda<\infty$, the function~$f^{\rm ER}(t;\lambda)$ satisfies the lower and upper bounds
\begin{equation*}
		\label{e17ER}
	f^{\rm isolated}(t)< f^{\rm ER}(t;\lambda)<f^{\rm compart}(t),\qquad t>0.
\end{equation*}
\end{enumerate}
\end{theorem}
\begin{proof}
See Appendix~\ref{appendix:ER_graphs_THM}.
\end{proof}
	
Indeed, as~$\lambda\to0$, all nodes become isolated, and the expected adoption/infection level approaches that on isolated-node networks. By~\eqref{eq:Psi-EN}, $\nu^{\rm ER}(\lambda)=\lambda$, so Condition~\eqref{e10} is satisfied. Consequently, for~$\lambda\gg1$, the network behaves, to leading order, like an infinite~$\lambda$-regular network. By Theorem~\ref{lem:limit_reg}, this regular network converges to $f^{\rm compart}$ as $\lambda \to \infty$.
	
\begin{lemma}
	\label{lem:phase-tansition-ER}
Consider the expected final infection level~\eqref{eq:f_SI_infty-def} in the SI model~{\rm (\ref{def:model},\ref{eqs:CM-network},\ref{p_zero})} and the expected final adoption level~\eqref{eq:f_Bass_infty-def} in the Bass model~{\rm (\ref{def:model},\ref{eqs:CM-network},\ref{p_positive})} on infinite ER networks~\eqref{q21}. Then
\begin{equation}
	\label{eq:implicit}
	\lim_{\Izero\to0}f_{\rm SI}^{\rm final}(\Izero; \lambda) =	\lim_{\Pinfty\to0}f^{\rm final}_{\rm Bass}(\Pinfty; \lambda) =
		\begin{cases}
			0, & \lambda \le \lambda_c^{\rm ER},\\
			X, & \lambda > \lambda_c^{\rm ER},
		\end{cases}
\end{equation}
where~$\lambda_c^{\rm ER}=1$, and~$X$ is the unique positive solution of \cite{vdHofstad2017}
\begin{equation}
	\label{GC_ER}
	X=1-e^{-\lambda X}.
\end{equation}
\end{lemma}
\begin{proof}
Since~$\rho_0(\lambda)+\rho_2(\lambda)<1$ and~${\nu^{\rm ER}}=\lambda$, the result follows from parts~(I) and~(II) of Theorems~\ref{thm:three_scenarios} and~\ref{Lem_three_scenarios_Bass}.
\end{proof}

In Figures~\ref{fig:f_infty_i0_discontinuity_ER}A and~\ref{fig:f_infty_i0_discontinuity_ER}B we plot the expected final infection level as a function of the initial infection level~$\Izero$ in the SI model on ER networks. For~$\lambda<1$, the expected final infection level is continuous at~$\Izero\to0$, since there is no GC. For~$\lambda>1$, however, the expected final infection level has a jump discontinuity at~$\Izero=0$, due to the existence of a GC. An identical behavior can be observed in Figures~\ref{fig:f_infty_P_infty_discontinuity_ER}A and~\ref{fig:f_infty_P_infty_discontinuity_ER}B for the expected final adoption level as a function of the total cumulative external influence~$\Pinfty$.
	
\begin{figure}[H]
		\begin{center}
			\scalebox{0.5}{\includegraphics{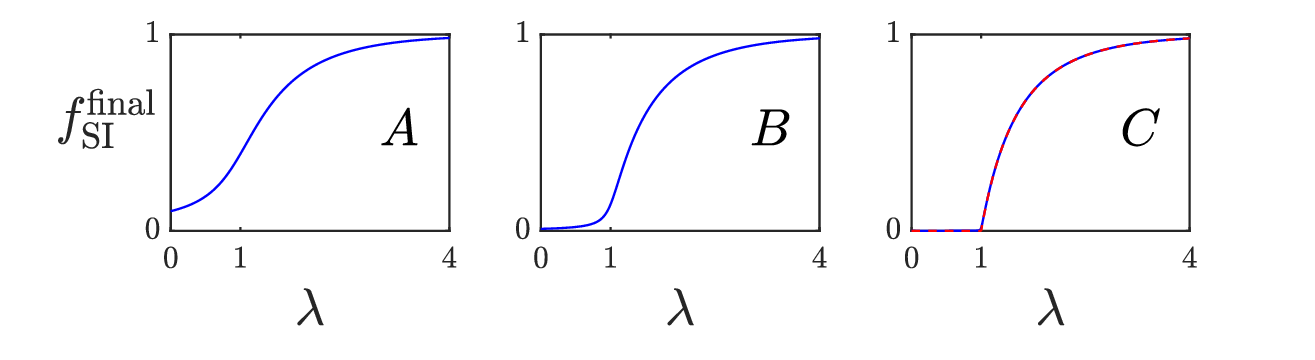}}
		\end{center}
\caption{Expected final infection level in the SI model on infinite ER networks as a function of~$\lambda$. The initial infection level is (A)~$\Izero=0.1$, (B)~$\Izero=0.01$, and (C)~$\Izero=0.0001$. The dashed red curve represents~$X(\lambda)$, see~\eqref{GC_ER}. The two curves are indistinguishable.  }
		\label{fig:f-ER-infty(t)}
	\end{figure}

\begin{figure}[H]
	\begin{center}
		\scalebox{0.5}{\includegraphics{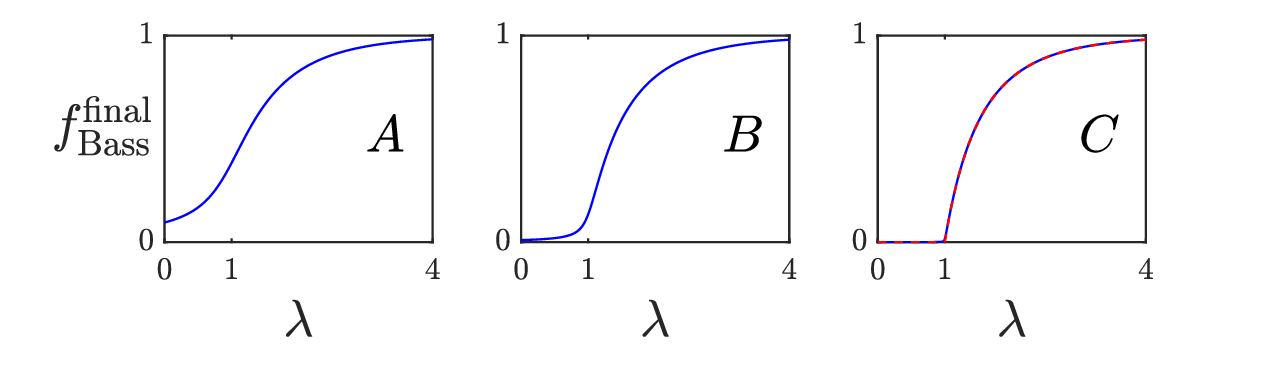}}
	\end{center}
\caption{Same as in Figure~\ref{fig:f-ER-infty(t)}, but for the Bass model with (A)~$\Pinfty=0.1$, (B)~$\Pinfty=0.01$, and (C)~$\Pinfty=0.0001$. }
	\label{fig:f-ER-infty_Bass}
\end{figure}

In Figure~\ref{fig:f-ER-infty(t)}, we fix~$\Izero$ and compute the expected final infection level as a function of~$\lambda$ in the SI model on ER networks. These plots confirm the predictions of Lemmas~\ref{lem65} and~\ref{lem:phase-tansition-ER}: for any fixed positive~$\Izero$, the expected final infection level is smooth and positive. As~$\Izero \to 0$, however, it approaches the size of the giant component (Fig~\ref{fig:f-ER-infty(t)}C) and undergoes a phase transition at~$\lambda_c^{\rm ER}=1$. In Figure~\ref{fig:f-ER-infty_Bass}, we observe the same qualitative behavior for the expected final adoption level in the Bass model on ER networks, as predicted in Lemmas~\ref{lem65_Bass} and~\ref{lem:phase-tansition-ER}. 
 
\subsection{Negative Binomial networks}
\label{example_NB}

 Consider infinite configuration-model networks with a negative binomial (NB) degree distribution
\begin{equation}
	\label{q:NB}
	\rho_d^{\rm NB}	= \binom{d+r-1}{d}
	\left(\frac{r}{r+\lambda}\right)^{r}
	\left(\frac{\lambda}{r+\lambda}\right)^{d},
	\qquad d=0,1,2,\ldots,
\end{equation}
where $0<r,\lambda<\infty$. Accordingly,
\begin{equation}
	\label{eq:Psi-NB}
  \Psi^{\rm NB}(\theta;\lambda) = \left(\frac{r}{r+\lambda(1-\theta)}\right)^{r}, \qquad \mu_2^{\rm NB}=\lambda^2\!\left(1+\frac{1}{r}\right), \qquad \nu^{\rm NB}=\lambda\!\left(1+\frac{1}{r}\right).
\end{equation}
Since Conditions~\ref{Assumption1}–\ref{Assumption4} are satisfied (see Lemma~\ref{lem:random_graphs_conditions}), it follows from Theorem~\ref{thm:f^CM} that the expected adoption/infection level in the \textup{Bass/SI} model~(\ref{def:model},\ref{eqs:CM-network}) on infinite NB networks is given by
\begin{subequations}
	\label{eqs:f_NB_explicit}
	\begin{equation}
		\label{f_NB}
		f^{\rm NB}(t)
		=
		1-\Siso(t)
		\bigg(
		\frac{r}{r+\lambda\bigl(1-\theta(t)\bigr)}
		\bigg)^r,
	\end{equation}
	where $\theta(t)$ satisfies
	\begin{equation}
		\label{f_NB_theta_ODE}
		\frac{d\theta}{dt}
		=
		\frac{q}{\lambda}
		\biggl(
		-\theta
		+
		\Siso(t)
		\bigg(
		\frac{r}{r+\lambda\bigl(1-\theta \bigr)}
		\bigg)^{r+1}
		\biggr),
		\qquad
		\theta(0)=1.
	\end{equation}
\end{subequations}
Figure~\ref{fig:f-regular}C illustrates the numerical agreement between the explicit expression~\eqref{eqs:f_NB_explicit} and stochastic simulations of the \textup{Bass/SI} model~(\ref{def:model},\ref{eqs:CM-network}) on NB networks.

Let us examine the dependence of the solution on $\lambda$ for a fixed value of~$r$.
\begin{theorem}
	\label{lem:limit_NB}
	Consider the \textup{Bass/SI} model~{\rm (\ref{def:model},\ref{eqs:CM-network})} on infinite networks with a negative binomial degree distribution~\eqref{q:NB}, and fix $r>0$. Then:
\begin{enumerate}
\item As~$\lambda\to0$, the expected adoption/infection level converges to that of isolated-node networks, namely,
\begin{equation*}
	\label{fNB_lemma1}
	\lim_{\lambda\to0}f^{\rm NB}(t;\lambda)=f^{\rm isolated}(t).
\end{equation*}

\item As~$\lambda\to\infty$, the expected adoption/infection level converges to $f^{\rm NB}_{\infty}(t):=\lim_{\lambda\to\infty}f^{\rm NB}(t;\lambda)$, where~$f^{\rm NB}_{\infty}(t)$ is the solution of
\begin{equation}
		\label{f_NB_infty_ODE}
		\frac{df}{dt}=(1-f)\bigl(p(t)+qA(t)\bigr), \qquad f(0)=\Izero,
\end{equation}
where $A(t):=B(t)-(1-f)B^2(t)$ and $B(t):=\Bigl(\frac{1-f(t)}{\Siso (t)}\Bigr)^{\frac{1}{r}}$.

\item For any~$t>0$, the function~$f^{\rm NB}(t;\lambda)$~is monotonically increasing in~$\lambda$.

\item For any~$0<\lambda<\infty$, the function $f^{\rm NB}(t;\lambda)$ satisfies the lower and upper bounds
\begin{equation*}
	\label{b10}
	f^{\rm isolated}(t)<f^{\rm NB}(t;\lambda)<f^{\rm NB}_{\infty}(t),\qquad t>0.
\end{equation*}
\end{enumerate}
\end{theorem}
\begin{proof}
   See Appendix~\ref{appendix:NB_networks}.
\end{proof}
Thus, in contrast to regular and ER networks, \emph{$f^{\rm NB}(t;\lambda)$ does not converge to~$f^{\rm compart}$ as~$\lambda\to\infty$}. Indeed, by~\eqref{eq:Psi-NB}, $\lim_{\lambda\to\infty}\frac{\nu^{\rm NB}(\lambda)}{\lambda}=1+\frac{1}{r}> 1$. Since Condition~\eqref{e10} is not satisfied, the degree distribution does not concentrate around~$\lambda$ as $\lambda\to\infty$. In particular, it does not approach a $\lambda$-regular distribution in this limit.

The new limiting function~$f_{\infty}^{\rm NB}(t)$ lies above~$f^{\rm compart}(t)$ at early times, but below~$f^{\rm compart}$ at large times.
\begin{lemma}
	\label{lem:NB_infty}
	 Let $p \ge 0$ and $0 \le \Izero<\frac{1}{2}$ such that $\Izero+\mathds{1}_{\{p>0\}}>0$. Then $f^{\rm NB}_{\infty}(t)>f^{\rm compart}(t)$ for $0<t\ll1$, and $f^{\rm NB}_{\infty}(t)<f^{\rm compart}(t)$ for~$t\gg1$.
\end{lemma}
\begin{proof}
See Appendix~\ref{appendix:NB_infty}.
\end{proof}
	
Next, we consider the limits of the expected final infection and adoption levels as $\Izero \to 0$ and $\Pinfty \to 0$, respectively.
\begin{lemma}
	\label{lem:phase-tansition-NB}
Consider the expected final infection level in the SI model~{\rm (\ref{def:model},\ref{eqs:CM-network},\ref{p_zero})} and the expected final adoption level in the Bass model~{\rm (\ref{def:model},\ref{eqs:CM-network},\ref{p_positive})} on infinite NB networks~\eqref{q:NB}. Then
\begin{equation}
	\label{NB_phase_transition_Izero}
	\lim_{\Izero\to0}f_{\rm SI}^{\rm final}(\Izero,r,\lambda)=
	\lim_{\Pinfty\to0}f^{\rm final}_{\rm Bass}(\Pinfty,r,\lambda)=
		\begin{cases}
				0, & {\rm if\,\,} 0<\lambda\leq \lambda_c^{\rm NB}(r),\\[4pt]
				X, & {\rm if\,\,}\lambda> \lambda_c^{\rm NB}(r),
		\end{cases}
\end{equation}
where~$\lambda_c^{\rm NB}(r) = \frac{r}{r+1}$, and $X$ is the unique positive solution of 
\begin{equation}
		\label{eq:GC-NB}
	\lambda(1-X)^{\,1+\frac{2}{r}}
-
(\lambda+r)(1-X)^{\,\frac{1}{r}}
+
r
=
0.
\end{equation}
	\end{lemma}
\begin{proof}
The result follows from parts~(I) and~(II) of Theorems~\ref{thm:three_scenarios} and~\ref{Lem_three_scenarios_Bass}. The derivation of equation~\eqref{eq:GC-NB} is given in  Appendix~\ref{appendix:NB_phase_transition_Izero}. 
\end{proof}
	
\begin{figure}[h!]
\begin{center}
	\scalebox{0.5}{\includegraphics{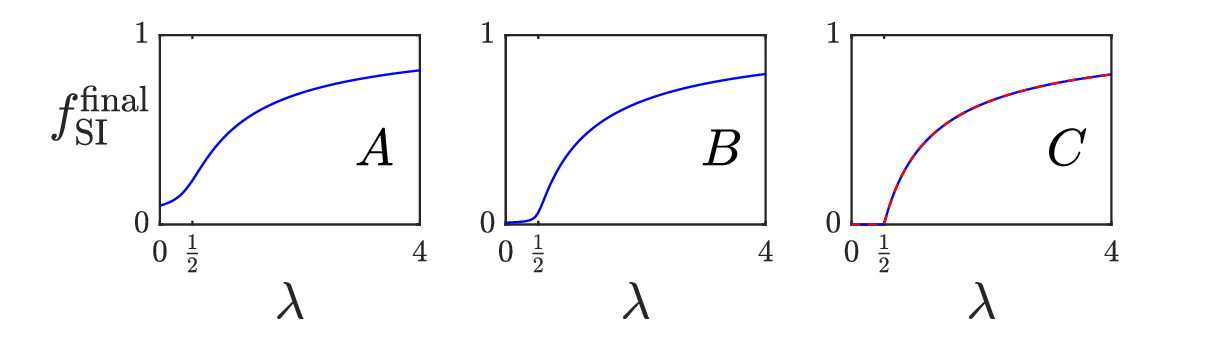}}
\end{center}
\caption{Expected final infection level in the SI model~(\ref{def:model},\ref{eqs:CM-network},\ref{p_zero}) on infinite Negative Binomial networks~\eqref{q:NB}, as a function of~$\lambda$, see (\ref{p_zero},\ref{eqs:f_NB_explicit}). Parameters are $r=1$ and~$\lambda_c^{\rm NB}:=\frac{r}{r+1}=0.5$. The initial fraction of infected is (A)~$\Izero=0.1$, (B)~$\Izero=0.01$, and	(C)~$\Izero=0.0001$. The dashed red curve represents~$X(\lambda)$, see~\eqref{eq:GC-NB}. The two curves are indistinguishable.  }
	\label{fig:NB_phase_transition_SI}
\end{figure}

\begin{figure}
\begin{center}
	\scalebox{0.5}{\includegraphics{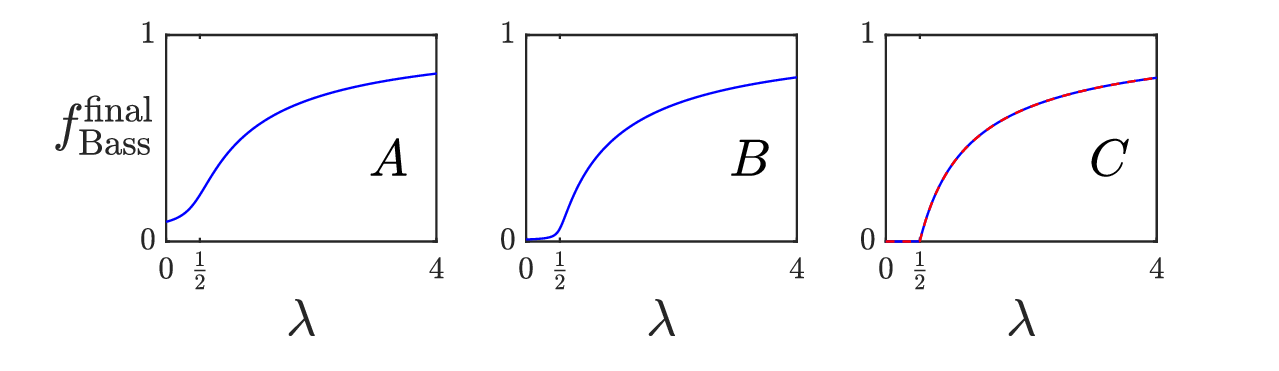}}
\end{center}
\caption{Same as in Figure~\ref{fig:NB_phase_transition_SI}, but for the Bass model with (A)~$\Pinfty=0.1$, (B)~$\Pinfty=0.01$, and (C)~$\Pinfty=0.0001$.}
	\label{fig:NB_phase_transition_Bass}
\end{figure}

In Figure~\ref{fig:NB_phase_transition_SI}, we fix~$\Izero$ and compute the expected final infection level as a function of~$\lambda$ in the SI model on NB networks, {see (\ref{p_zero},\ref{eq:f_SI_infty-def},\ref{eqs:f_NB_explicit})}. These plots confirm the predictions of Lemma~\ref{lem:phase-tansition-NB}: for any fixed positive~$\Izero$, the expected final infection level is smooth and positive. As~$\Izero \to 0$, however, it approaches the size of the giant component (Fig~\ref{fig:NB_phase_transition_SI}C) and undergoes a phase transition at~$\lambda_c^{\rm NB}:=\frac{r}{r+1}$. In Figure~\ref{fig:NB_phase_transition_Bass}, we observe the same qualitative behavior for the expected final adoption level in the Bass model on NB networks. 

\begin{figure}[H]
	\begin{center}
		\scalebox{0.5}{\includegraphics{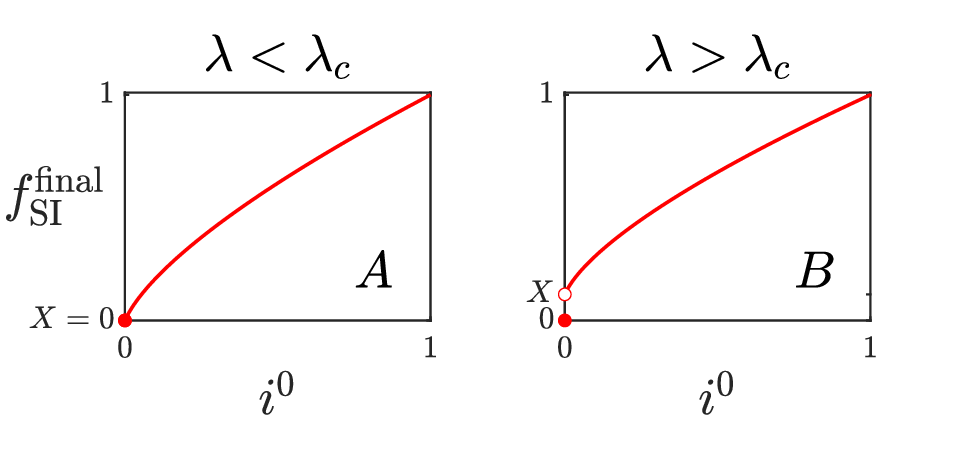}}
	\end{center}
\caption{Expected final infection level in the SI model~(\ref{def:model},\ref{eqs:CM-network},\ref{p_zero}) on infinite NB networks~\eqref{q:NB}, as a function of~$\Izero$, see~\eqref{NB_phase_transition_Izero}. Here $r=1$ (so $\lambda_c^{\rm NB}:=\frac{r}{r+1}=0.5$), and~$X$ is the solution of~\eqref{eq:GC-NB}. (A)~$\lambda=0.4$. (B)~$\lambda=0.6$.}
	\label{fig:f_infty_i0_discontinuity_NB}
\end{figure}

\begin{figure}[H]
	\begin{center}
		\scalebox{0.5}{\includegraphics{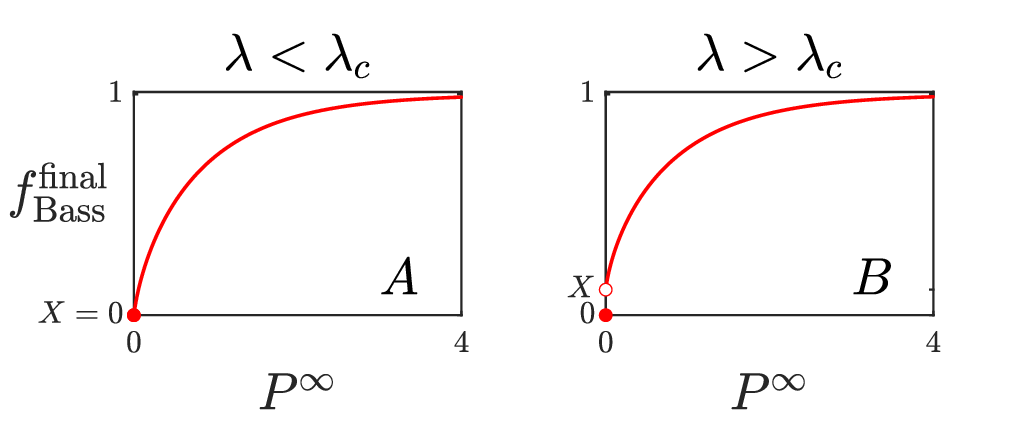}}
	\end{center}
\caption{Same as in Figure~\ref{fig:f_infty_i0_discontinuity_NB}, but for the Bass model. }
	\label{fig:f_infty_i0_discontinuity_NB_Bass}
\end{figure}

In Figure~\ref{fig:f_infty_i0_discontinuity_NB}, we plot the expected final infection level~$f_{\rm SI}^{\rm final}(\Izero)$ as a function of~$\Izero$. As predicted in Lemmas~\ref{lem65} and~\ref{lem:phase-tansition-NB}, $f_{\rm SI}^{\rm final}$ is continuous at~$\Izero=0$ when~${\lambda <\frac{r}{r+1}}$, and has a jump discontinuity at~$\Izero=0$ when~$\lambda>\frac{r}{r+1}$, due to the presence of the GC. In Figure~\ref{fig:f_infty_i0_discontinuity_NB_Bass},  we observe the same qualitative behavior for the expected final adoption level in the Bass model on NB networks, predicted in  Lemmas~\ref{lem65_Bass} and~\ref{lem:phase-tansition-NB}. 
	

\section{Optimal advertising strategy on random networks}
	\label{sec:Optimal}
	
A firm may implement an advertising strategy to increase its profits. Let~$s(t)$ denote the advertising spending rate per consumer at time~$t$. We assume that the effect of advertising on the external influence rate is smooth, monotonically increasing, and concave. Following~\cite{Fruchter-22}, we set 
\begin{equation}
	\label{optimal2}
	p(s(t)):=p_0 + b_p \sqrt{s(t)},\qquad s(t) \geq 0,
\end{equation}
where $p_0$ is the baseline external influence and $b_p>0$ measures the effectiveness of advertising. Until recently, optimal advertising strategies have been studied exclusively within the framework of compartmental Bass models~\cite{Bass1994,Fruchter-22,Fruchter2011, Horsky-83,Krishnan2006,Teng-1983,Teng-1984}. In~\cite{FibichGolan2025}, Fibich and Golan extended this analysis to network-based Bass models, focusing on complete and line networks. In the present work, we apply Theorem~\ref{thm:f^CM} to analyze the optimal advertising problem on random networks.
		
The optimal advertising strategy can be formulated as the following optimization problem:
\begin{subequations}
	\label{def:optimization_problem}
\begin{equation}
	\label{eq109}
	s^{\rm opt}(t)={\rm argmax}\,\Pi [s(t)],\qquad \Pi[s(t)]:=\int_{t=0}^{T}\pi\big(t,\tfrac{df}{dt},s(t)\big)\,dt,
\end{equation}
where~$s(t)$ is a piecewise-continuous function from~$[0,T]$ to~$[0,\infty)$, and $T$~is the planning horizon.
The functional~$\Pi$ represents the expected accumulated profits per consumer over the time interval~$[0, T]$. The instantaneous discounted profit rate is given by
\begin{equation}
	\label{def:pi}
	\pi\big(t,\tfrac{df}{dt},s(t)\big):=e^{-\alpha t}\big(\gamma \tfrac{df}{dt}-s(t)\big),
\end{equation}
where~$\alpha$ is the discount rate,~$\gamma$ is the revenue generated from the sale of a single unit of the product, and~$f(t)$ denotes the expected adoption level in the Bass model~\eqref{def:model} on the random networks~\eqref{eqs:CM-network}. Accordingly, \eqref{def:optimization_problem}~constitutes an \emph{optimal control problem with  stochastic spreading dynamics on infinite random networks}.
	\end{subequations}
	
The optimal advertising problem on a general network with~$M$ nodes leads to a nonlinear boundary-value problem involving $2^M-2$~equations~\cite{FibichGolan2025}. However, for infinite random networks~$\Ginfty$ with a time-dependent external influence rate~$p(t)$, Theorem~\ref{thm:f^CM} shows that the aggregate adoption dynamics reduce to a \emph{single} ordinary differential equation. This dimensionality reduction, combined with Pontryagin’s Maximum Principle, yields an exact formulation of the optimal advertising problem as a four-ODE boundary-value problem.
\begin{theorem}
	\label{thm:CM_optimization}
Consider the optimal advertising problem~\eqref{def:optimization_problem} for the Bass model~\textup{(\ref{def:model},\ref{eqs:CM-network},\ref{p_positive})} on infinite random networks~$\Ginfty$ satisfying Conditions~\ref{Assumption1}–\ref{Assumption4}. Assume that the external influence rate is given by~\eqref{optimal2}. Then the optimal advertising strategy is
\begin{subequations}
   \label{optimal0}
\begin{equation}
	\label{eq421}
	s^{{\rm opt}}(t):=\frac{b_{p}^2 }{4}\Bigl(\gamma e^{-y(t)}\Psi(\theta(t))+\Phi_2(t)e^{\alpha t}\Bigr)^2 ,
\end{equation}
where~$\Psi(\theta)$ is defined in~\eqref{eq:Psi_definition}, and the functions~$\{y(t),\theta(t),\Phi_1(t),\Phi_2(t)\}$ satisfy the boundary-value problem
			\begin{equation}
				\label{optimal1}
				\begin{aligned}
					\frac{dy}{dt}&=p(s^{\rm opt}),\\
					\frac{d\theta}{dt}&=\frac{q}{\lambda}\Big(-\theta+\frac{e^{-y}}{\lambda}\Psi'(\theta)\Big),\\
					\frac{d\Phi_1}{dt}&=\gamma e^{-\alpha t-y}\Biggl[\frac{2qe^{-y}}{\lambda^2 }\Psi'(\theta)\Psi''(\theta)-\biggl(p(s^{\rm opt})+\frac{q}{\lambda}\biggr)\Psi'(\theta)-\frac{q}{\lambda}\theta\Psi''(\theta)\Biggr]+\frac{q}{\lambda}\Bigl(1-\frac{e^{-y}}{\lambda}\Psi''(\theta)\Bigr)\Phi_{1},\\
					\frac{d\Phi_2}{dt}&=\frac{q}{\lambda^2 }e^{-y}\Phi_{1}\Psi'(\theta)-\gamma e^{-\alpha t-y}\Biggl[\frac{q}{\lambda}\Bigl(\frac{2}{\lambda}e^{-y}(\Psi'(\theta))^2 -\theta\Psi'(\theta) \Bigr)-p(s^{\rm opt})\Psi(\theta)\Biggr],
				\end{aligned}
\end{equation}
for~$0<t<T$, subject to the boundary conditions
\begin{equation}
	y(0)=0, \quad \theta(0)=1,\qquad \Phi_1(T)=0, \quad \Phi_2(T)=0.
\end{equation}
\end{subequations}
\end{theorem}
\begin{proof}
See Appendix~\ref{appendix_proof_thm:CM_optimization}.
\end{proof}
	
\begin{figure}[H]
	\begin{center}
	\scalebox{0.5}{\includegraphics{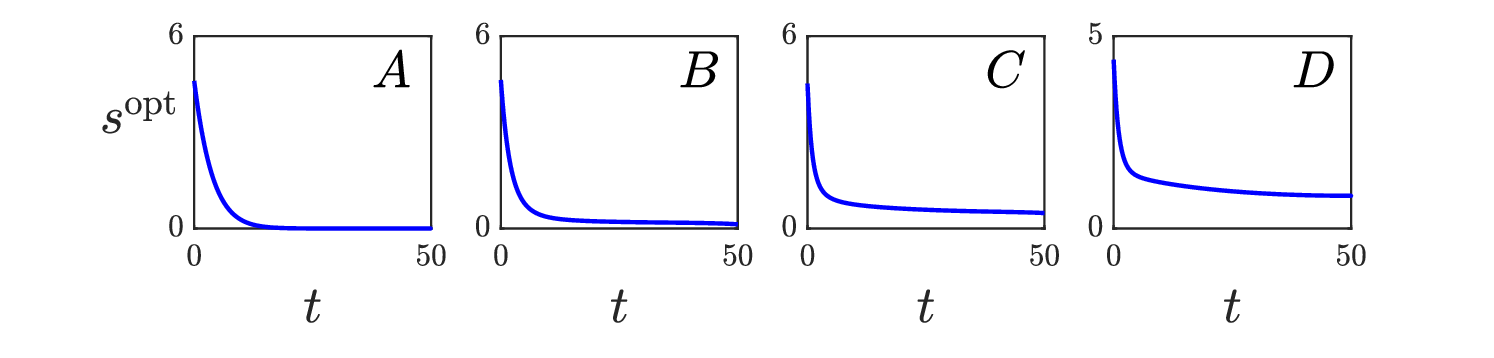}}
\end{center}
		\caption{Optimal advertising rate in the Bass model on infinite random networks. The parameters are~$\lambda=3$,~$p_0=b_p=0.01$,~$q=0.5$,~$\alpha=0.01$,~$\gamma=1000$, and~$T=50$.
			(A)~$\lambda$-regular networks.
			(B)~ER networks.
			(C)~Negative Binomial networks with~$r=2$.
			(D)~The isolated/regular network~\eqref{eq:rho_d_decreasing}.
			}
		\label{Optimization_1}
	\end{figure}

Figure~\ref{Optimization_1} presents numerical solutions of~\eqref{optimal0} for various infinite random networks.~\footnote{See~\cite{FibichGolan2025} for a description of the numerical method used to solve~\eqref{optimal0}.} In all cases, the optimal advertising rate~$s^{\rm opt}(t)$ decreases over time. This pattern is  intuitive: advertising is more effective in the early stages when the pool of potential adopters is largest. Moreover, adopters acquired early through advertising have more time to exert internal influence on the remaining susceptible population, thereby amplifying the indirect benefits of early advertising.

\begin{figure}[H]
	\begin{center}
	\scalebox{0.45}{\includegraphics{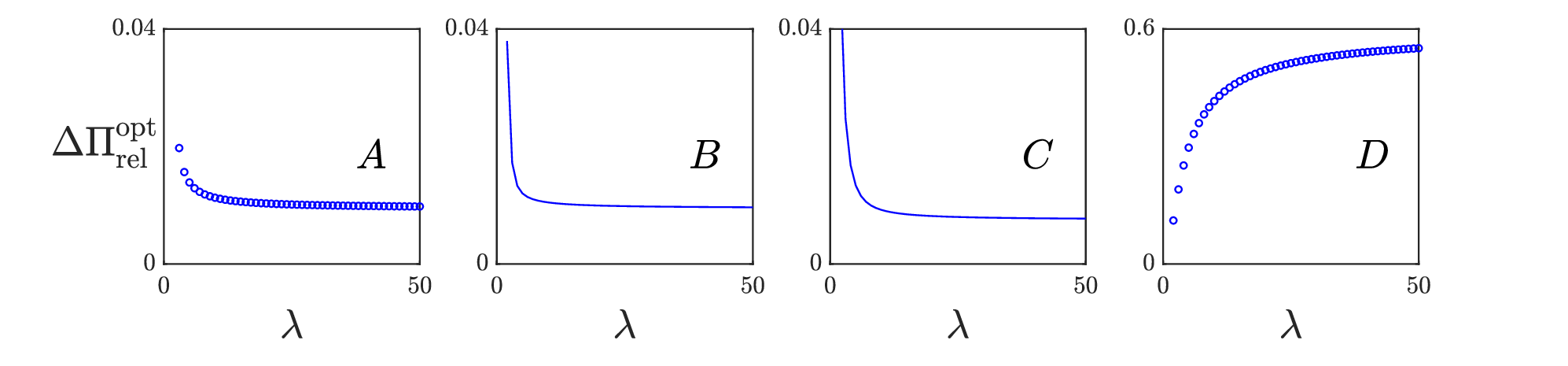}}
\end{center}
\caption{Effectiveness of optimal promotion as a function of the mean degree~$\lambda$, for the same networks as in Figure~\ref{Optimization_1}.}
	\label{Delta_Pi_opt}
\end{figure}

The {\em effectiveness of the optimal promotion} is defined as the relative increase in total profit~\cite{FibichGolan2025}, i.e.,
\begin{equation}
		\Delta \Pi^{\rm opt}_{\rm rel}:=\frac{\Pi[s^{\rm opt}]-\Pi_0}{\Pi_0},
\end{equation}
where~$\Pi_0:=\Pi[s(t)\equiv0]$ denotes the baseline profit in the absence of advertising. Figure~\ref{Delta_Pi_opt} shows that, for regular, ER, and NB networks, the effectiveness of the optimal promotion, $\Delta \Pi^{\rm opt}_{\rm rel}$, \emph{decreases} with the mean degree~$\lambda$. In contrast, for the isolated/regular network~\eqref{eq:rho_d_decreasing}, $\Delta \Pi^{\rm opt}_{\rm rel}$ \emph{increases} with~$\lambda$. To interpret these results, note that when the network structure promotes faster spreading, advertising must ``work harder'' to further accelerate the adoption process, leading to a smaller relative profit gain. Accordingly, since~$\fGinftyLambda$ increases with~$\lambda$ for regular, ER and NB networks (Theorems~\ref{lem:limit_reg}, \ref{lem:limit_ER}, and~\ref{lem:limit_NB}), the marginal benefit of advertising diminishes, and~$\Delta \Pi^{\rm opt}_{\rm rel}$ decreases with~$\lambda$. In contrast, for the isolated/regular network, $\fGinftyLambda$~decreases with~$\lambda$ over most of the time interval,\,\footnote{\label{foot:8}The expected adoption/infection level on the isolated/regular network~\eqref{eq:rho_d_decreasing} is $\fGinftyLambda(t) =\Bigl(1-\frac{1}{\lambda}\Bigr)\,f^{\rm isolated}(t)+\frac{1}{\lambda}\,f^{\rm reg}(t;\lambda^2, q \lambda)$. Spreading on the regular subnetwork is significantly faster than on the isolated nodes. Furthermore, $f^{\rm reg}(t;\lambda^2,q \lambda)$ is increasing in $\lambda$, see Theorem~\ref{lem:limit_reg}. Hence, for small times, the function~$\fGinftyLambda(t;\lambda)$ increases with~$\lambda$. Once the regular network becomes saturated, however, we have $\fGinftyLambda(t)\sim (1-\frac{1}{\lambda})\,f^{{\rm isolated}}(t)+\frac{1}{\lambda}=\frac{1}{\lambda}\big(1-f^{{\rm isolated}}(t)\big)+f^{{\rm isolated}}(t)$, which is decreasing in~$\lambda$. Therefore, $\fGinftyLambda$~decreases with~$\lambda$ over most of the time interval, as illustrated in Figure~\ref{fig_f_decreasing}C.} and so~$\Delta \Pi^{\rm opt}_{\rm rel}$ \emph{increases} with~$\lambda$.

\section{Proof of Theorem~\ref{thm:f^CM}}
\label{sec:f^d-regular-proof} 
	
In this section, we prove the exact reduction of the stochastic dynamics on infinite random networks to a single ordinary differential equation, thereby establishing Theorem~\ref{thm:f^CM}. Throughout this section, quantities conditional on a degree~$d$, and identities involving these quantities, are considered only for degrees with positive probability: $\rho_d^M>0$ for finite~$M$ and $\rho_d>0$ in the limit $M\to\infty$. Terms with zero weights are omitted from all sums over degrees.

Let $[S_j]:=1-f_j$ denote the susceptibility probability of node~$j$. For each $d$ such that $\rho_d^M>0$, define the conditional expected susceptibility probability of a degree-$d$ node by
\begin{equation}
	\label{eq1}
	\overline{[S_{B_d}]}:=\mathbb{E}_{\GCM}\bigl[[S_j]\mid \deg(j)=d\bigr],\qquad j\in\mathcal{M}.
\end{equation}
By Condition~\ref{Assumption1}, the sampling probability~$\mathbb{P}(\GCM=G)$ is invariant under permutations of the nodes. Hence, this conditional expectation is independent of the choice of~$j$.

\begin{lemma}
	\begin{equation}
	\label{eq2}
	\SRN = \sum_{d=0}^{\infty}\rho_{d}\,\SBd,\qquad 	\SBd:=\lim_{M\to\infty}\overline{[S_{B_d}]}.
\end{equation}
\end{lemma}
\begin{proof}
By the law of total expectation, and using~\eqref{eq:number_to_fraction-general} and~\eqref{eq1},
\begin{equation}
	\label{eq191}
	[S^{\mathcal{G}^M}]
	=\sum_{d=0}^{M-1}\rho_d^M\,\mathbb{E}_{\GCM}\bigl[[S_j]\mid \deg (j)=d\bigr]
	=\sum_{d=0}^{M-1}\rho_d^M\,\overline{[S_{B_d}]}.
\end{equation}
Taking the limit as~$M\to\infty$  yields the desired result. 
\end{proof}

	\subsection{Vanishing effect of cycles}
	
The following theorem follows from the funnel theorems derived in~\cite{Funnel-25}.
\begin{theorem}
	\label{thm:Funnel}
Consider the {\rm Bass/SI} model~\eqref{def:model} on an undirected network~$\mathcal{N}$, in which all nodes have weight~$p$ and initial infection probability~$\Izero$, and all  edges have weight~$\frac{q}{\lambda}$. Let~$j\in\mathcal{M}$, and denote its degree by $d_j:=\deg(j)$. Let~$\{k_i\}_{i=1}^{d_j}$ be the neighbors of~$j$. For each~$i=1,\dots,d_j$, define the modified network~$\mathcal{N}^{k_i}$ as follows: set $p_j:=0$ and $\Izero_j:=0$, and remove all edges incident to~$j$, except for the  edge~$k_i\leftrightarrow j$. Denote~$[S_j^{\mathcal{N}^{k_i}}]:=[S_j](t;\mathcal{N}^{k_i})$.
\begin{itemize}
\item If~$j$ does not belong to any cycle in~$\mathcal{N}$, then
\begin{equation}
	\label{eq:funnel_equality}
	[S_j]=\Siso\prod_{i=1}^{d_j}[S_j^{\mathcal{N}^{k_i}}],
	\qquad \textbf{\textup{(funnel equality)}},
\end{equation}
where~$\Siso$ is defined in~\eqref{def:Siso}. 

\item If~$j$ belongs to~$N_j\geq1$ distinct cycles in~$\mathcal{N}$, denoted by~$\{C_n\}_{n=1}^{N_j}$, then
\begin{subequations}
	\label{E_bounds}
	\begin{equation}
		\label{eq:funnel_inequality}
		0<[S_j]-\Siso\prod_{i=1}^{d_j}[S_j^{\mathcal{N}^{k_i}}]<\sum_{n=1}^{N_j}E(t;L_n+1),\quad t>0,\quad \textbf{\textup{(funnel inequality)}}
	\end{equation}
where~$L_n$ denotes the number of nodes in the cycle~$C_n$. The function~$E(t;L)$ satisfies the bounds
\begin{equation}
	\label{eq:funnel_bound}
	E(t;L)\le2\biggl(\frac{e\frac{q}{\lambda}t}{\lfloor{\frac{L+1}{2}}\rfloor}\biggr)^{\lfloor{\frac{L+1}{2}}\rfloor},\qquad0<t<\frac{1}{\frac{q}{\lambda}}\Bigl\lfloor{\frac{L+1}{2}}\Bigr\rfloor,
\end{equation}
and
\begin{equation}
	\label{eq:funnel_bound2}
	E(t;L)\le 2,\qquad t\geq 0,\qquad L\geq 3.
\end{equation}
\end{subequations}
\end{itemize}
\end{theorem}
	
Let~$c_L(j;G)$ denote the number of cycles of length~$L$ that pass through node~$j \in \cal M$~in the graph~$G \in \GCMF$. Define the expected number of such cycles, conditional on~$j$ having degree~$d$, by
\begin{equation}
	\label{eq:C_L}
	C_L^d:=\mathbb{E}_{\GCM}\bigl[c_L(j)\mid \deg (j)=d\bigr].
\end{equation}
Since the sampling probability~$\mathbb{P}(\GCM=G)$ is invariant under permutations of the nodes, the quantity~$C_L^d$ is independent of~$j$. 
	
We now show that on random networks, the effect of cycles becomes negligible as~$M \to \infty$, so that~$\SBd$ can be computed using the funnel equality~\eqref{eq:funnel_equality}: 
\begin{lemma}
	\label{lem:S_B_d-funnel}
Consider the {\rm Bass/SI} model~{\rm (\ref{def:model},\ref{eqs:CM-network})} on random networks. Let~$\SBd$ be given by~{\rm (\ref{eq2})}. Then
\begin{equation}
	\label{S_Bd_convergence}
	\SBd = \lim_{M \to \infty} \mathbb{E}_{\GCM} \Big[ \Siso \, \prod_{i=1}^{d} \big[S_j^{\mathcal{N}^{k_i}}\big] \,\Big|\,  \deg (j)=d \Big],\qquad d= 1,2,\dots.
\end{equation}
\end{lemma}
\begin{proof}
Let~$j$ be a node of degree-$d$. By Theorem~\ref{thm:Funnel}, if~$j$ belongs to~$N_j \ge 0$~cycles~$\{C_n\}_{n=1}^{N_j}$, then
\begin{equation}
	\label{eq:funnel-ineq-regular-d-upper-bound}
	0 \le 	[S_j] - \Siso \, \prod_{i=1}^{d} \big[S_j^{\mathcal{N}^{k_i}}\big] 
	\le  \sum_{n=1}^{N_j}E(t;L_n+1) , \qquad t>0,
\end{equation}
where~$E(t;L)$ satisfies the bounds~\eqref{eq:funnel_bound} and~\eqref{eq:funnel_bound2}.\,\footnote{Note that $N_j=0$ if $d=1$.} Since each cycle containing~$j$ has some length $L \ge 3$, we may rewrite~\eqref{eq:funnel-ineq-regular-d-upper-bound} as
\[
		0 \le 	[S_j] -
		\Siso \, \prod_{i=1}^{d} \big[S_j^{\mathcal{N}^{k_i}}\big] 
		\le  \sum_{L=3}^{M} c_L(j)\, E(t;L+1) , \qquad t>0,
\]
where~$c_L(j)$ denotes the number of distinct cycles of size~$L$ passing through~$j$ in~$G$. Taking expectations conditional on~$\deg (j)=d$ and using~\eqref{eq:C_L} yields
\begin{subequations}
	\label{eqs:E_G[S]}
\begin{equation}
	0 \le \mathbb{E}_{\GCM} \bigg[ [S_j]- 
	\Siso \, \prod_{i=1}^{d} \big[S_j^{\mathcal{N}^{k_i}}\big] \,\Big|\, \deg (j)=d \bigg] 
	\le \sum_{L=3}^{M} C_L^d \, E(t;L+1), \qquad t>0.
\end{equation}
Fix~$t>0$, and define $L_0(t):= \max\big\{2,\left \lceil 2\frac{q}{\lambda}t-1 \right \rceil \!\big\}$. Then $0<t< \frac{\lambda}{q}  \Big \lfloor{\frac{L+2}{2}} \Big \rfloor$ for all $L> L_0(t)$. Applying the bounds~\eqref{eq:funnel_bound} and~\eqref{eq:funnel_bound2} for~$E(t;L+1) $, we obtain
\begin{equation}
\begin{aligned}
		\sum_{L=3}^{M} C_L^d \, E(t;L+1) 
		\le
		2  \sum_{L=3}^{L_0(t)} 
		C_L^d\,
		+ \,
		2 \!\!\!\!\!\! \sum_{L=L_0(t)+1}^{M} 
		\!\!\!\!\!\!
		C_L^d
		\bigg(\frac{e\frac{q}{\lambda}t}{\left \lfloor{\frac{L+2}{2}}\right \rfloor}\bigg)^{\left \lfloor{\frac{L+2}{2}}\right \rfloor}.
\end{aligned}
\end{equation}
Since $L_0(t)$ is independent of~$M$, using the upper bound~\eqref{eq:E_G[c_L]-d-regular-bound} for~$C_L^d$, we obtain
\begin{equation}
	\begin{aligned}
					\sum_{L=3}^{L_0(t)} C_L^d
					\le 
					\frac{\alpha_d}{M}\sum_{L=3}^{L_0(t)}(\beta_\lambda)^L
					= O\left(\frac1M \right), \qquad M \to \infty.
	\end{aligned}
\end{equation}
Similarly, 
\begin{equation}
	\begin{aligned}
					&	\sum_{L=L_0(t)+1}^{M} C_L^d 
					\bigg(\frac{e\frac{q}{\lambda}t}{\lfloor{\frac{L+2}{2}}\rfloor}\bigg)^{\lfloor{\frac{L+2}{2}}\rfloor}
					\le  \frac{\alpha_d}{M}
					\sum_{L=L_0(t)+1}^{M} (\beta_\lambda)^L
					\bigg(\frac{e\frac{q}{\lambda}t}{ \lfloor{\frac{L+2}{2}}\rfloor}\bigg)^{ \lfloor{\frac{L+2}{2}} \rfloor}
					= O\biggl(\frac1M \biggr), \quad M \to \infty,
	\end{aligned}
\end{equation}
where the super-exponential decay in~$L$ ensures that the sum remains uniformly bounded in~$M$. 
\end{subequations}
Letting~$M\to\infty$ in relations~\eqref{eqs:E_G[S]} and using~\eqref{eq1} and~\eqref{eq2}, we obtain~\eqref{S_Bd_convergence}.
\end{proof}

Recall that for any node~$j$ lying on a cycle, the strict funnel inequality holds (Theorem~\ref{thm:Funnel}). Nevertheless, Lemma~\ref{lem:S_B_d-funnel} shows that, as~$M \to \infty$, $\SBd$ can be computed using the funnel {\em equality}. This is because, although the number of cycles of length~$L$ grows exponentially in~$L$, see~\eqref{eq:E_G[c_L]-d-regular-bound}, their contribution to the adoption/infection probability decays at the super-exponential rate~${L^{-\frac{L}{2}}}$, see~\eqref{eq:funnel_bound}. Consequently, the cumulative effect of cycles vanishes as~$M \to \infty$.

\subsection{Independence of~$\{ [S_j^{\widetilde{\mathcal{N}}^{k_i}}\big]\}_{i=1}^{d_j}$}
	
Next, we simplify the right-hand side of~\eqref{S_Bd_convergence}.
\begin{lemma}
	\label{lem:end-pf-d-reg}
Assume the conditions of Lemma~{\rm \ref{lem:S_B_d-funnel}}. Then, for any~$j \in \cal M$ and~$d=1,2,\dots$, 
\begin{equation}
	\label{eq:end-pf-d-reg}
	\lim_{M \to \infty} \mathbb{E}_{\GCM} \Big[
	\Siso \, \prod_{i=1}^{d} \big[S_j^{\mathcal{N}^{k_i}}\big] \,\Big|\, \deg (j)=d  \Big]
	=		
	\Siso \, \prod_{i=1}^{d}  \lim_{M \to \infty} \mathbb{E}_{\GCM}
	\Big[
	\big[S_j^{\mathcal{N}^{k_i}}\big] \,\Big|\, \deg (j)=d  \Big].
\end{equation}
\end{lemma}
\begin{proof}
Since~$\Siso$ is independent of~$G$, see~\eqref{def:Siso},
\begin{subequations}
	\label{eqs:end-pf-d-reg}
\begin{equation}
		\mathbb{E}_{\GCM} \Big[
		\Siso \, \prod_{i=1}^{d} \big[S_j^{\mathcal{N}^{k_i}}\big] \,\Big|\, \deg (j)=d  \Big]
		=		
		\Siso \, \mathbb{E}_{\GCM} \Big[
		\prod_{i=1}^{d} \big[S_j^{\mathcal{N}^{k_i}}\big] \,\Big|\, \deg (j)=d  \Big].	
\end{equation}
Let~$j\in\mathcal{M}$ with~$\deg (j)=d$. By the {\em indifference principle}~\cite{Bass-boundary-18}, the quantity~$\big[S_j^{\mathcal{N}^{k_i}}\big]$ can be computed on the modified network~$\widetilde{\cal N}^{k_i}$, obtained from~${\cal N}^{k_i}$ by deleting the directed edge $j \to k_i$, i.e.,
\begin{equation}
	\label{eq:[S^A_i_j]=[widetilde_S^A_i_j]}
	\big[S_j^{\mathcal{N}^{k_i}}\big] = \big[S_j^{\widetilde{\mathcal{N}}^{k_i}}\big],
	\qquad i=1, \dots, {d}, 
\end{equation}
\end{subequations}
where $\big[S_j^{\widetilde{\mathcal{N}}^{k_i}}\big](t):= [S_j](t;\widetilde{\mathcal{N}}^{k_i})$. In $\widetilde{{\cal N}}^{k_i}$, node~$j$ has indegree one and outdegree zero, and it can adopt only through internal influence from node~$k_i$. Therefore, the master equation for~$\big[S_j^{\widetilde{\mathcal{N}}^{k_i}}\big]$ is given by~\cite{Bass-boundary-18}
 \begin{equation*}
	\frac{d}{dt} \big[S_j^{\widetilde{\mathcal{N}}^{k_i}}\big]+ \frac{q}{\lambda}\big[S_j^{\widetilde{\mathcal{N}}^{k_i}}\big] 
	=
	\frac{q}{\lambda} \, \big[S_{k_i}^{\widetilde{\mathcal{N}}^{k_i}}\big],\qquad \big[S_j^{\widetilde{\mathcal{N}}^{k_i}}\big](0)=1.
\end{equation*}

Let network $\widetilde{\cal N}$ be obtained from the original network~$\cal N$ by deleting the~$d$~directional edges emanating from~$j$, and let $[\widetilde{\, \cdot \,} ]$ denote susceptibility probabilities computed on~$\widetilde{{\cal N}}$. Since there are no outgoing edges from~$j$ in $\widetilde{\cal N}$ and in ~$\{\widetilde{\cal N}^{k_i}\}$, it follows that
\[
   \big[S_{k_i}^{\widetilde{\mathcal{N}}^{k_i}}\big] = [\widetilde{S_{k_i}}], \qquad i=1, \dots, d. 
\]
%The susceptibility probability~$[S_j^{\widetilde{\mathcal{N}}^{k_i}}\big]$ is evaluated on the network~$\widetilde{{\cal N}}^{k_i}$, obtained from~$\widetilde{{\cal N}}$ by setting~$\Izero_j :=0$ and~$ p_j(t):= 0$, and deleting all incoming edges to~$j$ except for the edge~$ k_i \to j$. % In this network, node~$j$ has degree-one and can adopt only through internal influence from its unique neighbor~$k_i$. % moreover, $j$ is non-influential to~$k_i$.
%% Therefore, 
%By~\cite{Bass-boundary-18}, the master equation for~$\big[\widetilde{S_j^{\mathcal{N}^{k_i}}}\big]$ is
%\[
%\frac{d}{dt}\big[\widetilde{S_j^{\mathcal N^{k_i}}}\big]
%+\frac{q}{\lambda}\big[\widetilde{S_j^{\mathcal N^{k_i}}}\big]
%=
%\frac{q}{\lambda}
%\big[\widetilde{S_j^{\mathcal N^{k_i}}} \,
%\cap \,\widetilde{S_{k_i}^{\mathcal N^{k_i}}}\big],
%\qquad
%\big[\widetilde{S_j^{\mathcal N^{k_i}}}\big](0)=1.
%\]
%In $\widetilde{{\cal N}}^{k_i}$, node~$j$ has degree-one and can adopt only through internal influence from its unique neighbor~$k_i$, hence the susceptibility of \(k_i\) implies susceptibility of \(j\). Therefore,
%\[
%\big[\widetilde{S_j^{\mathcal N^{k_i}}}
%\cap\widetilde{S_{k_i}^{\mathcal N^{k_i}}}\big]
%=
%\big[\widetilde{S_{k_i}^{\mathcal N^{k_i}}}\big].
%\]
%Because $j$ is non-influential to~$k_i$ both in $\widetilde{{\cal N}}^{k_i}$ and in $\widetilde{{\cal N}}$, we have
%\[
%\big[\widetilde{S_{k_i}^{\mathcal N^{k_i}}}\big]
%=
%[\widetilde{S_{k_i}}].
%\]
Combining the last two equalities gives
 \begin{equation}
	\label{eq:d_dt_[widetilde_S_j^A_i]}
	\frac{d}{dt} \big[S_j^{\widetilde{\mathcal{N}}^{k_i}}\big]+ \frac{q}{\lambda}\big[S_j^{\widetilde{\mathcal{N}}^{k_i}}\big] 
	=
	\frac{q}{\lambda} \, [\widetilde{S_{k_i}}],\qquad \big[S_j^{\widetilde{\mathcal{N}}^{k_i}}\big](0)=1.
\end{equation}
%
%
%
%\begin{equation}
%	\label{eq:d_dt_[widetilde_S_j^A_i]}
%	\frac{d}{dt} \big[\widetilde{S_j^{\mathcal{N}^{k_i}}}\big]+ \frac{q}{\lambda} \big[\widetilde{S_j^{\mathcal{N}^{k_i}}}\big] 
%	=
%	\frac{q}{\lambda} \, [\widetilde{S_{k_i}}],\qquad \big[\widetilde{S_j^{\mathcal{N}^{k_i}}}\big](0)=1.
%\end{equation}

In the network~$\widetilde{{\cal N}}$, the only connection among the nodes~$\{k_{i}\}_{i=1}^{d}$  is that they are all adjacent to~${j}$. Since in this network there are no outgoing edges from~$j$, the susceptibility probabilities~$\{[\widetilde{S_{k_{i}}}] \}_{i=1}^{d}$ become asymptotically independent in~$\GCM$ as~$M \to \infty$. Since~$[S_j^{\widetilde{\mathcal{N}}^{k_i}}\big]$ is completely determined by~$[\widetilde{S_{k_i}}]$, see~\eqref{eq:d_dt_[widetilde_S_j^A_i]}, the collection $\big\{ [S_j^{\widetilde{\mathcal{N}}^{k_i}}\big]\big\}_{i=1}^{d}$ becomes independent in~$\lim_{M \to \infty} \GCM$ as well. Therefore,
\begin{equation}
	\label{eq:end-pf-d-regular-product}
	\lim_{M \to \infty} 
	\mathbb{E}_{\GCM} \Big[ \prod_{i=1}^{d}  [S_j^{\widetilde{\mathcal{N}}^{k_i}}\big]\,\Big|\, \deg (j)=d  \Big]
	=
	\prod_{i=1}^{d} 
	\lim_{M \to \infty} 
	\mathbb{E}_{\GCM} \Big[  [S_j^{\widetilde{\mathcal{N}}^{k_i}}\big]  \,\Big|\, \deg (j)=d    \Big].
\end{equation}
The result follows from~\eqref{eqs:end-pf-d-reg} and~\eqref{eq:end-pf-d-regular-product}. 
\end{proof}

\subsection{Deriving a single reduced master equation}

Consider a random network. Pick at random a node~$j \in \cal M$ with degree $d \ge 1$, set~$\Izero_j:=0$ and~$p_j:=0$. Select one neighbor of~$j$ uniformly at random, call it \(k_1(j)\), retain the edge between~$j$ and~$k_1$ and delete the other $d-1$~edges of~$j$. Denote the large-population limit of the expected susceptibility probability of~$j$ by~$\theta(t)$:
\begin{equation}
		\label{eq:def-theta}
	\theta(t):=\lim_{M\to\infty}\mathbb{E}_{\GCM}\Bigl[\big[S_{j}^{\mathcal{N}^{k_1}}\big]\,\Big|\,\deg(j) \ge 1\Bigr].
\end{equation}
Thus, $\theta(t)$ denotes the expected susceptibility probability of a degree-one node that can only experience peer influence, in an otherwise infinite random network. By construction, we also have   
\begin{equation}
	\label{eq:y-def-d-regular-pf}	
	\theta(t)=\lim_{M\to\infty}\mathbb{E}_{\GCM}\Bigl[\big[S_{j}^{\mathcal{N}^{k_i}}\big]\,\Big|\,\deg(j) =d \Bigr], 
	\qquad i = 1, \dots,d, \quad   d=1,2, \dots
\end{equation}

	\begin{lemma}
		\begin{equation}
			\label{eq:S^d-regular=y^d}
			\SBd(t) = \Siso(t) \, \theta^{d}(t),\qquad d=1,2,3,\cdots.
		\end{equation}
	\end{lemma}
	\begin{proof}
	%	Consider an infinite random network. Pick at random a node~$j \in \cal M$ with degree $d \ge 1$, set~$\Izero_j:=0$ and~$p_j:=0$, and delete~$d-1$ of its edges. 
		Combining~\eqref{S_Bd_convergence}, \eqref{eq:end-pf-d-reg}, and~\eqref{eq:y-def-d-regular-pf}, we have 
		\begin{equation*}
			%\label{S_Bd_convergenceular-interim}
			\SBd  = 
			\Siso  \,
			\prod_{i=1}^{d} 
			\lim_{M \to \infty} 
			\mathbb{E}_{\GCM} \left[ \big[S_j^{\mathcal{N}^{k_i}}\big] \,\Big|\, \deg (j)=d \right] = \Siso \, \theta^{d}.
		\end{equation*}
%		From the definition of~$\theta(t)$ and~$\big[S_j^{\mathcal{N}^{k_i}}\big]$, see Theorem~\ref{thm:Funnel}, it follows that 
%		\begin{equation}
%			\label{eq:y-def-d-regular-pf}
%			\lim_{M \to \infty}\mathbb{E}_{\GCM} \left[ \big[S_j^{\mathcal{N}^{k_i}}\big]   \,\Big|\, \deg (j)=d  \right]
%			=	\theta(t),	\qquad i = 1, \dots, d.  
%		\end{equation}
%		Therefore, the result follows.
	\end{proof}
	
Let $\theta_d(t)$ denote the expected susceptibility probability of the modified node~$j$ used in the definition of~$\theta$, conditional on its retained neighbor~$k_1(j)$ having degree~$d$:
	\begin{equation}
		\label{eq:theta_d-def}
	\theta_d(t):=\lim_{M\to\infty}\mathbb{E}_{\GCM}\left[\bigl[S_j^{\mathcal{N}^{k_1}}\bigr](t)\,\middle|\,\deg(k_1(j))=d,\ \deg(j)\ge1\right],
	\qquad d\ge1,\quad \rho_d>0.
	\end{equation}
	
	\begin{lemma}
		\begin{equation}
			\label{eq4}
			\theta(t)=\sum_{d=1}^{\infty}\frac{d\rho_d}{\lambda}\theta_d(t).
		\end{equation}
	\end{lemma}
\begin{proof}
Pick at random a node~$j\in\mathcal{M}$ with $\deg(j)\ge1$, and choose one of its neighbors uniformly at random, denoting it by~$k_1(j)$. By~\eqref{eq:def-theta} and the law of total expectation,
		\begin{align*}
			\theta(t)
			%&=\lim_{M\to\infty}\mathbb{E}_{\GCM}\Bigl[\big[S_{j}^{\mathcal{N}^{k_1}}\big]\,\Big|\,\deg(j) \ge 1
			%\Bigr]\\
			%&
			=\lim_{M\to\infty}\sum_{d=1}^{M-1}\mathbb{P}\Big(
			\deg\bigl(k_{1}(j)\bigr)=d\, \big|\, \deg(j) \ge 1\Big)\,\mathbb{E}_{\GCM}\Bigl[\big[S_{j}^{\mathcal{N}^{k_1}}\big]\,\big|\, \deg\bigl(k_{1}(j)\bigr)=d, \,\deg(j) \ge 1\Bigr].
		\end{align*}
	Letting $M \to \infty$, and using~\eqref{eq:theta_d-def} and $\lim_{M\to\infty}\mathbb{P}\Bigl(\deg\bigl(k_{1}(j)\bigr)=d\,\big|\, \deg(j)\ge 1\Bigr)=\frac{d\rho_d}{\lambda}$, see Condition~\ref{Assumption4}, %and~\[\lim_{M\to\infty}\mathbb{E}_{\GCM}\biggl[\big[S_{j}^{\mathcal{N}^{k_1}}\big]\,\big|\, \deg\bigl(k_{1}(j)\bigr)=d, \,\deg(j) \ge 1\biggr]=\theta_d,\] 
	yields the result.
	\end{proof}

	\begin{lemma}
		The function~$\theta(t)$ satisfies the equation
		\begin{equation}
			\label{eq:d_theta_dt-d-regular-funnel-pf}
			\frac{d\theta}{dt}=\frac{q}{\lambda}\Big(-\theta+\Siso\frac{\Psi'(\theta)}{\lambda}\Big),\qquad \theta(0)=1.
		\end{equation}
	\end{lemma}
	\begin{proof}
Taking the expectation over~$\GCM$ of~\eqref{eq:d_dt_[widetilde_S_j^A_i]} with $i=1$, conditional on $\deg\bigl(k_1(j)\bigr)=d$ and $\deg(j)\ge1$, gives
\begin{equation*}
	\frac{d }{dt} \theta_d^M(t)
	+\frac{q}{\lambda} \theta_d^M(t)  = \frac{q}{\lambda} \, z_d^M(t), \qquad \theta_d^M(0)=1, 
\end{equation*}
where
$$
\begin{aligned}
	  \theta_d^M(t)&:=\mathbb{E}_{\GCM}\Bigl[\big[S_j^{\widetilde{\mathcal{N}}^{k_1}}\big]\,\big|\,\deg\bigl(k_1(j)\bigr)=d,\, \deg(j)\ge1\Bigr], \\ z_d^M(t)&:=\mathbb{E}_{\GCM} \Big[ [\widetilde{S_{k_1}}]\,\big\vert \deg\bigl(k_{1}(j)\bigr)=d, \, \deg(j)\ge1 \,\Big].	
\end{aligned}
$$
Integrating this equation gives
\[
   \theta_d^M(t)=e^{-qt/\lambda}+\frac{q}{\lambda}\int_0^t e^{-q(t-s)/\lambda}z_d^M(s)\,ds.
\]
Since~$0\le z_d^M(s)\le1$, the dominated convergence theorem, together with~\eqref{eq:[S^A_i_j]=[widetilde_S^A_i_j]} and~\eqref{eq:theta_d-def}, yields
\[
  \theta_d(t)=e^{-qt/\lambda}+\frac{q}{\lambda}\int_0^t e^{-q(t-s)/\lambda}z_d(s)\,ds, \qquad z_d(t):=\lim_{M\to\infty}z_d^M(t).
\]
 Differentiating this identity yields
\begin{equation}
	\label{eq:d_theta_d-inter}
	\frac{d\theta_d}{dt}+\frac{q}{\lambda}\theta_d=\frac{q}{\lambda}z_d,\qquad \theta_d(0)=1.
\end{equation}

%
%\begin{equation*}
%			\frac{d }{dt} \mathbb{E}_{\GCM} \Big[ [S_j^{\widetilde{\mathcal{N}}^{k_1}}\big]
%		\,\big\vert \deg\bigl(k_{1}(j)\bigr)=d \,  \Big]
%			+\frac{q}{\lambda} \,\mathbb{E}_{\GCM} \Big[ [S_j^{\widetilde{\mathcal{N}}^{k_1}}\big] \,\big\vert \deg\bigl(k_{1}(j)\bigr)=d \, \Big] = \frac{q}{\lambda} \, 
%			\mathbb{E}_{\GCM} \Big[ [\widetilde{S_{k_1}}]\,\big\vert \deg\bigl(k_{1}(j)\bigr)=d\,\Big],
%		\end{equation*}
%		with the initial condition $  \mathbb{E}_{\GCM} \Big[ \big[{S_j^{\mathcal{\widetilde N}^{k_1}}}\big] \,\big\vert \deg\bigl(k_{1}(j)\bigr)=d \, \Big](0)=1$.
%		
%		 Letting~$M \to \infty$ and using~\eqref{eq:[S^A_i_j]=[widetilde_S^A_i_j]} gives
%		\begin{equation}
%			  \label{eq:d_theta_d-inter}
%			\frac{d \theta_d}{dt} 
%			+\frac{q}{\lambda} \theta_d =
%			\frac{q}{\lambda}\, z_d,\qquad z_d:=
%			\lim_{M \to \infty} z_d^M,\qquad \theta_d(0)=1.
%		\end{equation}
	
Since node~$j$ has no outgoing edges in~$\widetilde{\mathcal{N}}(G)$, it cannot influence node~$k_1$. Hence, by the indifference principle, we may remove~$j$ and its incident edges when computing~$[\widetilde{S}_{k_1}]$. Conditional on $\deg(k_1(j))=d$ in the original graph, node~$k_1$ then has $d-1$ remaining neighbors, while its external-influence rate and initial infection probability remain $p$ and $i^0$, respectively. Applying the same arguments leading to~\eqref{eq:S^d-regular=y^d} yields 
%	
%	 as above, and using the asymptotic independence of the remaining branches and their common limiting susceptibility factor~$\theta(t)$, gives
	\[
	z_d=[S^{\mathrm{isolated}}]\,\theta^{d-1}.
	\]
	For $d=1$, node~$k_1$ has no remaining neighbors, so the same formula holds with the empty product equal to~$1$. Substituting this expression into~\eqref{eq:d_theta_d-inter}, we get
%	
%	
%	
%		In the network~$\widetilde{{\cal N}}(G)$,~$k_1$ is a node of indegree~$d-1$,\,\footnote{Since the edge~$ j \to k_1$ was deleted.} in an otherwise infinite random network, and so~$z_d=\big[S_{B_{d-1}}^{\Ginfty}\big]$. Therefore
%		\begin{equation}
%			\frac{d \theta_d}{dt} 
%			+\frac{q}{\lambda} \theta_d =
%			\frac{q}{\lambda}\, 
%			\big[S_{B_{d-1}}^{\Ginfty}\big],\qquad \theta_d(0)=1.
%		\end{equation}
%		Substituting~\eqref{eq:S^d-regular=y^d} gives
		\begin{equation}
			\frac{d \theta_d}{dt} 
			+\frac{q}{\lambda} \theta_d =
			\frac{q}{\lambda}\, 
			\Siso \theta^{d-1}
			,\qquad \theta_d(0)=1.
		\end{equation}
		Multiplying this equation by~$\frac{d \rho_d}{\lambda}$ and summing over~$d$ gives
		\begin{equation}
			\label{eq430}
			\frac{d}{dt}\sum_{d=1}^{\infty}\frac{d\rho_{d}}{\lambda}\theta_{d}=-\frac{q}{\lambda}\sum_{d=1}^{\infty}\frac{d\rho_{d}}{\lambda}\theta_{d}+\frac{q}{\lambda}\Siso\,\sum_{d=1}^{\infty}\frac{d\rho_{d}}{\lambda}\theta^{d-1}.
		\end{equation}
		Substituting~\eqref{eq4} and~$\Psi'=\sum_{d=1}^{\infty}d\rho_d \theta^{d-1}$ in~\eqref{eq430} yields~\eqref{eq:d_theta_dt-d-regular-funnel-pf}.
	\end{proof}
	Finally, an isolated node has susceptibility~$[S^{\mathrm{isolated}}]$. Hence, averaging over the degree distribution and using~\eqref{eq:S^d-regular=y^d} gives
\[
	[S^{\mathcal{G}^{\infty}}] =\rho_0[S^{\mathrm{isolated}}]+\sum_{d=1}^{\infty}\rho_d[S^{\mathrm{isolated}}]\,\theta^d = [S^{\mathrm{isolated}}] \,\Psi(\theta).
\]
	Therefore,
\[
   f^{\mathcal{G}^{\infty}} = 1-[S^{\mathcal{G}^{\infty}}]=1-[S^{\mathrm{isolated}}]\,\Psi(\theta),
\]
which, together with equation~\eqref{eq:d_theta_dt-d-regular-funnel-pf} for~$\theta$, completes the proof of Theorem~\ref{thm:f^CM}.
	
\bibliographystyle{plain}
\bibliography{bib_file}

@BOOK(Rogers-03,
  Author	=   {E.M. Rogers},
  Edition       =  {fifth},
  Title		= {Diffusion of Innovations},
  Publisher	=  {Free Press},
  Address	=  {New York},	
  Year		=  2003
)

@book{Epidemics-on-Network-17,
  author    = {Kiss, I. Z. and Miller, J. C. and Simon, P. L.},
  title     = {Mathematics of Epidemics on Networks},
  publisher = {Springer},
  year      = {2017},
}

@book{Barabasi-16,
  author    = {Barab{\'a}si, A. L.},
  title     = {Network Science},
  publisher = {Cambridge University Press},
  year      = {2016},
}

@book{Jackson-08,
  author    = {Jackson, M. O.},
  title     = {Social and Economic Networks},
  publisher = {Princeton University Press},
  year      = {2008},
}

@article{OR-10,
  author  = {Fibich, G. and Gibori, R.},
  title   = {Aggregate diffusion dynamics in agent-based models with a spatial structure},
  journal = {Operations Research},
  volume  = {58},
  pages   = {1450--1468},
  year    = {2010},
}

@article{Bass-monotone-convergence-23,
  author  = {Fibich, G. and Golan, A. and Schochet, S.},
  title   = {Monotone convergence of spreading processes on networks},
  journal = {Operations Research Letters},
  volume  = {64},
  pages   = {107363},
  year    = {2026},
}

@article{FibichGolanSchochet2023,
  author  = {Fibich, G. and Golan, A. and Schochet, S.},
  title   = {Compartmental limit of discrete {Bass} models on networks},
  journal = {Discrete \& Continuous Dynamical Systems - B},
  volume  = {28},
  pages   = {3052--3078},
  year    = {2023},
}

@article{OR-24,
  author  = {Fibich, G. and Levin, T. and Gillingham, K. T.},
  title   = {Boundary effects in the diffusion of new products on Cartesian networks},
  journal = {Operations Research},
  volume  = {73},
  pages   = {2026--2044},
  year    = {2025},
}

@article{Bass-percolation-20,
  author  = {Fibich, G. and Levin, T.},
  title   = {Percolation of new products},
  journal = {Physica A: Statistical Mechanics and its Applications},
  volume  = {540},
  pages   = {123055},
  year    = {2020},
}

@article{Niu-02,
  author  = {Niu, S. C.},
  title   = {A stochastic formulation of the {Bass} model of new product diffusion},
  journal = {Mathematical Problems in Engineering},
  volume  = {8},
  pages   = {249--263},
  year    = {2002},
}

@article{Sharkey-15,
  author  = {Sharkey, K. J. and Kiss, I. Z. and Wilkinson, R. R. and Simon, P. L.},
  title   = {Exact equations for {SIR} epidemics on tree graphs},
  journal = {Bulletin of Mathematical Biology},
  volume  = {77},
  pages   = {614--645},
  year    = {2015},
}

@article{Kiss-15,
  author  = {Kiss, I. Z. and Morris, C. G. and S{\'e}llye, F. and Simon, P. L. and Wilkinson, R. R.},
  title   = {Exact deterministic representation of {Markovian SIR} epidemics on networks with and without loops},
  journal = {Journal of Mathematical Biology},
  volume  = {70},
  pages   = {437--464},
  year    = {2015},
}

@article{Volz2008,
  author  = {Volz, E.},
  title   = {{SIR} dynamics in random networks with heterogeneous connectivity},
  journal = {Journal of Mathematical Biology},
  volume  = {56},
  pages   = {293--310},
  year    = {2008},
}

@article{Miller2011,
  author  = {Miller, J. C.},
  title   = {A note on a paper by Erik Volz: {SIR} dynamics in random networks},
  journal = {Journal of Mathematical Biology},
  volume  = {62},
  pages   = {349--358},
  year    = {2011},
}

@article{Decreusefond2012,
  author  = {Decreusefond, L. and Dhersin, J.-S. and Moyal, P. and Tran, V. C.},
  title   = {Large graph limit for an {SIR} process in random network with heterogeneous connectivity},
  journal = {Annals of Applied Probability},
  volume  = {22},
  pages   = {541--575},
  year    = {2012},
}

@article{JansonLuczakWindridge2014,
  author  = {Janson, S. and {\L}uczak, M. and Windridge, P.},
  title   = {Law of large numbers for the {SIR} epidemic on a random graph with given degrees},
  journal = {Random Structures \& Algorithms},
  volume  = {45},
  pages   = {726--763},
  year    = {2014},
}

@misc{SSRN,
  author = {Board, S. and Meyer-ter-Vehn, M.},
  title  = {Simple contagion dynamics in tree-like networks},
  year   = {2024},
  note   = {SSRN 4908830},
}

@misc{CocomelloRamanan,
  author        = {Cocomello, J. and Ramanan, K.},
  title         = {Exact description of limiting {SIR} and {SEIR} dynamics on locally tree-like graphs},
  year          = {2023},
  archivePrefix = {arXiv},
  eprint        = {2309.08829},
  note          = {arXiv:2309.08829},
}

@article{Kiss-23,
  author  = {Kiss, I. Z. and Kenah, E. and Rempa{\l}a, G. A.},
  title   = {Necessary and sufficient conditions for exact closures of epidemic equations on configuration model networks},
  journal = {Journal of Mathematical Biology},
  volume  = {87},
  pages   = {36},
  year    = {2023},
}

@article{Bass-boundary-18,
  author  = {Fibich, G. and Levin, T. and Yakir, O.},
  title   = {Boundary effects in the discrete {Bass} model},
  journal = {SIAM Journal on Applied Mathematics},
  volume  = {79},
  pages   = {914--937},
  year    = {2019},
}

@article{Funnel-25,
  author  = {Fibich, G. and Levin, T. and Schochet, S.},
  title   = {Funnel theorems for spreading on networks},
  journal = {Chaos},
  volume  = {35},
  pages   = {073109},
  year    = {2025},
}

@article{Bass-69,
  author  = {Bass, F. M.},
  title   = {A new product growth model for consumer durables},
  journal = {Management Science},
  volume  = {15},
  pages   = {215--227},
  year    = {1969},
}

@misc{FibichGolan2025,
  author        = {Fibich, G. and Golan, A.},
  title         = {Optimal promotions of new products on networks},
  year          = {2025},
  archivePrefix = {arXiv},
  eprint        = {2504.06967},
  note          = {arXiv:2504.06967},
}

@article{MOR-22,
  author  = {Fibich, G. and Golan, A.},
  title   = {Diffusion of new products with heterogeneous consumers},
  journal = {Mathematics of Operations Research},
  volume  = {48},
  pages   = {257--287},
  year    = {2023},
}

@article{FibichLevin-Chaos2024,
  author  = {Fibich, G. and Levin, T.},
  title   = {Universal bounds for spreading on networks},
  journal = {Chaos},
  volume  = {34},
  pages   = {053101},
  year    = {2024},
}

@article{FedericoHofstad2017,
  author  = {Federico, L. and van der Hofstad, R.},
  title   = {Critical window for connectivity in the configuration model},
  journal = {Combinatorics, Probability and Computing},
  volume  = {26},
  pages   = {660--680},
  year    = {2017},
}

@article{Ben-Shimon-11,
  author  = {Ben-Shimon, S. and Krivelevich, M. and Sudakov, B.},
  title   = {Local resilience and hamiltonicity maker-breaker games in random regular graphs},
  journal = {Combinatorics, Probability and Computing},
  volume  = {20},
  pages   = {173--211},
  year    = {2011},
}

@book{vdHofstad2017,
  author    = {van der Hofstad, R.},
  title     = {Random Graphs and Complex Networks},
  volume     = {1},
  publisher = {Cambridge University Press},
  year      = {2017},
}

@article{TishbyPRE2023,
  author  = {Tishby, I. and Biham, O. and Katzav, E. and K{\"u}hn, R.},
  title   = {Distribution of the number of cycles in directed and undirected random regular graphs of degree 2},
  journal = {Physical Review E},
  volume  = {107},
  pages   = {024308},
  year    = {2023},
}

@article{Bass1994,
  author  = {Bass, F. M. and Krishnan, T. V. and Jain, D. C.},
  title   = {Why the {Bass} model fits without decision variables},
  journal = {Marketing Science},
  volume  = {13},
  pages   = {203--223},
  year    = {1994},
}

@article{Fruchter-22,
  author  = {Fruchter, G. E. and Prasad, A. and van den Bulte, C.},
  title   = {Too popular, too fast: Optimal advertising and entry timing in markets with peer influence},
  journal = {Management Science},
  volume  = {68},
  pages   = {4725--4741},
  year    = {2022},
}

@article{Fruchter2011,
  author  = {Fruchter, G. E. and van den Bulte, C.},
  title   = {Why the generalized {Bass} model leads to odd optimal advertising policies},
  journal = {International Journal of Research in Marketing},
  volume  = {28},
  pages   = {218--230},
  year    = {2011},
}

@article{Horsky-83,
  author  = {Horsky, D. and Simon, L. S.},
  title   = {Advertising and the diffusion of new products},
  journal = {Marketing Science},
  volume  = {2},
  pages   = {1--17},
  year    = {1983},
}

@article{Krishnan2006,
  author  = {Krishnan, T. V. and Jain, D. C.},
  title   = {Optimal dynamic advertising policy for new products},
  journal = {Management Science},
  volume  = {52},
  pages   = {1957--1969},
  year    = {2006},
}

@article{Teng-1983,
  author  = {Teng, J.-T. and Thompson, G. L.},
  title   = {Oligopoly models for optimal advertising when production costs obey a learning curve},
  journal = {Management Science},
  volume  = {29},
  pages   = {1087--1101},
  year    = {1983},
}

@article{Teng-1984,
  author  = {Thompson, G. L. and Teng, J.-T.},
  title   = {Optimal pricing and advertising policies for new product oligopoly models},
  journal = {Marketing Science},
  volume  = {3},
  pages   = {148--168},
  year    = {1984},
}

@book{Newman2010,
  author    = {Newman, M. E. J.},
  title     = {Networks: An Introduction},
  publisher = {Oxford University Press},
  year      = {2010},
}

@book{PMP,
  author    = {Kamien, M. I. and Schwartz, N. L.},
  title     = {Dynamic Optimization: The Calculus of Variations and Optimal Control in Economics and Management},
  publisher = {Elsevier Science},
  edition   = {2nd},
  year      = {1991},
}

@book{BirkhoffRota1989,
  author    = {Birkhoff, G. and Rota, G.-C.},
  title     = {Ordinary Differential Equations},
  publisher = {John Wiley \& Sons},
  edition   = {4th},
  year      = {1989},
}

\newpage

\begin{center}
   {\bf \Huge Online Companion}	
\end{center}

\pagenumbering{roman}

%%%%%%%%%%%%%%%%%%%%%%%%%%%%%%5
\appendix	

\section{Proof of Lemma~\ref{lem:random_graphs_conditions}}
\label{appendix_random_graphs_conditions}

\begin{proof}[\bf $\lambda$-regular graphs]
Conditions~\ref{Assumption1}, \ref{Assumption2}, and~\ref{Assumption4} follow directly from the definition of $\lambda$-regular graphs (see Section~\ref{sec:lambda_regular}). It therefore remains to verify Condition~\ref{Assumption3}. We claim that in a complete graph with $M$~nodes, the number of distinct cycles of length~$L$ is~$\frac{M(M-1) \cdots (M-L+1)}{2L}$ for any $L \in \{3,\dots,M\}$. Indeed, there are $M$ choices for the first node, $M-1$ for the second, and so on, up to $M-(L-1)$ choices for the $L$-th node. This procedure counts each cycle $L$~times due to cyclic shifts and twice due to reversal of orientation. Hence, we divide by~$2L$. 

By~\cite[Corollary~2.15]{Ben-Shimon-11}, there exists a constant $\beta_\lambda>0$, such that the probability that any fixed cycle of length~$L$ appears in ${\cal G}^{M}$ is bounded from above by $\left(\frac{\beta_\lambda}{M}\right)^L$. Therefore, the expected number of cycles of length~$L$ in a $\lambda$-regular graph with $M$~nodes satisfies
$$
  \mathbb{E}_{{\cal G}^{M}} \big[\text{\# of cycles of length $L$ in ${{\cal G}^{M}}$}  \big] < \frac{M(M-1) \cdots (M-L+1)}{2L}
		\left(\frac{\beta_\lambda}{M}\right)^L < \frac{(\beta_\lambda)^L}{2L} . 
$$
Finally, the probability that a given node~$j$ belongs to a given cycle of length~$L$ equals~$\tfrac{L}{M}$. Hence,
$$
	C_L^\lambda = \frac{L}M \mathbb{E}_{{\cal G}^{M}}\big[\text{\# of cycles of length $L$ in $\cal G^M$}  \big],
$$
which yields the desired bound and completes the proof.
\end{proof}

\begin{proof}[\bf ER graphs]
Condition~\ref{Assumption1} follows directly from the definition of ER graphs (see Section~\ref{sec:ER}). Since the degree distribution is given by~$\rho_d=e^{-\lambda}\frac{\lambda^d}{d!}$, the mean degree is 
\begin{equation*}
	\label{eq:ER_mean_degree}
	\sum_{d=1}^{\infty} d\,\rho_d = e^{-\lambda}\sum_{d=1}^{\infty} d\,\frac{\lambda^d}{d!} = e^{-\lambda}\sum_{d=1}^{\infty} \frac{\lambda^d}{(d-1)!} = e^{-\lambda}\lambda\sum_{k=0}^{\infty}\frac{\lambda^k}{k!} = \lambda<\infty.
\end{equation*}
Similarly, the second factorial moment satisfies
\begin{equation*}
	\mu_2:= \sum_{d=2}^{\infty} d(d-1)\rho_d = 		e^{-\lambda}\sum_{d=2}^{\infty} d(d-1)\frac{\lambda^d}{d!} =			e^{-\lambda}\sum_{d=2}^{\infty} \frac{\lambda^d}{(d-2)!} =			e^{-\lambda}\lambda^2\sum_{k=0}^{\infty}\frac{\lambda^k}{k!} =			\lambda^2<\infty.
\end{equation*}
Hence, Condition~\ref{Assumption2} holds. 

We next verify Condition~\ref{Assumption3}. Fix a node~$j$. We claim that in a complete graph with $M$~nodes, the number of distinct cycles of length~$L$ containing $j$ is~$\frac12 \prod_{i=1}^{L-1}(M-i)$ for any $L \in \{3,\dots,M\}$. To see that, denote the remaining nodes of the cycle by~$\{m_1,\dots,m_{L-1}\}$. There are $M-1$ choices for $m_1$, $M-2$ for $m_2$, and so on, up to $M-(L-1)$ for $m_{L-1}$. Thus, the number of ordered $(L-1)$-tuples is $\prod_{i=1}^{L-1}(M-i)$. Since each undirected cycle is counted twice (corresponding to the two traversal directions), we divide by $2$.

Suppose $\deg(j)=d$. The probability that $j$ is connected to both $m_1$ and $m_{L-1}$ is~$\frac{d}{M-1} \frac{d-1}{M-2}$. For~$i=1, \dots, L-2$, the probability that~$m_i$ is connected to~$m_{i+1}$ is~$\frac{\lambda}{M}$. Therefore, the probability that the cycle~$\{j,m_1, \dots, m_{L-1}\}$ exists is $\frac{d}{M-1} \frac{d-1}{M-2} \frac{\lambda^{L-2}}{M^{L-2}}$. Combining these two estimates yields
\begin{equation}
	\label{eq801}
	C_{L}^{d}=d(d-1)\frac{\lambda^{L-2}}{M^{L-2}}\frac{1}{2}\prod_{i=3}^{L-1}(M-i)\leq\frac{d(d-1)}{2}\frac{\lambda^{L-2}}{M},
\end{equation}
which establishes Condition~\ref{Assumption3}.

Finally, we verify Condition~\ref{Assumption4}. Let~$\deg (j)>0$, and let $k$ be a neighbor of~$j$ (i.e., $e_{j,k}=1$). Denote $\rho_{{\rm nbr},d}^M := \mathbb{P}\bigl(\deg(k)=d \,\big|\, e_{j,k}=1 \bigr)$. Conditional on $e_{j,k}=1$, node $k$ can connect to the remaining $M-2$ nodes independently with probability $\frac{\lambda}{M}$. Hence,  $\deg(k)\,\big|\, (e_{j,k}=1) \ \sim\ 1+\mathrm{Bin}\!\left(M-2,\frac{\lambda}{M}\right)$.
Therefore,
\[
	\rho_{{\rm nbr},d}^M
	= \binom{M-2}{d-1}\Bigl(\frac{\lambda}{M}\Bigr)^{d-1}
	\Bigl(1-\frac{\lambda}{M}\Bigr)^{M-1-d}.
\]
Using the identity $\binom{M-2}{d-1}=\frac{d}{M-1}\binom{M-1}{d}$, we obtain
\[
	\rho_{{\rm nbr},d}^M
	=\frac{d}{(M-1)\frac{\lambda}{M}}\,
	\binom{M-1}{d}\Bigl(\frac{\lambda}{M}\Bigr)^d
	\Bigl(1-\frac{\lambda}{M}\Bigr)^{M-1-d}
	=\frac{d\,\rho_d^M}{(M-1)\frac{\lambda}{M}}.
\]
Letting $M\to\infty$ completes the proof of Condition~\ref{Assumption4}.
\end{proof}

%%%--------------------------------------------------------------------------
Consider a random graph with $M$~nodes whose degree sequence is given by $\deg(j) = d_j^M$ for $j = 1, \dots, M$, where $\{d_j^M\}_{j=1}^M$ is a random permutation of a prescribed sequence of nonnegative integers $\{\tilde{d}_j^M\}_{j=1}^M$. We assume that each $\tilde{d}_m^M \in \{0,1, \dots, M-1\}$ and that the total degree $S^M:=\sum_{j=1}^{M}\tilde{d}_j^M$ is even. The mean degree and second factorial moment of the degree distribution are defined by
\begin{subequations}
		\label{deg_regularity_conditions}
\begin{equation}
	\label{def_lambda_M_mu_2_M}
   \lambda^M :=\frac{1}{M}S^M,\qquad 
    \mu_2^M :=\frac{1}{M}\sum_{j=1}^M d_j^M(d_j^M-1).
\end{equation}
Let \(D^M\) denote the degree of a uniformly chosen node. Following \cite[Condition 7.8]{vdHofstad2017}, we assume that \(D^M \xrightarrow{d} D\) as \(M \to \infty\), where \(D\) is a nonnegative integer-valued random variable, and 
\begin{equation}
	\label{deg_regularity_conditions1}
	\lambda := \E[D] = \lim_{M\to\infty}\lambda^M \in (0,\infty),
	\qquad
	\mu_2 := \E[D(D-1)] = \lim_{M\to\infty}\mu_2^M \in [0,\infty).
\end{equation}
\end{subequations}

The random configuration model graph~${\mathcal G}^{M}$ is constructed as follows:
\begin{enumerate}
\item For each node~$j$, create $d_j^M$ copies of the node, referred to as \emph{half-edges}.

\item Form a multigraph ${\mathcal G}^{M}_\star$ by selecting a uniform random matching of the $S^M$ half-edges. Each matched pair of half-edges is joined to form an undirected edge.

\item If the resulting multigraph ${\mathcal G}^{M}_\star$ is simple, (i.e., contains no self-loops or multiple edges), set~${\mathcal G}^{M}:={\mathcal G}^{M}_\star$. Otherwise, discard it and repeat Step~2.
\end{enumerate}

\begin{proof}[\bf Configuration-model graphs]
Condition~\ref{Assumption1} holds by construction. Observe that $\rho_d^M=\mathbb{P}(D^M=d)$ and $\rho_d =\mathbb{P}(D=d)$ for all $d=0,1, \dots$. Since $D^M \to D$ in distribution as~$M\to\infty$, it follows that $\lim_{M\to\infty}\rho_d^M= \rho_d$.
Moreover, by~\eqref{deg_regularity_conditions1}, $\lambda$ and~$\mu_2$ are finite. Hence Condition~\ref{Assumption2} is satisfied. Condition~\ref{Assumption4} is established in~\cite[Eq. (7.7.7)]{vdHofstad2017} and in~\cite[Section 13.3]{Newman2010}. It therefore remains to verify Condition~\ref{Assumption3}.

Define~$\nu_M:=\frac{\mu_2^M}{\lambda^M}$. By~\eqref{deg_regularity_conditions1}, there exists~$M_1\in\mathbb N$ (independent of $d$ and $L$) such that
\begin{equation}
	\label{eq802}
   \max\big\{ \mu_2^M,1\big\} \geq \frac{\max\big\{ \mu_2 ,1\big\}}{2}>0, \quad \max\Big\{ \nu_M,\frac{1}{\lambda^{M}}\Big\} \leq 2\,\max\Big\{ \nu,\frac{1}{\lambda}\Big\}, \qquad M\geq M_1.
\end{equation}
Let~$c_\star(j,L)$ denote the number of distinct cycles of length~$L$ in~${\cal G}^M_\star$ that pass through node~$j$. We claim that
\begin{equation}
	\label{eq:lem1}
	\E\bigl[c_\star(j,L)\,\mid d_j^M=d\bigr] \le \frac{d(d-1)}{\max\big\{ \mu_2 ,1\big\} }\frac{\Bigl(8e\,\max\big\{ \nu,\frac{1}{\lambda}\big\} \Bigr)^{L}}{M},\qquad M\geq M_1.
\end{equation}
Define $p_{\rm simple}:=\lim_{M\to\infty}\mathbb P\bigl(\,\mathcal G^M_\star\text{ simple}\bigr)$.
By~\cite[Theorem~7.12]{vdHofstad2017}, $p_{\rm simple} = e^{-\frac{\nu}{2}-\frac{\nu^2}{4}}>0$. Consequently, there exists~$M_2\in\mathbb{N}$ such that
\[
\mathbb P\bigl(\,\mathcal G^M_\star\text{ simple}\bigr) \geq \frac{1}{2} \, p_{\rm simple},\qquad M\geq M_2.
\]
Define 
$$
  	C_L^d  :=
  \E\bigl[c_\star(j,L) \mid d_j^M = d, \, \mathcal G^M_\star\text{ simple}\bigr], \qquad d=0,1,\dots
$$  
By conditioning,
\begin{equation*}
	\label{pr13B}
	\begin{aligned}
	C_L^d & =
	\frac{\E\bigl[c_\star(j,L)\mathds{1}_{\{\mathcal G^M_\star\text{ simple}\}} \mid d_j^M = d \bigr]}
	{\mathbb P\bigl(\mathcal G^M_\star\text{ simple}\bigr)}
	\le
	\frac{\E[c_\star(j,L) \mid d_j^M = d ]}
	{\mathbb P\bigl(\mathcal G^M_\star\text{ simple}\bigr)}			\le
	\frac{\E[c_\star(j,L) \mid d_j^M = d  ]}{ \tfrac12 p_{\rm simple}},
	\quad M\ge M_2.
	\end{aligned}
\end{equation*}
Condition~\ref{Assumption3} now follows by setting
$$
M_0:=\max\{M_1,M_2\}, \quad \alpha_d:=\frac{d(d-1)}{\tfrac{1}{2}p_{\rm simple}\max\big\{ \mu_2 ,1\big\} }, \quad \beta_\lambda:=8e\,\max\big\{ \nu,\frac{1}{\lambda}\big\},
$$
and applying~\eqref{eq:lem1}.	
	
To prove the claim, we first compute the probability that the random matching of the half-edges produces the cycle of length~$L$ passing through node~$j$ with ordered node sequence
\begin{equation}
	\label{cycle_nodes}
	(j, m_1, \dots, m_{L-1}).
\end{equation}
We construct the cycle sequentially. For node~$j$, there are \(d_j^M\) choices of half-edges. Each such half-edge is matched uniformly to one of the remaining $S^M-1$ half-edges. Since node~$m_1$ contributes~$d_{m_1}^M$ half-edges, the probability that a given half-edge of~$j$ is matched to a half-edge of~$m_1$ equals~$ \frac{d_{m_1}^M}{S^M-1}$. Therefore, the probability of having an edge connecting~$j$ and~$m_1$ is 
$
  \mathbb{P}\big(e_{j,m_1}=1\big) = d_j^M  \frac{d_{m_1}^M}{S^M-1}.
$
Conditioning on the existence of this edge, $m_1$ has \(d_{m_1}^M-1\) remaining half-edges, and there are $S^M-3$ unmatched half-edges in total. Hence,
%
%choices for a half-edge for node. The probability of each of these half-edges to be matched to a half edge of~$m_2$ is $\frac{d_{m_2}^M}{S^M-3}$. Therefore, the conditional probability of having an edge connecting~$m_1$ and~$m_2$ is
$
\mathbb{P}\big( e_{m_1,m_2}=1  \mid e_{j,m_1}=1\big) = (d_{m_1}^M-1)  \frac{d_{m_2}^M}{S^M-3}.
$
Proceeding inductively, 
$
\mathbb{P}\big( e_{m_2,m_3}=1  \mid e_{j,m_1}=1, \, e_{m_1,m_2}=1\big) = (d_{m_2}^M-1)  \frac{d_{m_3}^M}{S^M-5},
$
and continuing in this manner, we obtain for the final edge closing the cycle,
$$
\mathbb{P}\big( e_{m_{L-1},j}=1  \mid e_{j,m_1}=1, \, e_{m_1,m_2}=1, \dots, e_{m_{L-2},m_{L-1}}=1\big) = (d_{m_{L-1}}^M-1)  \frac{d_j^M-1}{S^M-(2L-1)}.
$$
Therefore,%\,\footnote{Different parallel edges correspond to different pairs of matched half-edges, so the same cycle may be counted more than once.} 
\[
\begin{aligned}
\mathbb{P}\big(\GCM_\star \text{ contains the cycle~\eqref{cycle_nodes}}\big)
& = \mathbb{P}\big( e_{j,m_1}=1, \, e_{m_1,m_2}=1, \dots, e_{m_{L-2},m_{L-1}}=1, e_{m_{L-1},j}=1 \big) 
\\ & = d_j^M(d_j^M-1)\,\Biggl(\prod_{k=1}^{L-1} d_{m_k}^M\bigl(d_{m_k}^M-1\bigr)\Biggr)\,
\Biggl(\prod_{k=1}^{L}\frac{1}{S^M-2k+1}\Biggr).
\end{aligned}
\]
Let $B_{-j}^L:= \big\{\mathbf m:=(m_1,\dots,m_{L-1}) \subset {\cal M} \setminus \{j\} ~ \big| ~ |\mathbf m| = L-1\big \}$. Summing over all $\mathbf m \in B_{-j}^L$ and dividing by~$2$ to account for two possible orientations for each cycle yields
\begin{equation}
	\label{eq:cycle_bound_fixed_deg_1}
	\E\bigl[c_\star(j,L)\,\mid\, d_j^M=d\bigr] = \frac{d(d-1)}{2} \Biggl(\prod_{k=1}^{L}\frac{1}{S^M-2k+1}\Biggr)	\sum_{\mathbf m \in B_{-j}^L}\prod_{k=1}^{L-1} d_{m_k}^M\bigl(d_{m_k}^M-1\bigr).
\end{equation}
The sum~$\sum_{\mathbf m \in B_{-j}^L}\prod_{k=1}^{L-1} d_{m_k}^M\bigl(d_{m_k}^M-1\bigr)$ ranges over all \emph{distinct} $(L-1)$-tuples in $\mathcal{M}\setminus\{j\}$. Since all summands are nonnegative, it can be bounded  from above by the sum over all (not necessarily distinct) $(L-1)$-tuples in $\mathcal{M}$, that is, 
\begin{equation*}
   \sum_{\mathbf{m} \in B_{-j}^L} \prod_{k=1}^{L-1} d_{m_{k}}^M \left(d_{m_{k}}^M-1\right) \leq \sum_{i_{1},\dots,i_{L-1}=1}^{M} \prod_{k=1}^{L-1} d_{i_{k}}^M \left(d_{i_{k}}^M-1\right) = \left(\sum_{i=1}^{M} d_{i}^M\left(d_{i}^M-1\right)\right)^{L-1} = \bigl(M\,\mu_2^M\bigr)^{L-1}.
\end{equation*}
Substituting the above bound into~\eqref{eq:cycle_bound_fixed_deg_1} gives
\begin{equation}
	\label{eq:cycle_bound_fixed_deg_2}
	\E\bigl[c_\star(j,L)\,\mid d_j^M =d\bigr] \leq
		\frac{d(d-1)}{2} \bigl(M\,\mu_2^M\bigr)^{L-1} 		\prod_{k=1}^{L}\frac{1}{S^M-2k+1}.
\end{equation}

We now bound the product term. We claim that
\begin{equation}
	\label{eq:product-bound}
\prod_{k=1}^{L}\frac{1}{S^M-2k+1}\leq \Bigl(\frac{4e}{M\lambda^M}\Bigr)^L.
\end{equation}
To see that, we first note that the total number of edges equals~$\frac{S^M}{2}$. Hence, any cycle satisfies $L \le \frac{S^M}{2}$. We distinguish two cases.
\begin{enumerate}
\item If $3\le L\le \frac{S^M}{4}$, then
\[
	S^M-2k+1\geq S^M-2L+1\geq S^M-\frac{S^M}{2}+1>\frac{S^M}{2},\qquad k=1,\dots,L.
\]
Using $S^M = M \lambda^M$, see~\eqref{def_lambda_M_mu_2_M}, we obtain
\[
	\prod_{k=1}^{L}\frac{1}{S^M-2k+1} \le
		\Bigl(\frac{2}{S^M}\Bigr)^L =
		\Bigl(\frac{2}{M\lambda^M}\Bigr)^L,
\]
which proves~\eqref{eq:product-bound} in this case.
 
\item If $\frac{S^M}{4}\le L\le \frac{S^M}{2}$, then
$S^M-2k+1\geq2L-2k+1$ for $k=1,\dots,L$. Hence,
\[
   \prod_{k=1}^{L}\frac{1}{S^M-2k+1}\leq\prod_{k=1}^{L}\frac{1}{2L-2k+1}=\frac{1}{(2L-1)!!}\le\frac{1}{L!}\le\Bigl(\frac{e}{L}\Bigr)^{L}.
\]
Since $\frac{M\lambda^M}{4}=\frac{S^M}{4}\leq L$, it follows that $\bigl(\frac{e}{L}\bigr)^L \le \bigl(\frac{4e}{M\lambda^M}\bigr)^L$. This establishes~\eqref{eq:product-bound} also in the second case.
\end{enumerate}

Substituting~\eqref{eq:product-bound} into~\eqref{eq:cycle_bound_fixed_deg_2} and using~\eqref{eq802}, we have
\begin{align*}
&	\E[c_{\star}(j,L)\,\mid\, d_j^M=d]	\leq\frac{d(d-1)}{2}\bigl(M\,\mu_2^M\bigr)^{L-1}\Bigl(\frac{4e}{M\lambda^{M}}\Bigr)^{L}\leq\frac{d(d-1)}{2}\bigl(M\,\max\{ \mu_2^M,1\} \bigr)^{L-1}\Big(\frac{4e}{M\lambda^{M}}\Big)^{L}\\
	& \qquad = \frac{d(d-1)}{2\max\left\{ \mu_2^M,1\right\} }\frac{\bigl(4e\,\max\big\{ \nu_{M},\frac{1}{\lambda^M}\big\} \bigr)^{L}}{M} \leq \frac{d(d-1)}{\max\{ \mu_2 ,1\} }\frac{\bigl(8e\,\max\big\{ \nu,\frac{1}{\lambda}\big\} \bigr)^{L}}{M},\qquad M\geq M_1.
\end{align*}
This proves the claimed bound~\eqref{eq:lem1} and completes the argument.%which is~\eqref{eq:lem1}.
%
%
%
%		Using this upper bound in~\eqref{eq:cycle_bound_fixed_deg_2} gives, see~\eqref{eq802},
%\begin{align*}
%	\E[c_{\star}(j,L)]&	\le\frac{d_j(d_j-1)}{2}\bigl(M\,\mu_2^M\bigr)^{L-1}\Bigl(\frac{2}{M\lambda_{M}}\Bigr)^{L}\leq\frac{d_j(d_j-1)}{2}\Bigl(M\,\max\{ \mu_2^M,1\} \Bigr)^{L-1}\Bigl(\frac{2}{M\lambda_{M}}\Bigr)^{L}\\
%	&=\frac{d_j(d_j-1)}{2\,\max\{ \mu_2^M,1\}}\frac{\Bigl(2\,\max\{
%		\nu_M,\frac{1}{\lambda_{M}}\} \Bigr)^{L}}{M}\leq\frac{d_j(d_j-1)}{\max\{ \mu_2 ,1\} }\frac{\Bigl(4\max\{ \nu,\frac{1}{\lambda}\} \Bigr)^{L}}{M},\qquad M\geq M_1,
%\end{align*}
%from which~\eqref{eq:lem1} follows.
\end{proof}

\section{Proof of Theorem~\ref{thm:limit}}
	\label{proof:lem_limit}

By~\eqref{eq:theta_ODE},
\[
\frac{d\theta}{dt}\Big|_{\theta=0}
= \frac{q}{\lambda}\Siso\frac{\rho_1(\lambda)}{\lambda}\ge0,
\qquad
\frac{d\theta}{dt}\Big|_{\theta=1}
= \frac{q}{\lambda}(\Siso-1)\le0,
\qquad
\theta(0;\lambda)=1.
\]
Hence
\begin{equation}
	\label{theta_boundaries}
	0<\theta(t;\lambda)\le1,
	\qquad t\ge0,\ \lambda>0 .
\end{equation}
For $\theta\in[0,1]$, using~\eqref{eq:Psi_definition},
\[
0\le 1-\Psi(\theta;\lambda)
=\sum_{d=1}^{\infty}\rho_d(\lambda)(1-\theta^d)
\le \sum_{d=1}^{\infty} d\,\rho_d(\lambda)
=\lambda .
\]
Therefore, by~\eqref{eq9} and $0\le\Siso(t)\le1$,
\[
0\le
\fGinftyLambda(t)-f^{\rm isolated}(t)
=\bigl(1-\Psi(\theta(t;\lambda);\lambda)\bigr)\Siso(t)
\le \lambda .
\]
Letting $\lambda\to0$ yields $\lim_{\lambda\to 0}\fGinftyLambda(t) = f^{\rm isolated}(t)$, as claimed.	
\begin{comment}
	From~\eqref{eq:theta_ODE}, we obtain $\frac{d\theta}{dt}(\theta=0)=\frac{q\rho_1}{\lambda^2}\Siso\geq 0$. Since~$\theta(0)=1$, it follows that $\theta(t) \geq 0$ for all~$t>0$. Consequently, $\Psi'(\theta) = \sum_{d=1}^\infty d \rho_d \theta^{d-1} \ge 0$. Because~$\Siso(t)\leq1$, equation~\eqref{eq:theta_ODE} implies
	\[
	\frac{d\theta}{dt}\leq F(\theta),\qquad F(\theta):=\frac{q}{\lambda}\biggl(-\theta+\frac{\Psi'(\theta;\lambda)}{\lambda}\biggr),\qquad t>0,\qquad \theta(0)=1.
	\] 
	We recall the following comparison theorem for ODEs.
	\begin{theorem}[\cite{BirkhoffRota1989}]
		\label{thm:ODE_comparison_theorem}
		Let~$F$ be locally Lipschitz in~$\theta$. If the function~$\theta$ satisfies the differential inequality~$\frac{d\theta}{dt}\leq F(\theta)$ for~$t>0$, and if~$z$ is a solution of~$\frac{dz}{dt}=F(z)$ with~$z(0)=\theta(0)$, then $\theta(t)\leq z(t)$ for all $t\geq0$.
	\end{theorem}
	Since~~$\Psi'(1;\lambda)=\lambda$, we have $F(1)=0$. Hence $z(t)\equiv 1$ is the solution to $\frac{dz}{dt}=F(z)$ with initial condition $z(0)=1$. By Theorem~\ref{thm:ODE_comparison_theorem}, it follows that $\theta(t)\leq z(t)=1$ for all~$t>0$. 
\end{comment}

To compute $\lim_{\lambda\to \infty}\fGinftyLambda(t)$, define $x_{\lambda}(t):=-\lambda\ln\bigl(\theta(t;\lambda)\bigr)$.
%prove that for any~$T>0$,
%\begin{equation}
%	\label{main_inequality}
%	\lim_{\lambda\to\infty}
%	\sup_{0\le t\le T}\bigl|f^{{\cal G}_{\lambda}}(t)-f^{\rm compart}(t)\bigr|=0.
%\end{equation}
%To this end, 
By~\eqref{theta_boundaries}, 
\begin{equation}
	\label{def_x_lambda}
	x_{\lambda}(t) \ge0, \qquad  t\geq0, \quad \lambda>0.
\end{equation}
Substituting $\theta=e^{-\frac{x_\lambda (t)}{\lambda}}$ into~\eqref{eq9} yields
\begin{subequations}
\begin{equation}
	\label{eq:fG_in_terms_of_x}
	f^{{\cal G}_{\lambda}}(t) = 	1-\Siso(t)\,\Psi\bigl(e^{-\frac{x_{\lambda}(t)}{\lambda}};\lambda\bigr).
\end{equation}
Differentiating~$x_{\lambda}(t):=-\lambda\ln\bigl(\theta(t;\lambda)\bigr)$ with respect to~$t$ and using~\eqref{eq:theta_ODE} gives
\begin{equation}
		\label{eq:x_lambda_ODE}
		\frac{dx_{\lambda}}{dt} = q \, \biggl(1-\Siso\,e^{\frac{x_{\lambda}}{\lambda}}		\frac{\Psi'\bigl(e^{-\frac{x_{\lambda}}{\lambda}};\lambda\bigr)}{\lambda}\biggr), \qquad	x_{\lambda}(0)=0.
\end{equation}
\end{subequations}
By Lemma~\ref{lem:fcomp_from_x} below, 
\begin{subequations}
\begin{equation}
	\label{f_compart_x}
	f^{\rm compart}(t)=1-\Siso(t)e^{-x_\infty(t)},
\end{equation}
where~$x_\infty(t)$ is the solution of
\begin{equation}
	\label{x_infty_ODE}
	\frac{dx_\infty}{dt}=q \, \bigl(1-\Siso(t)\, e^{-x_\infty}\bigr),
	\qquad	x_\infty(0)=0.
\end{equation}
\end{subequations}

Fix $T>0$. Subtracting~\eqref{f_compart_x} from~\eqref{eq:fG_in_terms_of_x}, using $0\le\Siso(t)\le1$, and applying the triangle inequality, we obtain
\[
\sup_{0\le t\le T}|f^{{\cal G}_{\lambda}}(t)-f^{\rm compart}(t)|
\le
\sup_{0\le t\le T}
\left|
\Psi\!\left(e^{-x_{\lambda}(t)/\lambda};\lambda\right)-e^{-x_\lambda(t)}
\right|
+
\sup_{0\le t\le T}
\left|e^{-x_\lambda(t)}-e^{-x_\infty(t)}\right|.
\]

Using the inequality $|e^{-z_1}-e^{-z_2}|\le |z_1-z_2|$ for all $z_1,z_2\ge0$, we obtain
\[
\sup_{0\le t\le T}|f^{{\cal G}_{\lambda}}(t)-f^{\rm compart}(t)|
\le
\sup_{0\le t\le T}
\left|
\Psi\!\left(e^{-x_{\lambda}(t)/\lambda};\lambda\right)-e^{-x_{\lambda}(t)}
\right|
+
\sup_{0\le t\le T}
\left|x_{\lambda}(t)-x_{\infty}(t)\right|.
\]

By Lemmas~\ref{lem:uniform_pgf} and~\ref{lem:xlambda_to_xinfty}, both terms on the right-hand side converge to $0$ as $\lambda\to\infty$, completing the proof.

\begin{lemma}
	\label{lem_B1}
	Let $Y_{\lambda}:=\frac{D_{\lambda}}{\lambda}$, where $D_\lambda$ is the degree of a randomly chosen node. Suppose $\lim_{\lambda\to\infty}\frac{\nu(\lambda)}{\lambda}=1$. Then
\(
	\lim_{\lambda\to\infty}\mathbb{E}\bigl[|Y_\lambda-1|\bigr]=0
\).
\end{lemma}

\begin{proof}
Since $\E[D_\lambda]=\lambda$ and $\mu_2(\lambda)=\E[D_\lambda(D_\lambda-1)]$, we have
\(\E[D_\lambda^2]=\mu_2(\lambda)+\lambda\). Hence,
\[
	\Var(D_\lambda)=\E[D_\lambda^2]-\E[D_\lambda]^2
	=\mu_2(\lambda)+\lambda-\lambda^2
	=\lambda^2\Bigl(\frac{\nu(\lambda)}{\lambda}+\frac{1}{\lambda}-1\Bigr).
\]
Therefore
\[
	\E[(Y_\lambda-1)^2]
	=\E\Bigl[\Bigl(\frac{D_\lambda-\lambda}{\lambda}\Bigr)^2\Bigr]
	=\frac{\Var(D_\lambda)}{\lambda^2}
	=\frac{\nu(\lambda)}{\lambda}+\frac{1}{\lambda}-1.
\]
	
Since $\lim_{\lambda\to\infty}\frac{\nu(\lambda)}{\lambda}=1$, it follows that \(\lim_{\lambda\to\infty}\E[(Y_\lambda-1)^2]=0\). Finally, by the Cauchy--Schwarz inequality, \(\E[|Y_\lambda-1|]\le \sqrt{\E[(Y_\lambda-1)^2]}\), which implies $\E[|Y_\lambda-1|]\to0$ as $\lambda\to\infty$.
\end{proof}

\begin{lemma}
	\label{lem:uniform_pgf}
For any \(T>0\), as $\lambda \to \infty$,
%\begin{equation}
%	\label{uniform1}
%	\lim_{\lambda\to\infty}
%	\sup_{0\le t\le T} 	\left|\Psi\left(e^{-\frac{x_\lambda(t)}{\lambda}};\lambda\right)-e^{-x_\lambda(t)}\right|=0,
%\end{equation}
%and
\begin{equation}
	\label{uniform2}
\sup_{0\le t\le T} 	\left|\Psi\Big(e^{-\frac{x_\lambda(t)}{\lambda}};\lambda\Big)-e^{-x_\lambda(t)}\right| \longrightarrow  0,
\qquad \sup_{0\le t\le T} \bigg|		e^{\frac{x_\lambda(t)}{\lambda}}\frac{\Psi'\bigl(e^{-\frac{x_\lambda(t)}{\lambda}};\lambda\bigr)}{\lambda} - e^{-x_\lambda(t)} \bigg| \longrightarrow 0.
\end{equation}
\end{lemma}
\begin{proof}
Fix \(T>0\). Since~$x_\lambda(0)=0$ and \(\frac{dx _\lambda}{dt}\le q\), see \eqref{eq:x_lambda_ODE}, it follows that
\begin{equation}
	\label{x_lambda_bounds_x_infty_bounds}
	0\le x_\lambda(t)\le qT,
	\qquad 0\leq t\leq T.
\end{equation}
Using  
\(
   \Psi\bigl(e^{-\frac{x_{\lambda}(t)}{\lambda}};\lambda\bigr)=\sum_{d=0}^{\infty}\rho_{d}(\lambda)e^{-x_{\lambda}(t)\frac{d}{\lambda}}=\mathbb{E}\bigl[e^{-x_{\lambda}(t)Y_{\lambda}}\bigr],
\)
we obtain
\[
   \Big| \Psi\bigl(e^{-\frac{x_{\lambda}(t)}{\lambda}};\lambda\bigr)-e^{-x_{\lambda}(t)} \Big|=\Big|\mathbb{E}\Big[e^{-x_{\lambda}(t)Y_{\lambda}}-e^{-x_{\lambda}(t)}\Big]\Big| \leq \mathbb{E}\Big[ \Big|e^{-x_{\lambda}(t)Y_{\lambda}}-e^{-x_{\lambda}(t)}\Big| \Big].
\]
Since $|e^{-z_{1}}-e^{-z_{2}}|\leq|z_{1}-z_{2}|$ for all $z_1,z_2\geq 0$, 
\[
	\Big|\Psi\bigl(e^{-\frac{x_{\lambda}(t)}{\lambda}};\lambda\bigr)-e^{-x_{\lambda}(t)}\Big|\leq x_{\lambda}(t)\,\mathbb{E}\Big[\big|Y_{\lambda}-1\Big]\leq qT\,\mathbb{E}\Big[\big|Y_{\lambda}-1\Big],\qquad 0\leq t\leq T.
\]
Therefore, 	$\sup_{0\le t\le T} \big|\Psi\big(e^{-\frac{x_\lambda(t)}{\lambda}};\lambda\big)-e^{-x_\lambda(t)}\big| \longrightarrow  0$  as $\lambda \to \infty$ by Lemma~\ref{lem_B1}.
	
To prove the second limit, we first note that
\begin{equation}
	\label{eq911}
\begin{aligned}
	e^{\frac{x_\lambda(t)}{\lambda}}\frac{\Psi'\bigl(e^{-\frac{x_\lambda(t)}{\lambda}};\lambda\bigr)}{\lambda}&=e^{\frac{x_\lambda(t)}{\lambda}}\sum_{d=1}^{\infty}\rho_{d}(\lambda)\frac{d}{\lambda}e^{-x_\lambda(t)\frac{d-1}{\lambda}}=e^{2\frac{x_\lambda(t)}{\lambda}}\sum_{d=1}^{\infty}\rho_{d}(\lambda)\frac{d}{\lambda}e^{-x_\lambda(t)\frac{d}{\lambda}}\\&=e^{2\frac{x_\lambda(t)}{\lambda}}\,\mathbb{E}\Bigl[Y_{\lambda}e^{-x_\lambda(t)\, Y_{\lambda}}\Bigr].
\end{aligned}
\end{equation}
Define~$g(t,y):=ye^{-x_\lambda(t) \,y}$. Then \(g(t,1)=e^{-x_\lambda(t)}\), and 
\(
	\frac{\partial g}{\partial y}(t,y)=e^{-x_\lambda(t)\,y}\bigl(1-x_\lambda(t)\,y\bigr).
\)
Since \(e^{-z}|1-z|\le1\) for all \(z\ge0\), it follows that
\[
   \Big|\frac{\partial g}{\partial y}(t,y)\Big| \le 1 \qquad 0\leq t\leq T, \quad  y\ge0,
\]
and so, by the mean value theorem,
\[
\big|y e^{-x_\lambda(t)y}-e^{-x_\lambda(t)}\big|
=\big|g(t,y)-g(t,1)\big|
\le |y-1|\sup_{\min\{y,1\}\le z\le\max\{y,1\}}\Big|\frac{\partial g}{\partial y}(t,z)\Big|
\le |y-1|,
\qquad 0\le t\le T,\quad y\ge0,
\]
Taking expectations and then the supremum over \(0\leq t\leq T\), we obtain
\begin{equation}
	\label{eq914}
	\sup_{0\le t\le T} \mathbb{E} \left[
		\left|
		Y_\lambda e^{-x_\lambda(t)\,Y_\lambda} -e^{-x_\lambda(t)}
		\right| \right]
		\le 
		\mathbb{E}|Y_\lambda-1|.
\end{equation}
Since \(\mathbb{E}[Y_\lambda]=1\) and $0\le Y_\lambda e^{-x_\lambda(t)Y_\lambda} \le Y_\lambda$ for~$0\le t\le T$, it follows that
\begin{equation}
		\label{eq915}
		0\le \E\Bigl[Y_\lambda e^{-x_\lambda(t)Y_\lambda}\Bigr]\le 1,\qquad 0\leq t\leq T.
\end{equation}
By~\eqref{x_lambda_bounds_x_infty_bounds}, \eqref{eq911}, \eqref{eq914}, and \eqref{eq915},
\[
\begin{aligned}
	\sup_{0\le t\le T}&
	\Bigg|
	e^{\frac{x_\lambda(t)}{\lambda}}
	\frac{\Psi'\bigl(e^{-\frac{x_\lambda(t)}{\lambda}};\lambda\bigr)}{\lambda} -e^{-x_\lambda(t)} \Bigg|	=  \sup_{0\le t\le T} \Bigg| e^{2\frac{x_\lambda(t)}{\lambda}} \mathbb{E}\Bigl[Y_\lambda e^{-x_\lambda(t)Y_\lambda}\Bigr] - e^{-x_\lambda(t)} \Bigg| \\
		&\quad =\sup_{0\le t\le T}
		\Bigg|
		\Bigl(e^{2\frac{x_\lambda(t)}{\lambda}}-1\Bigr)
		\mathbb{E}\Bigl[Y_\lambda e^{-x_\lambda(t)Y_\lambda}\Bigr]+\mathbb{E}\Bigl[Y_\lambda e^{-x_\lambda(t)Y_\lambda}\Bigr]
		-e^{-x_\lambda(t)}
		\Bigg| \\
		&\quad \le
		\sup_{0\le t\le T}
		\left|e^{2\frac{x_\lambda(t)}{\lambda}}-1\right|
		\sup_{0\le t\le T}
		\mathbb{E} \Big[Y_\lambda e^{-x_\lambda(t)Y_\lambda}\Big]
		+
		\sup_{0\le t\le T}
		\Big|
		\mathbb{E} \Big[Y_\lambda e^{-x_\lambda(t)Y_\lambda}\Big]
		-e^{-x_\lambda(t)}
		\Big| \\
		&\quad\le
		\sup_{0\le t\le T}
		\left|e^{2\frac{x_\lambda(t)}{\lambda}}-1\right|
		+
		\sup_{0\le t\le T}
		\mathbb{E}\!\left[ \left| Y_\lambda e^{-x_\lambda(t)Y_\lambda}
		-e^{-x_\lambda(t)}\right| \right]
		 \\
		&\quad\le
		e^{\frac{2qT}{\lambda}}-1+\mathbb{E}|Y_\lambda-1|.
	\end{aligned}
	\]
	Taking the limit~$\lambda\to\infty$ and using~$\lim_{\lambda\to\infty}e^{\frac{2qT}{\lambda}}=1$ and Lemma~\ref{lem_B1}, we obtain \eqref{uniform2}.
\end{proof}

\begin{lemma}
	\label{lem:xlambda_to_xinfty}
Let \(x_\infty\) be the solution of~\eqref{x_infty_ODE}. Then
$   \lim_{\lambda\to\infty} \sup_{0\le t\le T}|x_\lambda(t)-x_\infty(t)|=0$ for every \(T>0\).
\end{lemma}
\begin{proof}
Fix~~$T>0$. Since~$x_\infty(0)=0$ and \(0\leq\frac{dx _\infty}{dt}\le q\), see \eqref{x_infty_ODE}, it follows that
\begin{equation}
	\label{x_infty_bounds}
	0\le x_\infty(t)\le qT, \qquad 0\leq t\leq T.
	\end{equation}
Subtracting~\eqref{eq:x_lambda_ODE} from~\eqref{x_infty_ODE} and using~\(0\le \Siso(t)\le1\), we obtain
\[
\begin{aligned}
	|x_\lambda(t)-x_\infty(t)|
	&\le
	q\int_0^t
	\Big|
	e^{\frac{x_{\lambda}(s)}{\lambda}}
	\frac{\Psi'\bigl(e^{-\frac{x_{\lambda}(s)}{\lambda}};\lambda\bigr)}{\lambda}-e^{-x_\lambda(s)}+e^{-x_\lambda(s)}
	-e^{-x_\infty(s)}
	\Big|\,ds \\
	&\le
	q\int_0^t
	\Big|
	e^{\frac{x_{\lambda}(s)}{\lambda}}
	\frac{\Psi'\bigl(e^{-\frac{x_{\lambda}(s)}{\lambda}};\lambda\bigr)}{\lambda}
	-e^{-x_\lambda(s)}
	\Big|\,ds
	+q\int_0^t
	\Big|e^{-x_\lambda(s)}-e^{-x_\infty(s)}\Big|\,ds.
\end{aligned}
\]
Since~$x_\lambda(s)\geq0$ and~$x_\infty(s)\geq0$, the mean value theorem gives~$\big|e^{-x_\lambda(s)}-e^{-x_\infty(s)}\big|\leq |x_\lambda(s)-x_\infty(s)|$. 
%	and so
%	\[
%	|x_\lambda(t)-x_\infty(t)|
%	\le
%	q\int_0^t
%	\Big|
%	e^{\frac{x_{\lambda}(s)}{\lambda}}
%	\frac{\Psi'\bigl(e^{-\frac{x_{\lambda}(s)}{\lambda}};\lambda\bigr)}{\lambda}
%	-e^{-x_\lambda(s)}
%	\Big|\,ds
%	+q\int_0^t
%	|x_\lambda(s)-x_\infty(s)|\,ds.
%	\]
	Since \(0\le x_\lambda(s)\le qT\) for \(0\le s\le t\le  T\), it follows that for any $0\leq s\leq t\leq T$,
	\[
	\Big|
	e^{\frac{x_{\lambda}(s)}{\lambda}}
	\frac{\Psi'\bigl(e^{-\frac{x_{\lambda}(s)}{\lambda}};\lambda\bigr)}{\lambda}
	-e^{-x_\lambda(s)}
	\Big|
	\le
	\delta_{\lambda,T},\qquad 
	\delta_{\lambda,T}
	:=
	\sup_{0\le s\le T}
	\Big|
	e^{\frac{x_\lambda(s)}{\lambda}}
	\frac{\Psi'\bigl(e^{-\frac{x_\lambda(s)}{\lambda}};\lambda\bigr)}{\lambda}
	-e^{-x_\lambda(s)}
	\Big|.
	\]
	Therefore,
\begin{equation}
	\label{eq913}
	|x_\lambda(t)-x_\infty(t)| \le qT\,\delta_{\lambda,T} + q\int_0^t|x_\lambda(s)-x_\infty(s)|\,ds, \qquad 0\le t\le T.
	\end{equation}
Define~$u(s):=|x_\lambda(s)-x_\infty(s)|$ and~$U(t):=\int_{0}^{t}u(s)ds$. Then~\eqref{eq913} becomes
\[
	\frac{dU}{dt}-q\,U(t)\leq qT \, \delta_{\lambda,T},\qquad U(0)=0.
\]
Multiplying by the integrating factor~$e^{-qt}$ gives \(\frac{d}{dt} \bigl(e^{-qt}U(t)\bigr)\leq qT \delta_{\lambda,T}e^{-qt}\). Therefore,
	\[
	e^{-qt}U(t)=\int_{0}^{t}\frac{d\bigl(e^{-q\tau}U(\tau)\bigr)}{d\tau}d\tau\leq\int_{0}^{t}qT\delta_{\lambda,T} \, e^{-q\tau}d\tau= T\delta_{\lambda,T}(1-e^{-qt}),\qquad 0\leq t\leq T.
	\]
Hence $U(t)\leq T\delta_{\lambda,T}(e^{qt}-1)\leq T\delta_{\lambda,T}(e^{qT}-1)$. Substituting this bound into~\eqref{eq913} yields
\[
	|x_{\lambda}(t)-x_{\infty}(t)|\le qT\,\delta_{\lambda,T}+qU(t)\leq qT\,\delta_{\lambda,T}+qT\delta_{\lambda,T}\left(e^{qT}-1\right)=qT\delta_{\lambda,T}e^{qT},\qquad 0\leq t\leq T.
\]
Taking the supremum over~$0\leq t\leq T$ and using~\(\delta_{\lambda,T}\to0\) as~$\lambda\to\infty$ (see Lemma~\ref{lem:uniform_pgf}) completes the proof.
\end{proof}
\begin{lemma}
	\label{lem:fcomp_from_x}
	Let \(x_\infty\) be the solution of \eqref{x_infty_ODE}, and let
	\begin{equation}
		\label{def_f_infty}
		f(t):=1-\Siso(t)e^{-x_\infty(t)}.
	\end{equation}
	Then \(f(t)\equiv f^{\rm compart}(t)\).
\end{lemma}

\begin{proof}
Differentiating~\eqref{def_f_infty} gives
\[
   \frac{df}{dt} = -\frac{d\Siso}{dt}e^{-x_\infty} + \Siso e^{-x_\infty}\frac{dx_\infty}{dt}.
\]
Substituting $\frac{d\Siso}{dt}=-p\Siso$ and~\eqref{x_infty_ODE}, we obtain
\[
   \frac{df}{dt} = p\,\Siso e^{-x_\infty} + q\,\Siso e^{-x_\infty}	\Bigl(1-\Siso e^{-x_\infty}\Bigr).
\]
Since $\Siso e^{-x_\infty}=1-f$, it follows that~$f(t)$ satisfies~\eqref{def:f_compart}.
\end{proof}

\section{Proof of Lemma~\ref{lem:f_RN_increasing_in_lambda}}
\label{sec:Proof_decreasing_lambda}

We can rewrite~\eqref{eqs:f^CM} as
\begin{subequations}
	\label{eqs:f^RN-z(t)}
\begin{equation}
	\fRN(t;\lambda) = 1-\Siso(t)\,\Phi(z), 
	\label{eq:f^RN-z(t)}
\end{equation}
where~$\Phi(z):=\Psi\left(1-\frac{z}{\lambda};\lambda\right)$, and~$z(t;\lambda): = \lambda \bigl(1-\theta(t;\lambda)\bigr)$ is the solution to
\begin{equation}
	\frac{dz}{dt} = -q\Big(\frac{z}{\lambda}-1-\Siso(t)\,\Phi'(z)\Big), \qquad t \ge 0, \qquad  z(0)=0.
			\label{eq:z-ER}
\end{equation}
\end{subequations}

\begin{lemma}
The function  $z(t;\lambda)$~is monotonically increasing in~$\lambda$ for~$0 <t \ll 1$.
\end{lemma}
\begin{proof}
Differentiating~$\Phi(z)$,  substituting~$z=0$, and using~\eqref{eq:Psi_properties} gives $\Phi'\left(0\right)=-\frac{1}{\lambda}\Psi'\left(1;\lambda\right)=-1$. Substituting~$t=0$ in~\eqref{eq:z-ER} gives 
\begin{equation}
	\label{eq:dz_dt-t=0}
   \frac{dz}{dt}(0) = -q\Big(\frac{0}{\lambda}-1-(1-\Izero)\,\Phi'(0)\Big) =q \Izero.
\end{equation}
Hence,  $\frac{dz}{dt}(0)$ is independent of~$\lambda$. Differentiating~\eqref{eq:z-ER}, substituting~$t=0$, and noting that the only term on the right-hand side of~\eqref{eq:z-ER} that depends on~$\lambda$ is~$\frac{z}{\lambda}$, gives
\begin{equation*}
		\frac{d^2 z}{dt^2 }(0)=-\frac{q}{\lambda}\frac{dz}{dt}(0)+	\left\{ \text{terms independent of~$\lambda$}\right\} =-\frac{q^2 \Izero}{\lambda}+\left\{ \text{terms independent of~$\lambda$}\right\} .
\end{equation*}
If~$\Izero>0$, then $\frac{d^2 z}{dt^2}(0)$ is monotonically increasing in~$\lambda$,  and the desired result follows. 

If~$\Izero=0$, both~$\frac{dz}{dt}(0)$ and~$\frac{d^2 z}{dt^2}(0)$ are independent of~$\lambda$. In that case, however, $p(t)>0$, see~\eqref{eq:parameters_conditions}. In addition, differentiating~\eqref{eq:z-ER} twice and substituting~$t=0$ gives
\begin{equation*}
	\frac{d^3 z}{dt^3 }(0)=-\frac{q}{\lambda}\frac{d^2z}{dt^2}(0)+	\left\{ \text{terms independent of\,\,}\lambda\right\}.
\end{equation*}

Differentiating~\eqref{eq:z-ER} gives
\begin{equation}
	\label{eq:dz2dt2}
	\frac{d^2 z}{dt^2 }=q\Bigl(-\frac{1}{\lambda}\frac{dz}{dt}+\frac{d\Siso}{dt}\,\Phi'(z)+\Siso\,\Phi''(z)\frac{dz}{dt}\Bigr).
\end{equation}
Substituting~$t=0$ and $\Izero=0$, we have $\frac{dz}{dt}(0)=0$, $\Siso(0)=1$, see~\eqref{def:Siso}, $\frac{d\Siso}{dt}(0)=-p(0)$, and~$\Phi'(0)=-1$. Consequently, $\frac{d^2 z}{dt^2 }(0)=q\,p(0)$, and so 
%Differentiating~\eqref{eq:dz2dt2} gives
%\[
%\frac{d^3 z}{dt^3 }=q\Biggl(-\frac{1}{\lambda}\frac{d^2 z}{dt^2 }+\frac{d^2 \Siso}{dt^2 }\,\Phi'(z)+2\frac{d\Siso}{dt}\,\Phi''(z)\frac{dz}{dt}+\Siso\,\Phi'''(z)\Bigl(\frac{dz}{dt}\Bigr)^2 +\Siso\,\Phi''(z)\frac{d^2 z}{dt^2 }\Biggr).
%\]
%Substituting~$t=0$, relations~\eqref{eq912}, and~$\frac{d^2 z}{dt^2 }(0)=q\,p(0)$ we obtain
%\[
%\frac{d^3 z}{dt^3 }(0) = -\frac{q^2 p(0)}{\lambda}-q\,\frac{d^2 \Siso}{dt^2 }(0)+q^2 p(0)\Phi''(0).
%\]
%Since~$\Phi$ and~$\Siso$ are independent of~$\lambda$, we have
\begin{equation*}
	\frac{d^3 z}{dt^3 }(0)=-\frac{q^2 p(0)}{\lambda}+	\left\{ \text{terms independent of\,\,}\lambda\right\}.
\end{equation*}
Since both $\frac{dz}{dt}(0)$ and $\frac{d^2 z}{dt^2 }(0)$ are independent of $\lambda$, and $\frac{d^3 z}{dt^3 }(0)$ is monotonically increasing in $\lambda$, it follows that $z(t;\lambda)$ is monotonically increasing in $\lambda$ for $0 < t \ll 1$, as required.
\end{proof}
	
Assume by contradiction that~$z$ is not monotonically increasing in~$\lambda$ for all~$t>0$. Then there exist~$\lambda_1<\lambda_2$ and~$t_0>0$ such that $z(t_0;\lambda_1) \ge  z(t_0;\lambda_2)$.	Therefore, there exists~$0<t_1 \le t_0$ such that $z(t_1;\lambda_1)=z(t_1;\lambda_2)$ and $z(t;\lambda_1) < z(t;\lambda_2)$ for~$0<t <t_1$. Hence, $\frac{d z}{dt} (t_1;\lambda_1) \ge \frac{dz}{dt}(t_1; \lambda_2)$. Since, however, $z(t_1;\lambda_1)=z(t_1;\lambda_2)>0$,\,\footnote{We prove that $z(t_1;\lambda_1)>0$ as follows. From~\eqref{eq:z-ER}, we have $z(0)=0$, $\frac{dz}{dt}(0)=q\Izero$, and $\frac{d^2 z}{dt^2}(0)=q(1-\Izero)p(0)+q^{2}\Izero\bigl((1-\Izero)\frac{\mu_{2}}{\lambda^{2}}-\frac{1}{\lambda}\bigr)$. Consequently, either $\frac{dz}{dt}(0)>0$ or $\frac{dz}{dt}(0)=0$ and $\frac{d^2 z}{dt^2}(0)>0$, see~\eqref{eq:parameters_conditions}, implying that $z(t)>0$ for $0<t\ll 1$. Assume, by contradiction, that $z(t_1)\leq 0$. Then there exists $0<t_2 \le t_1$ such that $z(t_2)=0$ and $z(t)>0$ for $0<t<t_2$. By~\eqref{eq:z-ER}, however, $\frac{dz}{dt}(t_2) =    q\Big(1+\Siso(t_2)\,\Phi'(z(t_2))\Big)>0$. Hence, $z(t)<0$ for $0<t_2-t\ll 1$, which contradicts $z(t)>0$ for $0<t<t_2$.} 
	\begin{align*}
		\frac{dz}{dt}(t_{1};\lambda_{1})&=-q\left(\frac{z(t_{1};\lambda_{1})}{\lambda_{1}}-1-\Siso(t_1 )\,\Phi'(z(t_1 ;\lambda_1 ))\right)\\&<-q\left(\frac{z(t_1 ;\lambda_2 )}{\lambda_2 }-1-\Siso(t_1 )\,\Phi'(z(t_1 ;\lambda_2 ))\right)=\frac{dz}{dt}(t_1 ;\lambda_2 ),
	\end{align*} 
	which is a contradiction. Therefore, we conclude that
	$z$ is monotonically increasing in~$\lambda$ for all times. 
	Since~$\Phi(z)$ is monotonically decreasing, then~$\fRN(t;\lambda)$ is monotonically increasing in~$\lambda$, see~\eqref{eq:f^RN-z(t)}.

	%%%---------------------------------------------------------------------------------------------------
\section{Proof of Lemma~\ref{lem:non_monotone}}
\label{non_monotone_family}
	
Denote $f(t;\lambda):=f^{\text{isolated/regular}}(t;p,q,\lambda,\Izero=0)$. Substituting $\Psi(\theta) = 1-\frac{1}{\lambda}+\frac{1}{\lambda}\theta^{\lambda^{2}}$, see~\eqref{eq:rho_d_decreasing}, into Thm~\ref{thm:f^CM} yields 
\begin{subequations}
\begin{equation}
	\label{eqs1}
	f(t;\lambda)=1-e^{-pt}\Bigl(1-\frac{1}{\lambda}+\frac{1}{\lambda}\theta^{\lambda^{2}}(t)\Bigr),
\end{equation}
where $\theta(t)$ is the solution of
\begin{equation}
	\label{eqs2}
	\frac{d\theta}{dt}=\frac{q}{\lambda}\,\Bigl(-\theta+e^{-pt}\theta^{\lambda^{2}-1}\Bigr),\qquad\theta(t=0)=1.
\end{equation}
\end{subequations}
Evaluating~\eqref{eqs2} at $t=0$ gives
\begin{subequations}
	\label{theta_derivatives_at_zero}
	\begin{equation}
		\label{eqs103}
		\frac{d\theta}{dt}(0)=0.
	\end{equation}
Differentiating \eqref{eqs2} yields
\begin{equation}
		\label{eqs104}
		\frac{d^{2}\theta}{dt^{2}}=\frac{q}{\lambda}\Bigl(-\frac{d\theta}{dt}-pe^{-pt}\theta^{\lambda^{2}-1}+(\lambda^{2}-1)e^{-pt}\theta^{\lambda^{2}-2}\frac{d\theta}{dt}\Bigr).
\end{equation}
Substituting $t=0$ and using~\eqref{eqs103} gives
\begin{equation}
	\frac{d^{2}\theta}{dt^{2}}(0)=-\frac{qp}{\lambda}.
\end{equation}
Differentiating \eqref{eqs104} and evaluating at $t=0$ yields
\begin{equation}
	\frac{d^{3}\theta}{dt^{3}}(0)=\frac{qp^{2}}{\lambda}-q^{2}p+\frac{2q^{2}p}{\lambda^{2}}.
\end{equation} 
\end{subequations}
Next, differentiating~ $f(t)$ repeatedly gives, see \eqref{eqs1},
\[
\begin{aligned}
	\frac{df}{dt} & =pe^{-pt}\Bigl(1-\frac{1}{\lambda}+\frac{1}{\lambda}\theta^{\lambda^{2}}\Bigr)-\lambda e^{-pt}\theta^{\lambda^{2}-1}\frac{d\theta}{dt},\\
	\frac{d^{2}f}{dt^{2}} & =-p^{2}e^{-pt}\Bigl(1-\frac{1}{\lambda}+\frac{1}{\lambda}\theta^{\lambda^{2}}\Bigr)+2\lambda pe^{-pt}\theta^{\lambda^{2}-1}\frac{d\theta}{dt} -\lambda e^{-pt}\Bigl((\lambda^{2}-1)\theta^{\lambda^{2}-2}(\frac{d\theta}{dt})^{2}+\theta^{\lambda^{2}-1}\frac{d^{2}\theta}{dt^{2}}\Bigr),\\
	\frac{d^{3}f}{dt^{3}} & =p^{3}e^{-pt}\Bigl(1-\frac{1}{\lambda}+\frac{1}{\lambda}\theta^{\lambda^{2}}\Bigr)-3 \lambda p^{2}e^{-pt}\,\theta^{\lambda^{2}-1}\frac{d\theta}{dt} +3\lambda pe^{-pt}\Bigl((\lambda^{2}-1)\theta^{\lambda^{2}-2}(\frac{d\theta}{dt})^{2}+\theta^{\lambda^{2}-1}\frac{d^{2}\theta}{dt^{2}}\Bigr)\\
	& \qquad    -\lambda e^{-pt}\Bigl((\lambda^{2}-1)(\lambda^{2}-2)\theta^{\lambda^{2}-3}(\frac{d\theta}{dt})^{3}+3(\lambda^{2}-1)\theta^{\lambda^{2}-2}\frac{d\theta}{dt}\frac{d^{2}\theta}{dt^{2}}+\theta^{\lambda^{2}-1}\frac{d^{3}\theta}{dt^{3}}\Bigr).
\end{aligned}
\]
Evaluating at $t=0$ and using~\eqref{theta_derivatives_at_zero} yields
\begin{equation}
	\label{f_derivatives_at_zero}
	\frac{df}{dt}(0)=p,\qquad\frac{d^{2}f}{dt^{2}}(0)=p(q-p),\qquad\frac{d^{3}f}{dt^{3}}(0)=p^{3}-4qp^{2}+q^{2}p\Bigl(\lambda-\frac{2}{\lambda}\Bigr).
\end{equation}
Since $\frac{df}{dt}(0)$ and $\frac{d^{2}f}{dt^{2}}(0)$ are independent of $\lambda$, while $\frac{d^{3}f}{dt^{3}}(0)$ is monotonically increasing with~$\lambda$, it follows that {\em $f(t;\lambda)$ is increasing in~$\lambda$ for sufficiently small $t>0$}.

Next, we prove that for any $0<\lambda_{1}<\lambda_{2}$ there exists $T>0$ such that
\begin{equation}
	\label{f_decreasing_lambda}
	f(t;\lambda_{2})<f(t;\lambda_{1}), \qquad t\ge T.
\end{equation}
Let $T_0:=\frac{\ln(2)}{p}$. Then $e^{-pt}\le \frac12$ for all $t\ge T_0$. Since $0<\theta\le1$, see~\eqref{theta_boundaries}, equation~\eqref{eqs2} implies
\[
\frac{d\theta}{dt}
=\frac{q}{\lambda}\Bigl(-\theta+e^{-pt}\theta^{\lambda^{2}-1}\Bigr)
=\frac{q}{\lambda}\theta\Bigl(-1+e^{-pt}\theta^{\lambda^{2}-2}\Bigr)
\le -\frac{q}{2\lambda}\theta,
\qquad t\ge T_0.
\]
Multiplying by the integrating factor $e^{\frac{q t}{2\lambda}}$ gives
\(\frac{d}{dt}\bigl(e^{\frac{q t}{2\lambda}}\theta(t;\lambda)\bigr)\le 0\) for $t \ge T_0$. Integrating from $T_0$ to $t$ and multiplying by~$e^{-\frac{q t}{2\lambda}}$ yields
%\[
%e^{\frac{q t}{2\lambda}}\theta(t;\lambda)-e^{\frac{q T_0}{2\lambda}}\theta(T_0;\lambda)\le0,
%\qquad t\ge T_0,
%\]
%and therefore
$\theta(t;\lambda)\le e^{-\frac{q}{2\lambda}(t-T_0)}\theta(T_0;\lambda)$ for $t\ge T_0$. In particular, \(\lim_{t\to\infty}\theta(t;\lambda_1)=0\). Hence we can choose $T\ge T_0$ sufficiently large that
\[
\frac{\theta^{\lambda_1^2}(t;\lambda_1)}{\lambda_1}<\delta,
\qquad 
\delta:=\frac{1}{\lambda_1}-\frac{1}{\lambda_2},
\qquad t\ge T.
\]
Using~\eqref{eqs1}, we obtain
\[
e^{pt}\bigl(f(t;\lambda_2)-f(t;\lambda_1)\bigr)
=-\delta+\frac{1}{\lambda_1}\theta^{\lambda_1^2}(t;\lambda_1)
-\frac{1}{\lambda_2}\theta^{\lambda_2^2}(t;\lambda_2)
<-\delta+\frac{1}{\lambda_1}\theta^{\lambda_1^2}(t;\lambda_1)<0,
\qquad t\ge T.
\]
This proves~\eqref{f_decreasing_lambda}.

\section{Proofs of Lemmas~\ref{lem:theta_SI_infty}--\ref{lem65}}
\label{app:proof-SI}

The following auxiliary lemma will be used in the proof of Lemmas \ref{lem:theta_SI_infty}, \ref{lem:theta_SI2}, and \ref{lem_final_SI}.
\begin{lemma}
		\label{lem:h_properties}
Fix~$0<a<1$ and~$\lambda>0$. Let~$\Psi$ be defined in~\eqref{eq:Psi_definition}, and let  \begin{equation}
	\label{h_function_definition}
	h(\theta):=-\theta+a\frac{\Psi'(\theta)}{\lambda}, \qquad 0\leq\theta\leq 1.
\end{equation}
Then the following hold:
\begin{enumerate}
\item~$h''(\theta) \ge 0$ for all $\theta\in[0,1]$.

\item~$h(0)\ge 0$ and~$h(1)=a-1<0$.

\item The function $h$ has a unique root~$\theta_0\in[0,1]$, moreover $\theta_0<1$ and $h'(\theta_0) = -1+a\frac{\Psi''(\theta_0)}{\lambda} < 0$.
\end{enumerate}
\end{lemma}
\begin{proof}
Since~$\rho_d\ge0$ for all $d\ge 0$,
\[
	\Psi'''(\theta)=\sum_{d=3}^{\infty} d(d-1)(d-2)\rho_d\,\theta^{d-3}\ge0,\qquad 0\leq \theta \le1.
\]
Hence
$h''(\theta)=a\frac{\Psi'''(\theta)}{\lambda}\ge 0$ for $0\le \theta<1$. Substituting~$\theta=0$ and~$\theta=1$ in~\eqref{h_function_definition} yields
\[
	h(0)=a\frac{\Psi'(0)}{\lambda}=a\frac{\rho_1}{\lambda}\ge0,
\qquad
	h(1)=-1+a\frac{\Psi'(1)}{\lambda}=a-1<0.
	\]

Since $h''\ge0$ on $[0,1]$, the function $h$ is convex. Together with $h(0)\ge0$ and $h(1)<0$, this implies that $h$ has a unique root $\theta_0\in[0,1)$. Differentiating~\eqref{h_function_definition} gives $h'(\theta_0)=-1+a\frac{\Psi''(\theta_0)}{\lambda}$. Evaluating at the root $\theta_0$ yields $h'(\theta_0)=-1+a\frac{\Psi''(\theta_0)}{\lambda}$. Since $h(\theta_0)=0$, $h(1)<0$, and $h''\ge 0$ on $[0, 1]$, it follows that the function must be decreasing at the root; hence $h'(\theta_0)<0$.
\end{proof}

\begin{proof}[\bf Proof of Lemma~{\rm \bf \ref{lem:theta_SI_infty}}]
Equation~\eqref{eq:y-CM_SI} for $\theta_{\rm SI}(t)$ can be rewritten as
\begin{equation}
	\label{q2}
	\frac{d\theta}{dt}=\frac{q}{\lambda}h(\theta),\qquad h(\theta):=-\theta+(1-\Izero)\frac{\Psi'(\theta)}{\lambda},\qquad\theta(0)=1.
\end{equation}
By Lemma~\ref{lem:h_properties}, the function~$h(\theta)$ has a unique root~$\theta_{\rm SI}^{\rm final}$ in~$[0,1)$. Moreover~$\frac{d\theta_{\rm SI}}{dt}(t=0)=\frac{q}{\lambda}h(\theta=1)=-\frac{q}{\lambda}\Izero<0$. Hence $\theta_{\rm SI}(t)$ initially decreases. A standard phase-line analysis for~\eqref{q2} then shows that 
\begin{equation}
	  \label{eq:dtheta_SI_dt<0}
\frac{d\theta_{\rm SI}}{dt}<0, \quad t>0,	
\end{equation}
and that $\lim_{t\to\infty}\theta_{\rm SI}=\theta_{\rm SI}^{\rm final}$. Since $h(\theta_{\rm SI}^{\rm final})=0$, equation \eqref{eq208} follows, see~\eqref{h_function_definition}. Taking the limit $t\to\infty$ in~$\fRN_{\rm SI}=1-(1-\Izero)\Psi(\theta)$ and using~\eqref{eq:f_SI_infty-def} yields~\eqref{eq:f_SI_infty}.
\end{proof}

\begin{comment}
\begin{proof}[\bf Proof of Lemma~{\rm \bf \ref{lem:theta_SI_positive}}]
	Differentiating \eqref{eq9_SI} yields
	\[
	\frac{df_{\rm SI}^{\Ginfty}}{dt} = -(1-\Izero)\Psi'(\theta)\frac{d\theta}{dt},\qquad f_{\rm SI}^{\Ginfty}(0) = \Izero.
	\]
	By~\eqref{eq:dtheta_SI_dt<0}, we have $\frac{d\theta}{dt}<0$ for all $t>0$. Moreover, $\Psi'(\theta) \equiv 0$ if $\rho_0=1$, while $\Psi'(\theta) > 0$  if $\rho_0<1$. Hence, when $\rho_0<1$, $\frac{df_{\rm SI}^{\Ginfty}}{dt}>0$ for all $t>0$, and therefore $\Izero < f_{\rm SI}^{\rm final}(\Izero)\leq 1$. When $\rho_0=1$, the network consists only of isolated nodes, and thus $f_{\rm SI}^{\rm final}(\Izero)=\Izero$. 
\end{proof}	
\end{comment}

\begin{proof}[\bf Proof of Lemma~{\rm \bf \ref{lem:theta_SI_positive}}]
	Let $0<\Izero<1$.
	Since $0\leq\Psi(\theta)\leq1$ for any $\theta\in[0,1]$, we have
	\[
	0<\Izero\leq 1-(1-\Izero)\Psi(\theta_{\rm SI}^{\rm final})\leq1.
	\]
	Substituting \eqref{eq:f_SI_infty} gives $0<\Izero\leq f_{\rm SI}^{\rm final}(\Izero)\leq 1$.

	Suppose $\rho_0=1$. Then the network consists only
	of isolated nodes, so no additional infections occur. Hence,
	$f_{\rm SI}^{\rm final}(\Izero)=\Izero$.
	
	Suppose $f_{\rm SI}^{\rm final}(\Izero)=\Izero$.
	Assume towards a contradiction that $\rho_0<1$.
	Since $\theta_{\rm SI}(t)>0$ for any $t>0$, we have
	$\Psi'(\theta_{\rm SI}(t))>0$. Differentiating \eqref{eq9_SI}
	and using \eqref{eq:dtheta_SI_dt<0}  yields
	\[
	\frac{df_{\rm SI}^{\Ginfty}}{dt}
	=-(1-\Izero)\Psi'\bigl(\theta_{\rm SI}\bigr)\frac{d\theta_{\rm SI}}{dt}>0,
	\qquad t>0.
	\]
	Since $f_{\rm SI}^{\Ginfty}(0)=\Izero$, it follows that
	$f_{\rm SI}^{\rm final}(\Izero)>\Izero$, a contradiction.
	Therefore, $\rho_0=1$.
\end{proof}

\begin{proof}[\bf Proof of Lemma~{\rm \bf \ref{lem:theta_SI2}}]
By~\eqref{eq:f_SI_infty}, $f_{\rm SI}^{\rm final}(\Izero)=1-(1-\Izero)\Psi(\theta_{\rm SI}^{\rm final})$. Hence, $f_{\rm SI}^{\rm final}(\Izero)=1$ for $0<\Izero<1$ if and only if $\Psi(\theta_{\rm SI}^{\rm final})=0$. Since 
$\Psi(\theta_{\rm SI}^{\rm final})=\rho_0+ \sum_{d=1}^\infty \rho_d (\theta_{\rm SI}^{\rm final})^d$, this holds if and only if $\rho_0=0$ and 
$\theta_{\rm SI}^{\rm final}=0$. By~\eqref{eq208}, $\theta_{\rm SI}^{\rm final}=0$ if and only if $\Psi'(0)=0$. Since $\Psi'(0)=\rho_1$, the result follows. 
\end{proof}

\begin{proof}[\bf Proof of Lemma~{\rm \bf \ref{lem:three}}]
Differentiating~\eqref{eqs:f_SI_infty} with respect to~$\Izero$ yields
\begin{equation}
	\label{eq:df_dI0}
	\frac{d f_{\rm SI}^{\rm final}}{d \Izero} = \Psi(\theta_{\rm SI}^{\rm final}) - (1-\Izero)\Psi'(\theta_{\rm SI}^{\rm final})\frac{d \theta_{\rm SI}^{\rm final}}{d \Izero},
\end{equation}
and
\begin{equation*}
	\frac{d \theta_{\rm SI}^{\rm final}}{d \Izero} = -\frac{\Psi'(\theta_{\rm SI}^{\rm final})}{\lambda} + \frac{(1-\Izero)}{\lambda}\Psi''(\theta_{\rm SI}^{\rm final})\frac{d \theta_{\rm SI}^{\rm final}}{d \Izero}.
\end{equation*}
Solving for~$\frac{d \theta_{\rm SI}^{\rm final}}{d \Izero}$ yields
$\frac{d \theta_{\rm SI}^{\rm final}}{d \Izero} = - \frac{\Psi'(\theta_{\rm SI}^{\rm final})}{\lambda \bigl(1 - (1-\Izero)\frac{\Psi''(\theta_{\rm SI}^{\rm final})}{\lambda}\bigr)}$. Substituting this expression into~\eqref{eq:df_dI0} gives
\begin{equation}
	\label{eq:df_dI02}
	\frac{df_{\rm SI}^{\rm final}}{d\Izero}=\Psi(\theta_{\rm SI}^{\rm final})+\frac{1}{\lambda}\frac{1-\Izero}{1-(1-\Izero)\frac{\Psi''(\theta_{\rm SI}^{\rm final})}{\lambda}}\left(\Psi'(\theta_{\rm SI}^{\rm final})\right)^2 .
\end{equation}
We claim that $1-(1-\Izero)\frac{\Psi''(\theta_{\rm SI}^{\rm final})}{\lambda}>0$. In addition, 
\begin{equation*}
	\Psi(\theta_{\rm SI}^{\rm final})+\Psi'(\theta_{\rm SI}^{\rm final})	=\sum_{d=0}^{\infty}\rho_{d}\big(\theta_{\rm SI}^{\rm final}\big)^{d}+\sum_{d=1}^{\infty}d\rho_{d}\big(\theta_{\rm SI}^{\rm final}\big)^{d-1}\geq\rho_{0}+\rho_1>0.
\end{equation*}
Therefore, it follows from~\eqref{eq:df_dI02} that $\frac{df_{\rm SI}^{\rm final}}{d\Izero}>0$, as claimed.

To prove the claim, let~$\phi(\theta) := (1-\Izero)\frac{\Psi'(\theta)}{\lambda}-\theta$. By Lemma~\ref{lem:theta_SI_infty}, $0\leq \theta_{\rm SI}^{\rm final}<1$, and by~\eqref{eq208},
\[
\phi(\theta_{\rm SI}^{\rm final})=0,\qquad 	\phi(1)=(1-\Izero)\frac{\Psi'(1)}{\lambda}-1=(1-\Izero)-1=-\Izero<0.
\]
Assume by contradiction that $\phi'(\theta_{\rm SI}^{\rm final})\ge0$. 	Since $\phi(\theta_{\rm SI}^{\rm final})=0$ and~$\phi''(\theta)\geq0$ on~$[0,1]$, it follows that $\phi(\theta)\ge 0$ for $\theta > \theta_{\rm SI}^{\rm final}$, contradicting~$\phi(1)<0$. Therefore, 
$ 1-(1-\Izero)\frac{\Psi''(\theta_{\rm SI}^{\rm final})}{\lambda} = -\phi'(\theta_{\rm SI}^{\rm final}) > 0$, as claimed.
\end{proof}	
	
\begin{proof}[\bf Proof of Lemma~{\rm \bf \ref{lem_final_SI}}]
Let 
\(
   x_\star:=\min \big\{x\in[0,1] \mid x=\frac{\Psi'(x)}{\lambda}\big\}.
\)	
We claim that
\begin{equation}
	\label{eq601}
	\lim_{\Izero\to0}\theta_{\rm SI}^{\rm final}(\Izero)= x_{\star}.
\end{equation}
	Therefore, by~\eqref{eq:GC-ER} and~\eqref{eq:f_SI_infty},
\begin{equation}
	\label{eq603}
	\lim_{\Izero\to 0} f_{\rm SI}^{\rm final}(\Izero)
	= \lim_{\Izero\to 0} \big(1-(1-\Izero)\,\Psi(\theta_{\rm SI}^{\rm final}(\Izero)) \big)
	= 1-\Psi(x_{\star}) = X,
\end{equation}
which proves the lemma. 

To establish the claim, define $h(\theta;\Izero):=-\theta+(1-\Izero)\,\frac{\Psi'(\theta)}{\lambda}$. Then 
	\begin{equation}
		\label{eq600}
		h(0;\Izero) = (1-\Izero)\,\frac{\rho_1}{\lambda}, \qquad h(1;\Izero)=-\Izero.
	\end{equation}
\begin{itemize}
\item 	Assume that $\rho_1=0$. Then~$h(0;\Izero)=0$ for any $0<\Izero<1$, see~\eqref{eq600}. Since $\theta_{\rm SI}^{\rm final}(\Izero)$ is the unique solution of~$h(\theta;\Izero)=0$ in~$[0,1)$ by Lemma~\ref{lem:theta_SI_infty}, it follows that $\theta_{\rm SI}^{\rm final}(\Izero)=0$. Therefore, $\lim_{\Izero\to 0} \theta_{\rm SI}^{\rm final}(\Izero) = x_\star$,  which establishes~\eqref{eq601}.

\item Assume that $\rho_1>0$. Then $h(0;\Izero)=(1-\Izero)\frac{\rho_1}{\lambda}>0$, see~\eqref{eq600}. Since $x_{\star}=\frac{\Psi'(x_{\star})}{\lambda}$, we have \[
   h(x_{\star};\Izero)=-x_{\star}+(1-\Izero)\,\frac{\Psi'(x_{\star})}{\lambda}=-x_{\star}+(1-\Izero)x_{\star}=-\Izero x_{\star}<0.
\] 
Since $\theta_{\rm SI}^{\rm final}(\Izero)$ is the unique root of~$h(\theta;\Izero)$ in~$[0,1)$, it follows that $\theta_{\rm SI}^{\rm final}(\Izero) \in (0,x_{\star})$.
Therefore,
\begin{equation}\label{eq:upper-bound}
	\limsup_{\Izero\to0}\theta_{\rm SI}^{\rm final}(\Izero)\leq x_{\star}.
\end{equation}

On the other hand, since~$x_{\star}$ is the smallest root of~$h(\theta;0)$ in~$[0,1]$ and~$h(0;0)=\frac{\rho_1}{\lambda}>0$, we have 
\[
  h(y;0)> h(x_{\star},0)=0,\qquad 0< y<x_{\star}.
\]
Fix $0<y<x_{\star}$. Since $h(y;\Izero)$ is continuous in~$\Izero$, it follows that $h(y;\Izero)>0$ for $0<\Izero\ll1$. Therefore, the unique root~$\theta_{\rm SI}^{\rm final}(\Izero)$ must satisfy
 $\theta_{\rm SI}^{\rm final}(\Izero) >  y$ for $0<\Izero\ll1$. Consequently, $\liminf_{\Izero\to 0}\theta_{\rm SI}^{\rm final}(\Izero)\ge y$.  
Since this inequality holds for any $0<y<x_{\star}$, we obtain
\begin{equation}\label{eq:lower-bound}
	\liminf_{\Izero\to 0}\theta_{\rm SI}^{\rm final}(\Izero)\ge x_{\star} .
\end{equation}
Combining~\eqref{eq:upper-bound} and~\eqref{eq:lower-bound} yields~\eqref{eq601}. 	
\end{itemize}
\end{proof}	

The following technical lemma is used in the proof of Theorem~\ref{thm:three_scenarios}. 
\begin{lemma}
	\label{lem:rho_0+rho_1>0}
	Assume that either~${\nu}< 1$, or~${\nu}=1$ and~$\rho_0+\rho_2<1$. Then  $\rho_0+\rho_1>0$.
\end{lemma}
\begin{proof}
Suppose by contradiction that~$\rho_0+\rho_1=0$. Then
\begin{equation}
	\label{mu_2_minus_lambda}
	\mu_2-\lambda = \sum_{d=3}^{\infty} d(d-2)\rho_d \ge 0,
\end{equation}
which implies $\nu=\frac{\mu_2}{\lambda}\ge1$. Since $\nu\leq1$, it follows that $\nu=1$, and hence equality must hold in~\eqref{mu_2_minus_lambda}. Therefore, $\rho_d = 0$ for all~$d\ge3$. Together with $\rho_0=\rho_1=0$, this implies $\rho_2=1$, which contradicts the assumption that $\rho_0+\rho_2<1$.
\end{proof}

\begin{proof}[\bf Proof of Lemma~{\rm \bf\ref{lem65}}]

For any~$0<\Izero\leq1$ and~$0<\lambda<\infty$, the function~$f_{\rm SI}^{\rm final}(\lambda;\Izero)$ is strictly positive (see Lemma~\ref{lem:theta_SI_positive}). Hence~$f_{\rm SI}^{\rm final}(\lambda;\Izero)$ does not undergo a phase transition. To prove that ~$f_{\rm SI}^{\rm final}(\lambda;\Izero)$ is smooth, we rewrite equation~\eqref{eq208} as 
$h(\theta_{\rm SI}^{\rm final};a=1-\Izero)=0$, where $h$ is given in \eqref{h_function_definition}. By Taylor's theorem,
\begin{equation}
	\label{p1}
	-\Izero=h(1)=h(\theta_{\rm SI}^{\rm final})+h_{\theta}(\theta_{\rm SI}^{\rm final})(1-\theta_{\rm SI}^{\rm final})+\frac{1}{2}h_{\theta\theta}(\xi)(1-\theta_{\rm SI}^{\rm final})^2 ,\qquad \theta_{\rm SI}^{\rm final}<\xi<1.
\end{equation}
Substituting~$h(\theta_{\rm SI}^{\rm final})=0$ 
in~\eqref{p1}, and using $h_{\theta\theta}=\frac{1-\Izero}{\lambda}\sum_{d=3}^{\infty} d(d-1)(d-2)\rho_d\,\theta^{d-3}\geq 0$ for $\theta\in(0,1)$,
%F_{\theta\theta}=-\frac{1-\Izero}{\lambda}\sum_{d=3}^{\infty} %d(d-1)(d-2)\rho_d\,\theta^{d-3}\leq 0,
%\qquad \theta\in(0,1),
see~\eqref{eq:Psi_definition}, we obtain for any~$0<\Izero\leq1$,
\begin{equation}
	\label{eq_lim_0}
	%0<\Izero\leq F_{\theta}(\theta_{\rm SI}^{\rm final})(1-\theta_{\rm SI}^{\rm final}).
	-h_{\theta}(\theta_{{\rm SI}}^{{\rm final}})(1-\theta_{{\rm SI}}^{{\rm final}})\geq\Izero>0.
\end{equation}
Thus, for any~$0<\Izero\leq1$, we have%~$F_{\theta}(\theta_{\rm SI}^{\rm final})>0$.
~$h_{\theta}(\theta_{{\rm SI}}^{{\rm final}})<0$.
Therefore, by the implicit function theorem,~$\theta_{\rm SI}^{\rm final}$~depends smoothly on~$\Izero$ and~$\lambda$.
Hence, so does the expected final infection level~\(f_{\rm SI}^{\rm final}\), see~\eqref{eq:f_SI_infty}.
As~$\Izero\to0$, $\displaystyle\lim_{\Izero\to0}f_{\rm SI}^{\rm final}(\lambda;\Izero)$ is equal to the size of the giant component (see Lemma~\ref{lem_final_SI}), which undergoes  a phase transition at some~$\lambda_c>0$  if and only if~$\nu(\lambda)<1$ for~$0<\lambda<\lambda_c$ and~$\nu(\lambda)>1$ for~$\lambda>\lambda_c$ (see Section~\ref{sec:GC_review}).
\end{proof}

\section{Proof of Lemma~\ref{lem:theta_Bass}}
\label{appendix:lem:theta_Bass}

Denote
\begin{equation}
	\label{F_infty}
F(t):=e^{-P(t)}\in(0,1],\qquad 
F^{\infty}:=\lim_{t\to\infty}F(t)=e^{-\Pinfty}\in[0,1].
\end{equation}
Then~\eqref{eqs:f^RN_Bass} can be written as
\begin{subequations}
\begin{equation}
	\label{eq904}
	\fRN_{\rm Bass}(t)=1-F(t)\Psi(\theta(t)),
\end{equation}
and
\begin{equation}
	\label{eq:theta_Bass_F}
	\frac{d\theta}{dt}=\frac{q}{\lambda}h(\theta(t);t),\qquad 	h(\theta;t) := -\theta+F(t)\frac{\Psi'(\theta)}{\lambda},
	\qquad \theta(0)=1.
\end{equation}
\end{subequations}
Since $\theta(0)=1$ and
\[ 
   \frac{d\theta}{dt}\Big|_{\theta=0} = \frac{q}{\lambda}F(t)\frac{\Psi'(0)}{\lambda}\geq0, \qquad \frac{d\theta}{dt}\Big|_{\theta=1} = \frac{q}{\lambda}\Bigl(-1+F(t)\frac{\Psi'(1)}{\lambda}\Bigr) = \frac{q}{\lambda}\bigl(-1+F(t)\bigr)\leq0,
\] 
it follows that
\begin{equation}
	\label{eq:theta_in_01}
	0\le \theta(t)\le 1.
\end{equation}
Assume that $\Pinfty=\infty$. Then $F(t) = e^{-P(t)} \to 0$ as $t \to \infty$. Since $\Psi(\theta)\in[0,1]$ for~$\theta\in[0,1]$, we obtain
\[
0\le \lim_{t\to\infty}F(t)\Psi(\theta(t))\le \lim_{t\to\infty}F(t)=0.
\]
Taking the limit $t\to\infty$ in~\eqref{eq904} yields~$\lim_{t\to\infty}\fRN_{\rm Bass}(t)=1$, which proves~\eqref{eq:f_Bass_infty}.

Assume now that $0<\Pinfty<\infty$. Then $0<F^{\infty}<1$. Define
\begin{equation}
	\label{h_infty_def}
	h^{\infty}(\theta):=-\theta+F^{\infty}\frac{\Psi'(\theta)}{\lambda}.
\end{equation}
By Lemma~\ref{lem:h_properties} (with $a = F^{\infty}$), the function~$h^{\infty}$ has a unique root~$\theta^{\rm final}_{\rm Bass}$ in~$[0,1)$. Consequently, 
\begin{equation}
	\label{eq:theta_Bass_infty_reprove}
	\theta^{\rm final}_{\rm Bass}
	=F^{\infty}\frac{\Psi'(\theta^{\rm final}_{\rm Bass})}{\lambda}
	=e^{-\Pinfty}\frac{\Psi'(\theta^{\rm final}_{\rm Bass})}{\lambda},
\end{equation}
which establishes~\eqref{eq:theta_Bass_infty}. We next claim that 
\begin{equation}
	\label{theta_to_theta_infty}
	\lim_{t\to\infty}\theta(t)=\theta^{\rm final}_{\rm Bass}.
\end{equation}
Combining \eqref{F_infty}, \eqref{eq904}, and~\eqref{theta_to_theta_infty}, we obtain
\[
f^{\rm final}_{\rm Bass}=\lim_{t\to\infty}\fRN_{\rm Bass}(t)
=1-F^\infty \Psi(\theta^{\rm final}_{\rm Bass})
=1-e^{-\Pinfty}\Psi(\theta^{\rm final}_{\rm Bass}),
\]
which coincides with~\eqref{eq:f_Bass_infty_finite}. This completes the proof of Lemma~\ref{lem:theta_Bass}.

To prove the claim, note that since~$\Psi'(\theta)=\sum_{d=1}^{\infty} d\rho_d\,\theta^{d-1}$ is non-decreasing on~$[0,1]$, we have $\Psi'(\theta)\le \Psi'(1)=\lambda$ for all~$\theta\in[0,1]$. By~\eqref{F_infty},~\eqref{eq:theta_Bass_F}, and~\eqref{h_infty_def}, it follows that
\begin{equation}
	\label{eq:uniform_convergence_corrected}
	\sup_{\theta\in[0,1]}\bigl|h(\theta;t)-h^{\infty}(\theta)\bigr|
	=\sup_{\theta\in[0,1]}\Big|\bigl(F(t)-F^{\infty}\bigr)\frac{\Psi'(\theta)}{\lambda}\Big|
	\le |F(t)-F^{\infty}|\xrightarrow[t\to\infty]{}0.
\end{equation}
Thus,  $h(\theta;t) \longrightarrow h^\infty(\theta)$ as~$t\to\infty$ uniformly on~$0\leq\theta\leq1$.

Consider first the case $\theta^{\rm final}_{\rm Bass}>0$.  Fix~$0<\epsilon\ll 1$, and define
\begin{equation*}
	\label{eq:eta_def}
	\eta(\epsilon):=\min\Big\{ \big|h^{\infty}(\theta^{\rm final}_{\rm Bass}-\epsilon)\big|, \big|h^{\infty}(\theta^{\rm final}_{\rm Bass}+\epsilon)\big| \Big\}.
\end{equation*}
By Lemma~\ref{lem:h_properties}, we have $h^\infty(0)>0$, $h^\infty(1)<0$, and $h^\infty$~has a unique root $\theta^{\rm final}_{\rm Bass}\in(0,1)$, with $(h^\infty)''\ge 0$ on~$[0, 1]$. Consequently, $\eta >0$, and  
%\begin{subequations}
%	\label{h_infty_bounds}
%	\begin{equation*}
%h^{\infty}(\theta)>0,\qquad \theta\in [0,\theta^{\rm final}_{\rm Bass}-\epsilon],
%	\end{equation*}
%	and
%	\begin{equation*}
%h^{\infty}(\theta)<0,\qquad 	\theta\in[\theta^{\rm final}_{\rm Bass}+\epsilon,  1].
%	\end{equation*}
%\end{subequations}
%Define the positive constant
%\begin{equation*}
%	\label{eq:eta_def}
%	\eta:=\min\Big\{\big\vert h^{\infty}(\theta)\big\vert\,\,\big\vert\,\,\theta\in[0,\theta^{\rm final}_{\rm Bass}-\epsilon]\cup[\theta^{\rm final}_{\rm Bass}+\epsilon,1]\Big\}
%	 >0,
%\end{equation*}
%so that
\begin{equation}
	\label{h_infty_bounds2}
	\begin{cases}
		h^{\infty}(\theta)\geq\eta, & \ \text{if} \  \theta\in [0,\theta^{\rm final}_{\rm Bass}-\epsilon], \\
		h^{\infty}(\theta)\leq-\eta, & \ \text{if} \  \theta\in[\theta^{\rm final}_{\rm Bass}+\epsilon,  1].
	\end{cases}
\end{equation}
%	\begin{equation}
%		h^{\infty}(\theta)\geq\eta,\qquad \theta\in [0,\theta^{\rm final}_{\rm Bass}-\epsilon],
%	\end{equation}
%	and
%	\begin{equation}
%		h^{\infty}(\theta)\leq-\eta,\qquad 	\theta\in[\theta^{\rm final}_{\rm Bass}+\epsilon,  1].
%	\end{equation}
Moreover, by~\eqref{eq:uniform_convergence_corrected}, there exists~$T(\epsilon)$ such that
\begin{equation}
	\label{eq:uniform_close}
	\sup_{\theta\in[0,1]}\bigl|h(\theta;t)-h^{\infty}(\theta)\bigr|\le \frac{\eta}{2},
	\qquad t\ge T.
\end{equation}
Combining~\eqref{h_infty_bounds2} and~\eqref{eq:uniform_close}, we obtain that for all~$t\ge T(\epsilon)$,
\begin{equation}
\label{eq:h_sign_after_T}
	\begin{cases}
		h(\theta;t)\ge \frac{\eta}{2}>0 & \ \text{if} \  \theta\in [0,\theta^{\rm final}_{\rm Bass}-\epsilon], \\
		h(\theta;t)\le -\frac{\eta}{2}<0, & \ \text{if} \  \theta\in[\theta^{\rm final}_{\rm Bass}+\epsilon,  1].
	\end{cases}
\end{equation}
%
%
%
%		\begin{equation}
%\theta(t)\in [0,\theta^{\rm final}_{\rm Bass}-\epsilon]
%		\qquad\Longrightarrow\qquad
%		h(\theta(t);t)\ge h^{\infty}(\theta(t))-\frac{\eta}{2}
%		\ge  \eta-\frac{\eta}{2}
%		=\frac{\eta}{2}>0,
%	\end{equation}
%	and 
%	\begin{equation}
%		\quad\,\,\,
%	\theta(t)\in[\theta^{\rm final}_{\rm Bass}+\epsilon,  1]
%	\qquad\Longrightarrow\qquad
%		h(\theta(t);t)\le h^{\infty}(\theta(t))+\frac{\eta}{2}
%\le  -\eta+\frac{\eta}{2}
%= -\frac{\eta}{2}<0.
%\end{equation}
%\end{subequations}
Let~$c:=\frac{q}{\lambda}\frac{\eta(\epsilon)}{2}>0$. Then, using the differential equation $\frac{d\theta}{dt}=\frac{q}{\lambda}h(\theta;t)$ together with~\eqref{eq:h_sign_after_T}, we obtain that for all~$t\ge T$,
\begin{equation}
	\label{eq:theta_prime_uniform_bounds}
	\begin{cases}
		\frac{d\theta}{dt}\ge c>0, & \ \text{if} \  \theta\in [0,\theta^{\rm final}_{\rm Bass}-\epsilon], \\
		\frac{d\theta}{dt}\le -c<0, & \ \text{if} \  \theta\in[\theta^{\rm final}_{\rm Bass}+\epsilon,  1].
	\end{cases}
\end{equation}
%
%	
%\begin{subequations}
%	\label{eq:theta_prime_uniform_bounds}
%	\begin{equation}
%		\label{eq:theta_prime_uniform_bounds_a}
%		\,\,
%\theta(t)\in [0,\theta^{\rm final}_{\rm Bass}-\epsilon]
%\qquad\Longrightarrow\qquad
%		\frac{d\theta}{dt}\ge c>0,
%	\end{equation}
%	and
%	\begin{equation}
%		\label{eq:theta_prime_uniform_bounds_b}
%		\quad
%\theta(t)\in[\theta^{\rm final}_{\rm Bass}+\epsilon,  1]
%\qquad\Longrightarrow\qquad
%		\frac{d\theta}{dt}\le -c<0.
%	\end{equation}
%\end{subequations}
Hence,
\begin{equation*}
\frac{d\theta}{dt} \Big|_{\theta=\theta_{{\rm Bass}}^{\rm final}-\epsilon}>0,\qquad\frac{d\theta}{dt} \Big|_{\theta=\theta_{{\rm Bass}}^{\rm final}+\epsilon}<0,\qquad t\ge T.
\end{equation*}
Therefore, once~$\theta(t)$ enters the interval~$\bigl[\theta_{{\rm Bass}}^{\rm final}-\epsilon,\ \theta_{{\rm Bass}}^{\rm final}+\epsilon\bigr]$, it remains in that interval for all subsequent times.
To show that such an entry time exists, assume by contradiction that either $\theta(t)\in [0,\theta^{\rm final}_{\rm Bass}-\epsilon)$ for all~$t\geq T$, or $\theta(t)\in(\theta^{\rm final}_{\rm Bass}+\epsilon,  1]$ for all~$t\geq T$. If the first alternative holds, then by~\eqref{eq:theta_prime_uniform_bounds}, $\theta(t)=\theta(T)+ \int_{T}^{t}\frac{d\theta}{d\tau}\,d\tau \geq \theta(T)+ \int_{T}^{t}c\,d\tau \xrightarrow[t\to\infty]{} \infty$, which contradicts~\eqref{eq:theta_in_01}. If the second alternative holds, then similarly, $\theta(t)=\theta(T) + \int_{T}^{t}\frac{d\theta}{d\tau}\,d\tau \leq  \theta(T)+ \int_{T}^{t}(-c)\,d\tau \xrightarrow[t\to\infty]{} -\infty$, again contradicting~\eqref{eq:theta_in_01}. Thus, for any~$0<\epsilon \ll 1$, there exists a finite time~$\widetilde{T} (\epsilon)\ge T (\epsilon)$ such that
\begin{equation*}
	\label{theta_interval_bound_T_epsilon}
	\theta(t)\in \bigl[\theta_{{\rm Bass}}^{\rm final}-\epsilon,\ \theta_{{\rm Bass}}^{\rm final}+\epsilon\bigr],\qquad t\ge \widetilde{T} (\epsilon).
\end{equation*} 
This proves the claim~\eqref{theta_to_theta_infty} in the case~$\theta^{\rm final}_{\rm Bass}>0$.
 
If~$\theta^{\rm final}_{\rm Bass}=0$, a similar argument applies. Fix $0<\epsilon \ll 1$.
Since~$h^{\infty}(\theta)$ has a unique root at~$\theta=0$ in~$[0,1]$ and $h^{\infty}(1)=F^{\infty}-1<0$,
it follows that $h^{\infty}(\theta)<0$ for $\theta\in[\epsilon,1]$. Define 
\begin{equation}
	\label{eq:eta_def2}
	\eta:=- h^{\infty}(\epsilon).
%	\max_{\theta\in[\epsilon,1]} h^{\infty}(\theta)
%	=\min_{\theta\in[\epsilon,1]}\bigl(-h^{\infty}(\theta)\bigr)>0,
\end{equation}
Then $\eta>0$ and $h^{\infty}(\theta)\le -\eta$ for all~$\theta\in[\epsilon,1]$. Choose~$T(\epsilon) \ge0$ such that~\eqref{eq:uniform_close} holds. Then 
\[
h(\theta;t)\le -\frac{\eta}{2}, \qquad t\ge T, \quad \theta\in[\epsilon,1].
\]
Consequently, 
\[
\frac{d\theta}{dt}(t)=\frac{q}{\lambda}h(\theta(t);t)\le -c, \qquad t\ge T, \quad \theta\in[\epsilon,1],
\]
where $c:=\frac{q}{\lambda}\frac{\eta}{2}>0$. If~$\theta(t)\ge\epsilon$ for all~$t\ge T(\epsilon)$, then integrating yields $\theta(t)=\theta(T) + \int_{T}^{t}\frac{d\theta}{d\tau}\,d\tau \leq  \theta(T)+ \int_{T}^{t}(-c)\,d\tau \xrightarrow[t\to\infty]{} -\infty$, contradicting~$\theta(t)\ge0$. Hence, there exists a finite time~$\widetilde{T} (\epsilon)\ge T$ such that~$\theta(\widetilde{T} (\epsilon))\le\epsilon$. Moreover, since $\frac{d\theta}{dt} _{\theta =  \epsilon}<0$ for~$t\ge T$, once~$\theta(t)$ enters the interval~$[0,\epsilon]$, it cannot cross~$\epsilon$ from below. Therefore, $0 \le \theta(t)\le \epsilon$ for all $t\ge \widetilde{T} (\epsilon)$. Since~$0<\epsilon\ll 1$ was arbitrary, this proves the claim~\eqref{theta_to_theta_infty} in the case~$\theta^{\rm final}_{\rm Bass}=0$.

	%%%---------------------------------------------------------------------------------------------------
	\section{Proof of Theorem~\ref{lem:limit_reg}}
	\label{appendix:regular_networks}
	
From~\eqref{f_d_reg}, it follows that
\begin{equation}
	\label{eq:f^d-regular=1-[S^d-reg]}
	f^{\rm reg} = 1- [S^{\rm reg}],
\end{equation}
where~$[S^{\rm reg}]$ is the solution of the equation
\begin{equation}
		\label{eq:S^d-reg}
		\frac{d [S]}{dt} = -[S] \left( p(t)+q \Big(1- 
		\Big(\frac{[S]}{\Siso}\Big)^{-\frac{2}{\lambda}} [S]
		\Big) \right),
		\qquad [S](0 )= 1-\Izero.
\end{equation}
\begin{enumerate}
\item When~$\lambda=2$, equation~\eqref{eq:S^d-reg} coincides with~\eqref{def:f1D} for $f^{\rm 1D}$. 
%	~$\Psi(\theta)=\theta^2$, and so by~\eqref{eq9},
%	\begin{equation}
%		\label{e14}
%		f(t):=f^{{\rm reg}}(t;\lambda=2)=1-\Siso(t)\theta^2(t),\qquad f(0)=\Izero.
%	\end{equation}
%	Equation~\eqref{eq:theta_ODE} reads
%	\begin{equation}
%		\label{e13}
%		\frac{d\theta}{dt}=\frac{q}{2}\Big(-\theta+\Siso\theta\Big)=\frac{q}{2}\theta\,\Big(-1+\Siso\Big),\qquad\theta(0)=1.
%	\end{equation}
%	Differentiating~\eqref{e14} and substituting~\eqref{e13} gives
%	\begin{align*}
%		\frac{df}{dt}=-\frac{d\Siso}{dt}\,\theta^2 -2\Siso\theta\frac{d\theta}{dt}
%		= p(t)\Siso(t)\theta^2-2\Siso\theta\frac{d\theta}{dt}.
%	\end{align*}
%	Substituting~\eqref{e14} gives~\eqref{def:f1D}.
	
\item 	Differentiating \eqref{f_reg_explicit} with respect to $t$ using
\eqref{theta_reg_explicit} and then substituting the expression
for~$\theta$ from \eqref{f_reg_explicit} gives
\begin{equation}
	\label{eq9123}
	\frac{df^{\rm reg}(t;\lambda)}{dt}=\bigl(p(t)+q\bigr)(1-f^{\rm reg}(t;\lambda))-q\bigl(\Siso(t)\bigr)^{\frac{2}{\lambda}}(1-f^{\rm reg}(t;\lambda))^{2-\frac{2}{\lambda}},\qquad f^{\rm reg}(t=0;\lambda)=\Izero.
\end{equation}
For each fixed $t\geq0$, denote $f:=\lim_{\lambda\to\infty}f^{\rm reg}(t;\lambda)$. Letting $\lambda\to\infty$ in ~\eqref{eq9123} gives
%\[\frac{df}{dt}=\Bigl(p(t)+qf\Bigr)\left(%1-d\right),\qquad f(t=0)=\Izero.,\]
%which is the ODE for
 \eqref{def:f_compart}.

Alternatively, since~$\lim_{\lambda \to \infty} \frac{\nu^{\rm reg}(\lambda) }{\lambda}=1$, see~\eqref{eq:Psi^reg}, we have~$\lim_{\lambda\to\infty}f^{\rm reg}(t;\lambda)=f^{\rm compart}(t)$ from Theorem~\ref{thm:limit}.

%We now show that for any~$t>0$, the function~$f^{\rm reg}(t;\lambda)$ is monotonically increasing in~$\lambda$.
%	Let~$t>0$. Then~$f^{ \text{\rm reg}}(t;p,q,\Izero,\lambda)$ is monotonically increasing in~$\lambda$.
\item Substituting~$t=0$ in~\eqref{eq:S^d-reg} gives $\frac{d [S^{\rm reg}]}{dt}(0) = -(1-\Izero)(p(0)+q \Izero)$, which is independent of~$\lambda$. Differentiating~\eqref{eq:S^d-reg}  and substituting~$t=0$ gives
	\[
	\frac{d^2 [S^{\rm reg}]}{dt^2}(0)
	= 
	\{\text{terms independent of~$\lambda$}\} + \left\{q [S^{\rm reg}]^2 
	\frac{d}{dt}  \Big(\frac{ [S^{\rm reg}]}{\Siso}\Big)^{-\frac{2}{\lambda}}\right\}_{t=0}.
	\]
Since~$q [S^{\rm reg}]^2(0) =   q (1-\Izero)^2$ is positive and independent of~$\lambda$, and  
	\[
	\begin{aligned} 
		\frac{d}{dt}  \Big(\frac{  [S^{\rm reg}]}{\Siso}\Big)^{-\frac{2}{\lambda}} \Big|_{t=0}
		& =-\frac{2}{\lambda} \bigg(\frac{1-\Izero}{1-\Izero}\bigg)^{-\frac{2}{\lambda}-1} 
		\frac{ p(0)[S^{\rm reg}](0) +\frac{d [S^{\rm reg}]}{dt}(0)}{1-\Izero} 
		\\ & 
		=-\frac{2}{\lambda} \frac{p(0)(1-\Izero)-(1-\Izero)(p(0)+q \Izero)}{1-\Izero}
		=\frac{2}{\lambda}q \Izero,
	\end{aligned}
	\]
we conclude that~$\frac{d^2 [S^{\rm reg}]}{dt^2}(0;\lambda)$ is decreasing in~$\lambda$. Consequently, $[S^{\rm reg}](t;\lambda)$ is decreasing in~$\lambda$ for~$0<t \ll 1$. Suppose, by contradiction, that $[S^{\rm reg}](t;\lambda)$ is not decreasing in~$\lambda$ for all~$t>0$. Then there exist~$\lambda_1<\lambda_2$ and~$t_0>0$ such that $[S^{ \text{reg}}](t_0;\lambda_1) \le [S^{ \text{reg}}](t_0;\lambda_2)$. Hence, there exists~$0<t_1 \le t_0$ such that $[S^{ \text{reg}}](t_1;\lambda_1)=[S^{ \text{reg}}](t_1;\lambda_2)$ and $[S^{ \text{reg}}](t;\lambda_1)>[S^{ \text{reg}}](t;\lambda_2)$ for~$0<t <t_1$. It follows that $\frac{d [S^{ \text{reg}}]}{dt} (t_1;\lambda_1) \le \frac{d [S^{ \text{reg}}]}{dt}(t_1;\lambda_2)$. Since, however,~$[S^{ \text{reg}}](t_1;\lambda_1)=[S^{ \text{reg}}](t_1;\lambda_2)<\Siso$, equation~\eqref{eq:S^d-reg} implies that $\frac{d [S^{ \text{reg}}]}{dt} (t_1;\lambda_1) > \frac{d [S^{ \text{reg}}]}{dt}(t_1;\lambda_2)$, which is a contradiction. Therefore, $[S^{\rm reg}](t;\lambda)$ is monotonically decreasing in~$\lambda$ for all times, and the result follows from~\eqref{eq:f^d-regular=1-[S^d-reg]}.
	
\item The lower and upper bounds follow directly from the limits $\lambda \to 2$ and $\lambda \to \infty$, together with the monotonicity of $f^{\mathrm{reg}}(t;\lambda)$ in $\lambda$.
\end{enumerate}
	
\section{Proof of Theorem~\ref{lem:limit_ER}}
\label{appendix:ER_graphs_THM}
	
Since~$\frac{\nu^{\rm ER}(\lambda) }{\lambda}=1$, see~\eqref{eq:Psi-EN}, Condition~\ref{e10} is satisfied. Hence, the limits~$\lambda\to0$ and~$\lambda\to\infty$ follow from Theorem~\ref{thm:limit}. Moreover, $\Psi^{\rm ER}(\theta;\lambda) = e^{-z}$, where~$z:=\lambda(1-\theta)$. Since $e^{-z}$ is monotonically decreasing in~$z$ for~$z\geq0$,it follows from Lemma~\ref{lem:f_RN_increasing_in_lambda} that, for any $t>0$, the function $f^{\mathrm{ER}}(t;\lambda)$ is monotonically increasing in $\lambda$. The lower and upper bounds therefore follow from the limits $\lambda \to 0$ and $\lambda \to \infty$, together with this monotonicity in $\lambda$.

\section{Proof of Theorem~\ref{lem:limit_NB}}
\label{appendix:NB_networks}
	
\begin{enumerate}
\item The limit $\lim_{\lambda\to0 }f^{\rm NB}(t;\lambda)$ follows from Theorem~\ref{thm:limit}. 

\item To compute $\lim_{\lambda\to\infty}f^{\rm NB}(t;\lambda)$, define 
\begin{equation}
   \label{x_lambda_NB_eq}
	x_\lambda(t):=\lambda\bigl(1-\theta(t;\lambda)\bigr).
\end{equation}
By~\eqref{theta_boundaries},
\begin{equation}
		\label{x_lambda_nonnegative_NB}
		x_\lambda(t)\ge0,
		\qquad t\ge0,\quad  \lambda>0.
\end{equation}
Substituting~\(\theta=1-\frac{x_\lambda}{\lambda}\) into~\eqref{eqs:f_NB_explicit} yields
\begin{subequations}
	\label{eqs:fNB_xlambda}
\begin{equation}
	\label{eq:fNB_in_terms_of_xlambda}
	f^{\rm NB}(t;\lambda)
	=
	1-\Siso(t) \, g_1\bigl(x_\lambda(t)\bigr),\qquad g_1(x):=				
	\Bigl(\frac{r}{r+x}\Bigr)^r,
\end{equation}
where $x_\lambda(t)$ is the solution of
\begin{equation}
	\label{eq:xlambda_NB_ODE}
	\frac{dx_\lambda}{dt}
	=
	q\Bigl(
	1-\frac{x_\lambda}{\lambda}
	-
	\Siso(t) \, g_2(x_\lambda)\Bigr),\qquad g_2(x):=				
	\Bigl(\frac{r}{r+x}\Bigr)^{r+1},
	\qquad
    x_\lambda(0)=0.
\end{equation}
\end{subequations}
Define
\begin{subequations}
	\label{eqs:f^NB-proof}
\begin{equation}
	\label{B4a}
	f_\infty^{\rm NB}(t) := 1-\Siso(t) \, g_1\bigl(x_\infty (t)\bigr),
\end{equation}
where~\(x_\infty\) is the solution of
\begin{equation}
	\label{x_infty_NB_ODE}
	\frac{dx_\infty}{dt}
	=
	q\Bigl(
	1-\Siso(t) \, g_2\bigl(x_\infty\bigr)
	\Bigr),
	\qquad
	x_\infty(0)=0.
\end{equation}
\end{subequations}
Subtracting \eqref{eq:fNB_in_terms_of_xlambda} from \eqref{B4a}, using $0\leq\Siso(t)\leq1$ and $|g_1'(x)|\leq1$ for $x\geq0$ with the mean value theorem gives
\begin{equation}
	\label{eq:|f^NB-f^NB_infty|}
	\big\vert f^{\rm NB}(t;\lambda)-f^{\rm NB}_\infty(t) \big\vert 
	\leq\big\vert g_1\bigl(x_\lambda(t)\bigr)-g_1\bigl(x_\infty (t)\bigr)\big\vert
	\leq \big\vert x_{\lambda}(t)-x_\infty(t)\big\vert,\qquad t\geq 0.
\end{equation}

\begin{lemma}
	\label{x_lambda_x_infty_convergence}
	Let $T>0$. Then 	\(
	\lim_{\lambda\to\infty}\,\sup_{0\leq t\leq T}\big\vert x_{\lambda}(t)-x_\infty(t)\big\vert=0.
	\)
\end{lemma}
\begin{proof}
By \eqref{x_lambda_nonnegative_NB} and \eqref{eq:xlambda_NB_ODE}, we have $g_2(x_\lambda)\geq 0$. Since $0 \leq \Siso(t) \leq 1$, it follows from~\eqref{eq:xlambda_NB_ODE} that
$\frac{dx_\lambda}{dt} \leq q$ for all $t \geq 0$. With the initial condition $x_\lambda(0)=0$, we obtain
\[
0 \leq x_\lambda(t) \leq qt, \qquad t \geq 0.
\]

Next, by \eqref{x_infty_NB_ODE}, we have
\(
\left.\frac{dx_\infty}{dt}\right|_{x_\infty=0}
= q\bigl(1-\Siso(t)\bigr) \geq 0,
\)
and since $x_\infty(0)=0$, it follows that $x_\infty(t)\geq 0$ for all $t \geq 0$. Using \eqref{x_infty_NB_ODE} again, we obtain
\[
\frac{dx_\infty}{dt}
= q\Bigl(1-\Siso(t)\,g_2(x_\infty)\Bigr)
\leq q, \qquad t \geq 0.
\]
Therefore,
\begin{equation}
	\label{x_infty_bound}
	0 \leq x_\infty(t) \leq qt, \qquad t \geq 0.
\end{equation}
	
Note that $
	g_2'(x)
	=
	-\frac{r+1}{r}\Bigl(\frac{r}{r+x}\Bigr)^{r+2}$, and so 
	\begin{equation}
		\label{g_2_prime_bound}
		|g_2'(x)|\le \frac{r+1}{r},\qquad x\geq 0.
	\end{equation}
	Subtracting the integral forms of~\eqref{eq:xlambda_NB_ODE} and~\eqref{x_infty_NB_ODE}, we obtain
	\[
	|x_\lambda(t)-x_\infty(t)|
	\le
	\frac{q}{\lambda}\int_0^t |x_\lambda(s)| \,ds
	+
	q\int_0^t \Siso(s)\,
	\bigl|g_2\bigl(x_\lambda(s)\bigr)-g_2\bigl(x_\infty(s)\bigr)\bigr|\,ds.
	\]
	Using \(0\le x_\lambda(s)\le qs\), \(0\le \Siso(s)\le1\) and \eqref{g_2_prime_bound}, it follows that
	\begin{equation*}
	\begin{aligned}
	|x_\lambda(t)-x_\infty(t)|
	& \le
	\frac{q^2}{\lambda}\int_0^t s\,ds
	+
	q\frac{r+1}{r}\int_0^t |x_\lambda(s)-x_\infty(s)|\,ds \\
%	\]
%	Therefore, 
%	\begin{equation}
%		|x_\lambda(t)-x_\infty(t)|
		& \leq
		\frac{q^2T^2}{2\lambda}
		+
		q\frac{r+1}{r}\int_0^t |x_\lambda(s)-x_\infty(s)|\,ds,\qquad 0\leq t\leq T.
		\label{beq1}
\end{aligned}
	\end{equation*}
%	Let $y(t):=|x_\lambda(t)-x_\infty(t)|$. 
%	Then \eqref{beq1} can be written as
%	\[
%	y(t)\le A + B\int_0^t y(s)\,ds,\qquad 0\le t\le T,
%	\]
%	where $A:=\frac{q^2T^2}{2\lambda}$ and $B:=q\frac{r+1}{r}$.	
	Therefore, by Gr\"onwall's inequality,
%	\[
%	y(t)\le A e^{Bt},\qquad 0\le t\le T.
%	\]
%	That is,
	\[
	|x_\lambda(t)-x_\infty(t)|
	\le
	\frac{q^2T^2}{2\lambda} e^{q\frac{r+1}{r}\,t},
	\qquad 0\le t\le T.
	\]
%	In particular,
%	\[
%	|x_\lambda(t)-x_\infty(t)|
%	\le
%	\frac{q^2T^2}{2\lambda}
%	\exp\!\left(q\frac{r+1}{r}\,T\right),
%	\qquad 0\le t\le T.
%	\]
%	
%	
%	Rearranging and multiplying by the integrating factor $e^{-q\frac{r+1}{r}t}$ gives
%	\[
%	\frac{d}{dt}\Bigl(e^{-q\frac{r+1}{r}t}\int_{0}^{t}|x_\lambda(s)-x_\infty(s)|\,ds\Bigr)\le\frac{q^{2}T^{2}}{2\lambda}e^{-q\frac{r+1}{r}t},\qquad0\leq t\leq T.
%	\]
%	Integrating from \(0\) to \(t\) gives
%	\[
%	e^{-q\frac{r+1}{r}t}\int_{0}^{t}|x_\lambda(s)-x_\infty(s)|\,ds
%	\le
%	\frac{q^{2}T^{2}}{2\lambda}\frac{1-e^{-q\frac{r+1}{r}t}}{q\frac{r+1}{r}},\qquad 0\leq t\leq T.
%	\]
%	Therefore,
%	\[
%	\int_{0}^{t}|x_\lambda(s)-x_\infty(s)|\,ds
%	\le
%	\frac{q^{2}T^{2}}{2\lambda}\frac{e^{q\frac{r+1}{r}t}-1}{q\frac{r+1}{r}},\qquad 0\leq t \leq T.
%	\]
%	Substituting this into \eqref{beq1} we obtain
%	\[
%	|x_\lambda(t)-x_\infty(t)|
%	\le
%	\frac{q^{2}T^{2}}{2\lambda}
%	+
%	q\frac{r+1}{r}
%	\frac{q^{2}T^{2}}{2\lambda}\frac{e^{q\frac{r+1}{r}t}-1}{q\frac{r+1}{r}}
%	=
%	\frac{q^{2}T^{2}}{2\lambda}e^{q\frac{r+1}{r}t}.
%	\]
Taking the supremum over $t \in [0,T]$, we obtain $
	\sup_{0\le t\le T}|x_\lambda(t)-x_\infty(t)|
	\le
	\frac{q^{2}T^{2}}{2\lambda}e^{q\frac{r+1}{r}T} \to 0$ as $\lambda\to\infty$.
%	This completes the proof of Lemma \ref{x_lambda_x_infty_convergence}.
\end{proof}

By Lemma~\ref{x_lambda_x_infty_convergence}, the right-hand side of \eqref{eq:|f^NB-f^NB_infty|} converges to \(0\) as \(\lambda \to \infty\). Therefore, \(f^{\rm NB}(t;\lambda)\) converges uniformly to \(f^{\rm NB}_\infty(t)\) on \([0,T]\) as \(\lambda \to \infty\). It remains to verify that \(f^{\rm NB}_\infty(t)\), defined in \eqref{eqs:f^NB-proof}, satisfies \eqref{f_NB_infty_ODE}. To this end, denote
\begin{equation}
	  \label{eq:B(t)}
B(t):=\frac{r}{r+x_\infty(t)}.
\end{equation}
Then $B(0)=1$ and  
\begin{equation}
	\label{B_from_f_NB}
	f^{\rm NB}_{\infty}(t)=1-\Siso(t)B^r(t)
\end{equation}
Using \(\frac{d\Siso}{dt}=-p(t)\,\Siso\), 
	\(
	\frac{d B^r}{dt}
	=
	\frac{d}{dt}(\frac{r}{r+x_\infty(t)})^r
	=
	-
	(\frac{r}{r+x_\infty(t)})^{r+1}
	\frac{dx_\infty}{dt}
	= - B^{r+1} \frac{dx_\infty}{dt},
	\)
	and \(
	\frac{dx_\infty}{dt}
	=
	q\bigl(1-\Siso B^{r+1}\bigr)
	=
	q\bigl(1-(1-f^{\rm NB}_{\infty})B\bigr)\), see~\eqref{x_infty_NB_ODE}, 
	we obtain
	\[
	\begin{aligned}
	\frac{df^{\rm NB}_{\infty}}{dt}
	& =
	p(t)\,\Siso B^r
	+
	\Siso B^{r+1}\frac{dx_\infty}{dt}
	=
	p(t)(1-f^{\rm NB}_{\infty})
	+
	(1-f^{\rm NB}_{\infty})B\,\frac{dx_\infty}{dt} 
	\\	& =
	(1-f^{\rm NB}_{\infty})\Bigl[p(t)+qB\bigl(1-(1-f^{\rm NB}_{\infty})B\bigr)\Bigr] = 
	(1-f^{\rm NB}_{\infty})\bigl(p(t)+q A\bigr),
\end{aligned}
	\]
	where \(A:=B-(1-f^{\rm NB}_{\infty})B^2\). By~\eqref{B_from_f_NB},  we have $B=\bigl(\frac{1-f^{\rm NB}_{\infty}}{\Siso}\bigr)^{\frac{1}{r}}$. Finally, $f^{\rm NB}_{\infty}(0)=1-\Siso(0) B^r(0) = 1-(1-\Izero)=\Izero$. Therefore, $f^{\rm NB}_{\infty}(t)$ satisfies~\eqref{f_NB_infty_ODE}. 
	
\item By~\eqref{eq:Psi-NB},  $\Psi^{\rm NB}(\theta;\lambda) = \left(\frac{r}{r+z}\right)^r$, where $z := \lambda(1-\theta)$. Since the function $\left(\frac{r}{r+z}\right)^r$ is decreasing in $z$ for $z \geq 0$, it follows from Lemma~\ref{lem:f_RN_increasing_in_lambda} that, for any $t > 0$, the function $f^{\rm NB}(t;\lambda)$ is increasing in $\lambda$.

\item The lower and upper bounds follow from the limits $\lambda \to 0$ and $\lambda \to \infty$, together with the monotonicity in $\lambda$.

\end{enumerate}

\section{Proof of Lemma~\ref{lem:NB_infty}}
\label{appendix:NB_infty}

We begin by establishing the claim for \(0<t\ll 1\). Assume that \(0<\Izero<\frac{1}{2}\) and \(p \ge 0\). The case \(\Izero=0\) and \(p>0\) can be treated analogously, except that one needs to consider the third derivative. By~\eqref{def:f_compart}, see~\cite{MOR-22},
\begin{equation}
	\label{eq:f_compart_derivatives_at_zero}
	\begin{aligned}
		\frac{df^{\rm compart}}{dt}(0)&=(1-\Izero)(p+q\Izero),\qquad  
		\frac{d^2f^{\rm compart}}{dt^2}(0)=\bigl(q-p-2q\Izero\bigr)(1-\Izero)(p+q\Izero).%\\
		%%\frac{d^3f^{\rm compart}}{dt^3}(0)&=
		%(1-\Izero)(p+q\Izero)\Bigl[\bigl(q-p-2q\Izero\bigr)^2-2q(1-\Izero)(p+q\Izero)\Bigr].
	\end{aligned}
\end{equation}
Since \(\Siso(t)=(1-\Izero)e^{-pt}\), equation~\eqref{f_NB_infty_ODE} reads
\begin{equation}
	\label{f_NB_ODE}
	\frac{d f^{\rm NB}_{\infty}}{dt}
	=
	\bigl(1-f^{\rm NB}_{\infty}\bigr)\bigl(p+qA(t)\bigr),\quad 
	A(t)
	:=
	B-\bigl(1-f^{\rm NB}_{\infty}\bigr)B^{2},
	\quad
	B(t)
	:=
	\Biggl(
	\frac{1-f^{\rm NB}_{\infty}}{(1-\Izero)e^{-pt}}\Biggr)^{\frac{1}{r}}.
\end{equation}
Substituting \(t=0\) and using $f^{\rm NB}_{\infty}(0)=\Izero$ and $B(0) = 1$ gives $A(0) = \Izero$. Hence, \begin{equation}
	 \label{eq:df^NB_infty_dt(0)}
\frac{d f^{\rm NB}_{\infty}}{dt}(0)
=
(1-\Izero)(p+q\Izero)
=
\frac{d f^{\rm compart}}{dt}(0),
\end{equation}
where the last equality follows from \eqref{eq:f_compart_derivatives_at_zero}.

To compute $\frac{d^2 f^{\rm NB}_\infty}{dt^2}(0)$, we first differentiate $B := \bigl(\frac{1-f^{\rm NB}_{\infty}}{(1-\Izero)e^{-pt}}\bigr)^{\frac{1}{r}}$, see \eqref{f_NB_ODE}, and use $f^{\rm NB}_{\infty}(0)=\Izero$, $B(0)=1$, and~\eqref{eq:df^NB_infty_dt(0)} to obtain 
%
%
% take the logarithmic derivative of $B(t)$, see \eqref{f_NB_ODE}, so that
%\begin{equation}
%	\label{K11}
%	\begin{aligned}
%	\frac{d\log\bigl(B(t)\bigr)}{dt}&=
%\frac{1}{B}\frac{dB}{dt}
%=
%\frac1r\frac{d}{dt}
%\log\Biggl(
%\frac{1-f^{\rm NB}_{\infty}(t)}{(1-\Izero)e^{-pt}}\Biggr)
%=\frac{1}{r}\frac{d}{dt}\Bigl(\log\bigl(1-f^{\rm NB}_{\infty}(t)\bigr)
%-\log(1-\Izero)+pt\Bigr)\\&=
%\frac1r
%\left(
%-\frac{1}{1-f^{\rm NB}_{\infty}}\frac{d f^{\rm NB}_{\infty}}{dt}
%+
%p
%	\right).
%		\end{aligned}
%\end{equation}
%By~\eqref{f_NB_ODE}, $
%\frac{d f^{\rm NB}_{\infty}}{dt}
%=
%\bigl(1-f^{\rm NB}_{\infty}\bigr)\bigl(p+qA\bigr)$, and so $
%\frac{1}{1-f^{\rm NB}_{\infty}}\frac{d f^{\rm NB}_{\infty}}{dt}
%=
%(p+qA)$.
%Substituting this into \eqref{K11} yields
%\begin{equation}
%	\label{Log_B_derivative}
%	\frac{1}{B}\frac{dB}{dt}
%	=
%	\frac1r\bigl(-(p+qA)+p\bigr)
%	=
%	-\frac{q}{r}A.
%\end{equation}
%Evaluating \eqref{Log_B_derivative} at \(t=0\) and using $B(0)=1$ and $A(0)=\Izero$ gives 
$
\frac{dB}{dt}(0)=-\frac{q\Izero}{r}$.
Differentiating $A := B-\bigl(1-f^{\rm NB}_{\infty}\bigr)B^{2}$, see \eqref{f_NB_ODE}, we get
$$
	\frac{dA}{dt}
	=
	\frac{dB}{dt}
	+
	\frac{d f^{\rm NB}_{\infty}}{dt}B^{2}
	-
	2\bigl(1-f^{\rm NB}_{\infty}\bigr)B\frac{dB}{dt}.
$$
Substituting \(t=0\) yields
\begin{equation}
	\label{eq:dAdt(0)}
   \frac{dA}{dt}(0) = \frac{d f^{\rm NB}_{\infty}}{dt}(0) + (2\Izero-1)\frac{dB}{dt}(0) = (1-\Izero)(p+q\Izero)+    \frac{q\Izero(1-2\Izero)}{r}.
\end{equation}
Differentiating $\frac{d f^{\rm NB}_{\infty}}{dt}$, see \eqref{f_NB_ODE}, we get
\[
\frac{d^{2} f^{\rm NB}_{\infty}}{dt^{2}}
=
-(p+qA)\frac{d f^{\rm NB}_{\infty}}{dt}
+
q\bigl(1-f^{\rm NB}_{\infty}\bigr)\frac{dA}{dt}.
\]
Evaluating at \(t=0\), and using $A(0)=\Izero$, \eqref{eq:f_compart_derivatives_at_zero}, \eqref{eq:df^NB_infty_dt(0)}, and~\eqref{eq:dAdt(0)} yields
\[
\begin{aligned}
\frac{d^{2} f^{\rm NB}_{\infty}}{dt^{2}}(0) & = -(p+q\Izero)(1-\Izero)(p+q\Izero)+ q \bigl(1-\Izero \bigr) \Big((1-\Izero)(p+q\Izero)+ \frac{q\Izero(1-2\Izero)}{r}\Big)
\\ & = \frac{d^{2} f^{\rm compart}}{dt^{2}}(0)
%=
%q(1-\Izero)
%\left(
%\frac{dA}{dt}(0)-\frac{d f^{\rm compart}}{dt}(0)
%\right)
+
\frac{(1-\Izero)\Izero q^{2}(1-2\Izero)}{r}.
\end{aligned}
\]
Since \(0<\Izero<\frac12\), we have $\frac{d^{2} f^{\rm NB}_{\infty}}{dt^{2}}(0)> \frac{d^{2} f^{\rm compart}}{dt^{2}}(0)$. Hence, by Taylor's theorem,
%\[
%f^{\rm NB}_{\infty}(t)-f^{\rm compart}(t)
%=
%\frac{(1-\Izero)\Izero q^{2}(1-2\Izero)}{2r}\,t^{2}
%+
%o(t^{2}),
%\qquad t\to 0,
%\]
%which proves 
$
f^{\rm NB}_{\infty}(t)>f^{\rm compart}(t)$ for 
$0<t\ll1$.

We now turn to the regime \(t \gg 1\). From \eqref{x_infty_bound} and \eqref{eq:B(t)}, we have
$B(t)\ge \frac{r}{r+qt}$ for $t \ge 0$. Therefore,
\[
1-f^{\rm NB}_{\infty}(t)
= \Siso(t)\,B^r(t)
\ge
(1-\Izero)e^{-pt}\left(\frac{r}{r+qt}\right)^r,
\qquad t \ge 0.
\]

On the other hand, using the explicit expression for \(f^{\rm compart}\), see \eqref{f_compart_explicit}, we obtain
\begin{comment}
\[
1-f^{\rm compart}(t)
=
\frac{(1+\frac{q}{p})e^{-(p+q)t}}
{\frac{1+\frac{q}{p}\Izero}{1-\Izero}+\frac{q}{p}e^{-(p+q)t}}
\le
\frac{(1+\frac{q}{p})e^{-(p+q)t}}
{\frac{1+\frac{q}{p}\Izero}{1-\Izero}}
=
\frac{(p+q)(1-\Izero)}{p+q\Izero}\,e^{-(p+q)t}.
\]
\end{comment}
\[
1-f^{\rm compart}(t)
=
\frac{(p+q)(1-\Izero)e^{-(p+q)t}}
{p+q\Izero+q(1-\Izero)e^{-(p+q)t}}\le
\frac{(p+q)(1-\Izero)}{p+q\Izero}e^{-(p+q)t}.
\]

Consequently,
\[
0<
\frac{1-f^{\rm compart}(t)}{1-f^{\rm NB}_{\infty}(t)}
\le
\frac{\frac{(p+q)(1-\Izero)}{p+q\Izero}\,e^{-(p+q)t}}
{(1-\Izero)e^{-pt}\left(\frac{r}{r+qt}\right)^r}
=
\frac{p+q}{p+q\Izero}\,
e^{-qt}\left(\frac{r+qt}{r}\right)^r.
\]
Since the right-hand side tends to \(0\) as \(t \to \infty\), it follows that
\(f^{\rm NB}_{\infty}(t) < f^{\rm compart}(t)\) for  \( t \gg 1\).

\section{Proof of Lemma~\ref{lem:phase-tansition-NB}}
\label{appendix:NB_phase_transition_Izero}

By parts I and II of Theorems~\ref{thm:three_scenarios} and~\ref{Lem_three_scenarios_Bass}, we have \(\lim_{\Izero\to0}f_{\rm SI}^{\rm final}(\Izero) = \lim_{\Pinfty\to0}f_{\rm Bass}^{\rm final}(\Pinfty)=X\), where $X$ denotes the size of the giant component of the corresponding infinite NB network~\eqref{q:NB}. By Lemma~\ref{lem_final_SI} and \eqref{eq:Psi-NB}, $X$ satisfies
\begin{equation}
	\label{x_star_fixed_point_equation}
	X(x_\star) := 1-\biggl(\frac{r}{r+\lambda(1-x_\star)}\biggr)^r,
	\qquad
	x_\star
	:=
	\min\biggl\{
	x\in[0,1]
	\,\biggm|\,
	x=\biggl(\frac{r}{r+\lambda(1-x)}\biggr)^{r+1}
	\biggr\}.
\end{equation}
 Rearranging~\eqref{x_star_fixed_point_equation} yields
 \begin{equation}
 	\label{NB_main}
 	   (1-X)^{\frac{1}{r}} = \frac{r}{r+\lambda(1-x_\star)}, \qquad x_\star = \Biggl(\frac{r}{r+\lambda(1-x_\star)}\Biggr)^{r+1} = (1-X)^{\,1+\frac{1}{r}}.
 \end{equation}
Substituting the expression for \(x_\star\) into the first equation gives 
\[
   (1-X)^{\frac{1}{r}} = \frac{r}{r+\lambda\bigl(1-(1-X)^{\,1+\frac{1}{r}}\bigr)}.
\]
Multiplying both sides by the denominator and rearranging yields~\eqref{eq:GC-NB}.

Define
%\begin{equation}
%	\label{F_def}
\(
	   F(X):=\lambda\,(1-X)^{\,1+\frac{2}{r}} - (\lambda+r)(1-X)^{\,\frac{1}{r}}+r\) for \(0\leq X\leq 1.
\)
%\end{equation}
Then
\begin{equation}
	\label{F_values}
	  F(0)=0, \qquad F(1)=r>0,
\end{equation}
and in particular, $X=1$ is not a solution to $F(X)=0$.
Differentiating \(F\) and simplifying yields
\begin{equation}
	\label{def_F_and_H}
F'(X)
=
\frac{1}{r}(1-X)^{\frac{1}{r}-1}\,H(X),\qquad H(X):=(\lambda+r)-\lambda(r+2)(1-X)^{\,1+\frac{1}{r}},\qquad 0\leq X <1.
\end{equation}
Since $
\frac{1}{r}(1-X)^{\frac{1}{r}-1}>0$ for any $0<X<1$,
the sign of \(F'(X)\) is determined by the sign of~\(H(X)\). Differentiating $H$, we obtain
\begin{equation}
	\label{H_derivative}
	H'(X)
	=
	\lambda(r+2)\Bigl(1+\frac{1}{r}\Bigr)(1-X)^{\frac{1}{r}}
	>
	0,
	\qquad 0\leq X<1.
\end{equation}
Hence \(H(X)\) is strictly increasing on~\((0,1)\). Moreover, 
\(H(0) = (\lambda+r)-\lambda(r+2)\) and \(H(1)=\lambda+r>0\). Define the critical value $\lambda_c^{\rm NB}:=\frac{r}{r+1}$. Then
\( H(0) =  (r+1)\bigl(\lambda_c^{\rm NB}-\lambda\bigr)\), and therefore 
\[
  \begin{cases}
  	H(0) \ge 0, & \ \text{if} \ 0<\lambda\le\lambda_c^{\rm NB},\\
  	H(0) < 0, & \ \text{if} \ \lambda > \lambda_c^{\rm NB}.
  \end{cases}
\]

Assume first that \(0<\lambda\le\lambda_c^{\rm NB}\). Since $H(0) \ge 0$ and \(H'(X)>0\) on \((0,1)\), see~\eqref{H_derivative},  it follows that $H(X)>0$ for all $0< X<1$. Consequently, \( F'(X)>0 \) for all \(0<X<1\). Because \(F(0)=0\), we obtain  \( F(X)>0 \) for all \(0<X<1\). Therefore, equation~\eqref{eq:GC-NB} admits no positive solution. Since $X=0$ is a solution to~\eqref{eq:GC-NB}, it is the unique solution in $[0,1]$, and hence $X=0$ (corresponding to \(x_\star=1\)).

Assume next that \(\lambda>\lambda_c^{\rm NB}\). Since \(H(0)<0\) and \(H(1)>0\), there exists \(X_1\in(0,1)\) such that \(H(X_1)=0\). Moreover, since \(H'(X)>0\) on \((0,1)\), it follows that
\[
\begin{cases}
	H(X)<0, & \ \text{if} \ 0<X<X_1,\\
	H(X)>0, & \ \text{if} \ X_1<X<1.
\end{cases}
\]
Consequently,
\[
\begin{cases}
	F'(X)<0, & \ \text{if} \ 0<X<X_1,\\
	F'(X)>0, & \ \text{if} \ X_1<X<1.
\end{cases}
\]
Since \(F(0)=0\), we obtain that \(F(X)<0\) for \(0<X\le X_1\). Hence,  because \(F(X_1)<0\) and \(F(1)>0\), there exists \(X^+\in(X_1,1)\) such that
\begin{equation}
	\label{F_X_plus}
F(X^+)=0.
\end{equation}
Moreover,  \(X^+\in(X_1,1)\) is unique, since \(F'(X)>0\) on \((X_1,1)\). Hence, equation~\eqref{eq:GC-NB} has a unique positive solution \(X^+\in(0,1)\).  Since the function $X(x_\star)$ is strictly decreasing in $[0,1]$ and thus one-to-one, see \eqref{x_star_fixed_point_equation}, and $X=1$ is not a solution to $F(X)=0$, see \eqref{F_values}, there are exactly two solutions  to $F(X)=0$ in $[0,1]$: $X=0$ that corresponds to~$x_{\star}^0=1$, and $X^+\in(0,1)$ that corresponds to $x_{\star}^+<1$. By the minimality of $x_\star$, we conclude that $x_\star=x_{\star}^+$, and therefore $X=X^+>0$.

	\section{Proof of Theorem~\ref{thm:CM_optimization}}
	\label{appendix_proof_thm:CM_optimization}

%	Let us recall Pontryagin's Maximum Principle from optimal control theory (see e.g.,~\cite{PMP}):
%	\begin{theorem}
%		\label{thm:PMP}
%		Consider the maximization problem
%		\begin{equation}
%			\label{eq31}
%			s^{\rm opt}(t)={\rm argmax}_{s(t)}\Pi[s(t)],\qquad \Pi:=\int_{t=0}^{T}\pi(t,{\bf x}(t),s(t))dt,
%		\end{equation}
%		where~${\bf x}(t):=(x_1(t),\dots,x_n(t)):[0,T]\rightarrow \mathbb{R}^n$ is the piecewise continuous and differentiable solution of
%		\begin{subequations}
%			\label{eq32}
%			\begin{equation}
%				\frac{d{\bf x}}{dt}={\bf g}(t,{\bf x}(t),s(t)),\qquad {\bf x}(0) = {\bf x}_0,
%			\end{equation}
%			and~$s(t)$ is the control function. Let
%			\begin{equation}
%				\label{def:Hamiltonian}
%				H(t,{\bf x},s,\Phi):=\pi(t,{\bf x},s)+\sum_{k=1}^{n}\Phi_k(t)g_k(t,{\bf x},s),
%			\end{equation}
%			where~${\bf \Phi}=(\Phi_1(t),\dots,\Phi_n(t)):[0,T]\rightarrow \mathbb{R}^n$, and~$\Phi_i(t)$ satisfies
%			\begin{equation}
%				\frac{d\Phi_i}{dt}=-\frac{\partial H}{\partial x_i},\qquad \Phi_i(T)=0,\qquad i=1,\dots,n.
%			\end{equation}
%		\end{subequations}
%		A necessary condition for~$s^*(t)$ to solve~\eqref{eq31}, is that~$\{ {\bf x}^*(t),s^*(t),{\bf \Phi}^*(t) \}$ be a solution of the boundary-value problem~\eqref{eq32}, that also satisfies
%		\begin{equation}
%			\frac{\partial H(t,{\bf x}^*(t),s^*(t),{\bf \Phi}^*(t))}{\partial s}=0.
%		\end{equation}
%	\end{theorem}

We first recast the optimization problem~\eqref{def:optimization_problem} as an optimal control problem with two state variables, ${\bf x}(t):=(\theta(t),y(t))$, and one control variable, $s(t)$, where $y:=\int_{0}^{t}p(s(\tau))\,d\tau$. By~\eqref{eq:theta_ODE}, 
\begin{equation}
	\label{eq34}
	\frac{d{\bf x}}{dt} = \Big(\frac{q}{\lambda}\Big(-\theta+\frac{e^{-y}}{\lambda}\Psi'(\theta)\Big),p(s)\Big),\qquad {\bf x}(0) = (1,0).
\end{equation}
By~\eqref{eqs:CM-network} and~\eqref{eq:theta_ODE}, we have $f=1-e^{-y}\Psi(\theta)$, and thus
	\begin{equation*}
			\frac{df}{dt}	=e^{-y}\Psi(\theta)\frac{dy}{dt}-e^{-y}\Psi'(\theta)\frac{d\theta}{dt}
			=e^{-y}\Psi(\theta) \, p(s)-e^{-y}\Psi'(\theta)\frac{q}{\lambda}\Big(-\theta+\frac{e^{-y}}{\lambda}\Psi'(\theta)\Big).
	\end{equation*}
Accordingly, by~\eqref{def:pi}, 
\begin{equation}
		\label{eq35}
		\pi(t,\theta(t),y(t),s(t))=e^{-\alpha t}\bigg(\gamma\bigl(e^{-y}\Psi(\theta)p(s(t))-e^{-y}\Psi'(\theta)\frac{q}{\lambda}\Big(-\theta+\frac{e^{-y}}{\lambda}\Psi'(\theta)\Big)\bigr)-s(t)\bigg).
	\end{equation}
To apply {\em Pontryagin's maximum principle} (see e.g.,~\cite{PMP}), we define the Hamiltonian $H :=\pi +\sum_{k=1}^{2}\Phi_k(t) \frac{d x_k}{dt}$, where the adjoint variables satisfy 
\begin{equation}
	\label{eq39}
		\frac{d\Phi_k}{dt} = -\frac{\partial H}{\partial  x_k},\qquad \Phi_k(T)=0, \qquad k=1,2.
\end{equation}
Substituting~\eqref{eq34} and~\eqref{eq35} yields
	\begin{equation}
		\label{eq36}
		\begin{aligned}
			H=e^{-\alpha t}\Big(\gamma\bigl(e^{-y}\Psi p(s)-e^{-y}\Psi'\frac{q}{\lambda}\bigl(-\theta+\frac{e^{-y}}{\lambda}\Psi'\bigr)\bigr)-s\Big)
			+\Phi_1\frac{q}{\lambda}\Bigl(-\theta+\frac{e^{-y}}{\lambda}\Psi'\Bigr)+\Phi_2\,p(s).
		\end{aligned}
	\end{equation}
%By Pontryagin's Maximum Principle (see e.g.,~\cite{PMP}), the optimal solution satisfies ~\eqref{eq34} and~\eqref{eq39}. 
%	\begin{equation}
%		\label{eq39}
%		\begin{aligned}
%			\frac{dy}{dt}&=p(s(t)),\qquad y(0)=0,\\
%			\frac{d\theta}{dt}&=\frac{q}{\lambda}\Big(-\theta+\frac{e^{-y}}{\lambda}\Psi'(\theta)\Big),\qquad \theta(0)=1,\\
%			\frac{d\Phi_1}{dt}&=-\frac{\partial H}{\partial \theta},\qquad \Phi_1(T)=0,\\
%			\frac{d\Phi_2}{dt}&=-\frac{\partial H}{\partial y},\qquad \Phi_2(T)=0.
%		\end{aligned}
%	\end{equation}
Differentiating~$H$ with respect to~$x_1=\theta$ and~$x_2 = y$ and substituting into~\eqref{eq39} gives~\eqref{optimal1}.
	
By {\em Pontryagin's maximum principle}, the optimal control satisfies $\frac{\partial H}{\partial s} = 0$. Differentiating~\eqref{eq36} with respect to $s$ and using $p'(s)=\frac{b_p}{2\sqrt{s}}$ yields
\[
   0 = \frac{\partial H}{\partial s}=e^{-\alpha t}\Bigl(\gamma e^{-y}\Psi p'(s)-1\Bigr)+\Phi_2 p'(s) = e^{-\alpha t}\Bigl(\gamma e^{-y}\Psi\frac{b_{p}}{2\sqrt{s}}-1\Bigr)+\Phi_2\frac{b_{p}}{2\sqrt{s}}.
\]
Solving for~$s$ yields~\eqref{eq421}.

\end{document}